\documentclass[11pt]{article}

\usepackage[T1]{fontenc}
\usepackage[utf8]{inputenc}
\usepackage{lmodern}
\usepackage[a4paper,margin=27mm]{geometry}
\usepackage{amsmath,amssymb,amsthm,mathtools,mathrsfs}
\usepackage{microtype}
\usepackage{graphicx}
\usepackage{xcolor}
\definecolor{heading}{RGB}{43,63,78}
\usepackage{enumitem}
\usepackage{tikz}
\usetikzlibrary{arrows.meta,calc,patterns.meta,decorations.markings}
\usepackage{caption}
\usepackage{float}
\usepackage{hyperref}
\usepackage[nameinlink,noabbrev]{cleveref}
\usepackage[backend=biber,style=numeric,sorting=nyt,giveninits=true,maxbibnames=99]{biblatex}
\hypersetup{
  colorlinks=true,
  linkcolor=blue!45!black,
  citecolor=blue!45!black,
  urlcolor=blue!45!black,
  pdftitle={Non-flat metric currents in Euclidean spaces},
  pdfauthor={Giovanni Alberti, Martina Bellettini, Andrea Marchese, Jakub Takac}
}

\numberwithin{equation}{section}
\newtheorem{theorem}{Theorem}[section]
\newtheorem{proposition}[theorem]{Proposition}
\newtheorem{lemma}[theorem]{Lemma}
\newtheorem{corollary}[theorem]{Corollary}
\theoremstyle{definition}
\newtheorem{definition}[theorem]{Definition}
\theoremstyle{remark}
\newtheorem{remark}[theorem]{Remark}

\newcommand{\R}{\mathbb R}
\newcommand{\Z}{\mathbb Z}
\newcommand{\Ll}{\mathcal L}
\newcommand{\Hh}{\mathcal H}
\newcommand{\M}{\mathbb M}
\newcommand{\F}{\mathbb F}
\newcommand{\Lip}{\operatorname{Lip}}
\newcommand{\spt}{\operatorname{spt}}
\newcommand{\spann}{\operatorname{span}}
\newcommand{\dist}{\operatorname{dist}}
\newcommand{\diam}{\operatorname{diam}}
\newcommand{\eX}{e_x}
\newcommand{\eY}{e_y}
\newcommand{\eZ}{e_z}

\newcommand{\diff}{\mathrm{d}}

\title{Non-flat metric currents in Euclidean spaces}
\author{Giovanni Alberti \and Martina Bellettini \and Andrea Marchese \and Jakub Tak\'a\v{c}}
\date{}

\begin{document}
\maketitle

\begin{abstract}

We provide a counterexample to the flat chain conjecture of Ambrosio and Kirchheim, by constructing a metric $2$-current in $\R^3$ that is not a flat chain. This easily yields a metric $k$-current in
$\R^d$ that is not a flat chain for every $2\leq k < d$, disproving the conjecture in all cases previously open.
\end{abstract}

\noindent\textbf{Keywords:} metric currents, flat chains, geometric measure theory, rectifiability.

\noindent\textbf{2020 Mathematics Subject Classification:} 49Q15, 28A75.

\tableofcontents

\begin{small}
\paragraph{Release statement}
  On November 22, 2026, colleagues who wish to remain anonymous informed us that a certain AI model was capable of disproving the flat chain conjecture, at least when prompted with a broad strategy that had previously been discussed with some of the authors in informal conversations. By that time, we had already independently obtained a proof and we immediately provided our colleagues with evidence of this.
  We are grateful to them for agreeing not to make the AI-generated proofs public before we could complete a first draft of the present manuscript, containing our proof of the failure of the flat chain conjecture in full detail. We will release a more refined version of the manuscript at a later time.
\end{small}

\section{Introduction}\label{sec:intro}
Metric currents were introduced by Ambrosio and Kirchheim in \cite{AK}, building on the metric rectifiability theory of Kirchheim, see \cite{KirchheimRectifiable,AKRectifiable}. In this framework, Wenger proved isoperimetric
inequalities for integral cycles in complete metric spaces admitting
cone inequalities, see \cite{WengerIso}. He also proved the equivalence between weak and flat convergence for sequences with uniformly normal masses in complete quasiconvex spaces satisfying local cone
inequalities \cite{WengerFlat} and proved compactness under uniform bounds on normal masses and diameter of the support, after isometrically
embedding the elements of the sequence into a common ambient space, see \cite{WengerCompact}. Lang developed
a theory of local currents, that is, without imposing a finite mass condition
\cite{LangLocal}, while Lang and Wenger in \cite{LangWenger} proved pointed flat
compactness for locally integral currents under local bounds on the normal mass. Ambrosio and Schmidt in \cite{AmbrosioSchmidt} obtained existence and compactness results for Plateau problems and free-boundary problems in certain dual Banach spaces. Wenger proved existence
of mass-minimizing integral currents with prescribed boundary in all
dual Banach spaces, as well as in injective metric spaces and Hadamard
spaces, see \cite{WengerPlateau}.

De Pauw and Hardt developed a parallel theory of rectifiable and flat
chains with coefficients in normed Abelian groups
\cite{DePauwHardtMetric}, and proved in \cite{DePauwHardtBasic} a constancy theorem and structure theorems for such chains in top dimension.
Ambrosio and Ghiraldin introduced a notion of size for flat currents
of possibly infinite mass and proved that finite size implies
concentration on a rectifiable set, see \cite{AmbrosioGhiraldin}.

Further information on the structure of metric currents was obtained in the form of representation or decomposition theorems. Paolini and Stepanov decomposed
acyclic normal $1$-currents into curves and represented normal
$1$-cycles by elementary solenoids, see
\cite{PaoliniStepanovAcyclic,PaoliniStepanov}.
Bonicatto, Del Nin and Pasqualetto proved that integral currents
in complete metric spaces admit a decomposition into indecomposable
components; in dimension one, they identified these components with
currents associated to injective Lipschitz curves or loops, see
\cite{BonicattoDelNinPasqualetto}. Ambrosio, Renzi and Vitillaro in
\cite{AmbrosioRenziVitillaro} extended
the superposition principle to locally normal $1$-currents, allowing
representing curves of locally finite length.

The theory also proved to be a useful tool for studying the geometry and
topology of nonsmooth spaces. Sormani and Wenger introduced in
\cite{SormaniWenger} the
intrinsic flat distance between integral current spaces, giving a
notion of convergence for oriented Riemannian manifolds. Basso, Marti and Wenger constructed integral
currents representing topological fundamental classes of certain metric
manifolds, see \cite{BassoMartiWenger}.
Marti and Soultanis characterized the existence of such classes for metric manifolds of finite Nagata dimension and finite volume 
\cite{MartiSoultanis}, and Marti in \cite{MartiNonOrientable} extended the framework to non-orientable
manifolds and manifolds with boundary.
In spaces with lower Ricci curvature bounds, Brena, Bru\`e and Pigati characterized in \cite{BrenaBruePigati} orientability in terms of the manifold part and proved
a stability result. Related topological regularity results for noncollapsed Ricci limit spaces
were established by Bru\`e, Pigati and Semola, see \cite{BruePigatiSemola}.
Mondino and Perales proved stability of orientations and agreement
between pointed Gromov-Hausdorff and local intrinsic flat limits,
with compatible orientations, for noncollapsed $\mathrm{RCD}$ spaces
and strong Kato limit spaces without boundary, see \cite{MondinoPerales}.

Metric currents also provide the framework for Song's spherical
Plateau problem, formulated using integral currents in quotients of
Hilbert spheres, see \cite{SongSpherical}. Song used this framework in \cite{SongHyperbolic} to
realize spherical volume by area-minimizing currents in suitable
ultralimits, and in \cite{SongEntropy} to prove stability of the volume
entropy inequality for closed hyperbolic manifolds of dimension at
least three. Related geometric stability questions
were addressed by Dong and Song, who in \cite{DongSong} proved a stability theorem for
Euclidean $3$-space in the positive mass theorem.\\

In Euclidean spaces, metric currents with compact support induce classical currents, see \cite[\S 11]{AK}. Ambrosio and Kirchheim asked whether every such current is a Federer-Fleming flat chain. In the subsequent literature, this question became informally known as the \emph{flat chain conjecture}. Schioppa proved the conjecture in dimension one in \cite{SchioppaMetric}. Other proofs and extensions appeared in \cite{AlbBateMar,MarMer,DeMaMarLusin,WarwickGANG,ARBou,BouDeP}. The top-dimensional case follows from the structure theorem of De Philippis and Rindler \cite{DPR}, see also \cite{DeMaMarSolvability}.

Our main result is the following.

\begin{theorem}\label{thm:main}
For every pair of integers $d,k$ with $2\le k<d$, there exists a metric $k$-current in $\R^d$ which is not induced by any real flat $k$-chain.
\end{theorem}

The other dimensions follow from the case $k=2$, $d=3$ by taking products
with cubes; slicing by the added
coordinates proves that non-flatness is preserved by the product.

As explained in \cite{MarMer,DeMaMarLusin,MarchesePDE,DeMaMarSolvability}, the conjecture is connected with bounded-to-Lipschitz Lusin-type solvability for the equation $d\omega=F$ with data prescribed with respect to singular measures, see also \cite{TakacLang}. The current constructed here gives the failure of this solvability statement for $d\omega=F$ with $F$ a $k$-form whenever $1<k<d$.\\

Our construction produces a nonzero $2$-current $T$ in $\R^3$ with finite mass whose support meets every Lipschitz graph over the $xy$-plane in zero $\Hh^2$-measure, while its tangent plane projects surjectively onto the $xy$-plane almost everywhere. These properties are incompatible with flatness. Indeed, flat chains of finite mass in codimension at least one are restrictions of normal currents and, in codimension one, admit a decomposition into multiplicity-one rectifiable currents without loss of mass, see \cite{AlbMarFlat} and \cite[\S 4.5.9]{Federer}. 

Schioppa constructed normal currents supported on purely $2$-unrectifiable sets in codimension greater than one in \cite{SchioppaExamples,SchioppaEuclidean}. Since normal currents are flat chains, those examples do not contradict the flat chain conjecture. They show, instead, that the codimension-one rectifiable decomposition does not extend in general. Understanding Schioppa's construction was an important source of inspiration for our own.\\

We construct a sequence of currents $S_i$ starting from the horizontal
current $(e_x\wedge e_y)\Ll^3\llcorner Q$, where $Q=(0,1)^3$.
At each step we vary the tangent planes by an oscillation of amplitude
$\theta_i$ and then deform the support to create holes in Lipschitz graphs. These two steps are called \emph{oscillation} and \emph{inflation}.
The amplitudes of the oscillation are chosen so that
\begin{equation}\label{eq:theta-schedule-intro}
    \sum_{i=0}^\infty\theta_i=+\infty,
    \qquad
    \sum_{i=0}^\infty\theta_i^{3/2}<\infty,
    \qquad
    \sum_{i=0}^\infty\theta_i^2<\infty.
\end{equation}
The choice $\theta_i=(i+2)^{-1}$ suffices and, of course, the second condition implies the third.
The square summability of the oscillation amplitudes $\theta_i$
allows us to control the masses of the currents along the
construction and ensures that the tangent plane of the limiting
current projects surjectively onto the $xy$-plane almost everywhere, while
the divergence of their sum ensures that its support meets every
Lipschitz graph over the $xy$-plane in zero $\Hh^2$-measure.

Along the iterative construction we also follow two independent
$1$-currents tangent to the $2$-currents. Again, the square
summability of the oscillation amplitudes ensures that in the
limit these currents give two independent directions in the
decomposability bundle of the mass measure of $T$, see \cite{AlbMar1}.
We also prove metric continuity of the limiting boundary
functional $\partial T$. The closability result of
\cite{AlbBateMar} is then used to establish the
Ambrosio-Kirchheim continuity axiom for $T$.\\

In \cite{SchioppaExamples,SchioppaEuclidean}, holes in Lipschitz
surfaces are produced by replacing a multiplicity-one disk with a
branched surface of multiplicity $1/2$, consisting of two sheets
at a distance proportional to the amplitude of the deformation, while preserving
the boundary. Our construction uses a similar separation mechanism,
but in a different form. We first arrange the current
according to a spiral pattern and then inflate the spiral in the
vertical direction. The inflation separates different portions of the
current and produces holes in Lipschitz graphs.

A related construction was announced by M\'ath\'e in \cite{Mathe}, with the aim of constructing a measure in $\R^3$ with two independent Alberti representations and purely $2$-unrectifiable support. We were aware of the general idea behind his construction, but not of its details. In fact, our project began as an attempt to understand how such a construction could be carried out, which led us to develop our own version. The specific geometric pattern of our construction eventually allowed us to go beyond this original goal and obtain the counterexample presented here. A main
additional issue in the present problem is the control of the
boundaries $B_i:=\partial S_i$ of the currents along the iteration. Their
masses are not uniformly bounded, and therefore mass compactness for
the boundaries cannot be used to prove the metric continuity of $T$. This lack of a uniform bound is unavoidable: otherwise, the limiting
$2$-current would be normal. In fact, the boundaries $B_i$ cannot converge in flat norm, even if
their masses are allowed to diverge: such convergence would force
the limiting $2$-current to be a flat chain.

We therefore prove the continuity of the limiting boundary
directly by showing that $(B_n)_n$ converges to a functional $B$
uniformly over all pairs of $1$-Lipschitz functions $f,g$.
The functional $B$ thus inherits the continuity properties of the boundaries $B_n$, although it is not itself a metric
current in the sense of Ambrosio and Kirchheim, since it has infinite mass.
 We continue by sketching how this is carried out.

One of the most crucial estimates relies on almost-orthogonality of a certain sequence of functions. For this to work, the \emph{oscillation} step of our construction must be carried out in a specific way. Namely, suppose we have constructed $S_i$ and now we wish to do the oscillation step. Disregarding a number of technicalities, this basically means we add to the tangent $2$-vector of $S_i$ an oscillating term $a_i e_y\wedge e_z$, where the coefficient $a_i$ is piecewise constant and bounded in absolute value by $\theta_i$. The crucial point is that $a_i$ has zero average with respect to Lebesgue measure on each cube of the grid of mesh $h_i$. Moreover, the coefficients $a_i$ are constant in the $z$ direction within each selected stack.

We estimate $(B_N-B_n)(f,g)$ by summing the differences
$(B_{i+1}-B_i)(f,g)$ for $n\le i<N$. The main contribution to each
difference comes from the change in the $e_y\wedge e_z$ component of the
current during oscillation. Since the tangent planes are graphs over
the $xy$-plane, this contribution can be expressed using only the
contraction $Y_{i+1}=S_{i+1}\llcorner dx$ and the vertical derivatives
of the tests. More precisely, after regularizing the tests and
neglecting suitable errors, we obtain
\begin{equation}\label{e:boundarywithY}
 (B_{i+1}-B_i)(f,g)
 \approx Y_{i+1}(\alpha_i\,df)-Y_{i+1}(\beta_i\,dg).
\end{equation}
Here $\alpha_i$ and $\beta_i$ are obtained by multiplying
the $z$-derivatives of the regularized tests $g$ and $f$,
respectively, by the oscillation coefficient $a_i$ and
then convolving the resulting products with a suitable
kernel.
The symbol $\approx$ denotes
equality up to errors whose absolute values have a summable bound
uniform over the tests. We use metric current notation on the left
and classical current notation on the right.

Unlike the boundaries $B_i$, the contractions $Y_i$ converge in flat
norm to $Y:=T\llcorner dx$. Adding and subtracting $Y$ gives
  \begin{equation}\label{e:boundarylimit}
    \begin{split}
   (B_N-B_n)(f,g)
 &\approx Y\Bigl(\Bigl(\sum_{i=n}^{N-1}\alpha_i\Bigr)df\Bigr)
       -Y\Bigl(\Bigl(\sum_{i=n}^{N-1}\beta_i\Bigr)dg\Bigr)\\
 &\quad+\sum_{i=n}^{N-1}\bigl[
 (Y_{i+1}-Y)(\alpha_i\,df)-(Y_{i+1}-Y)(\beta_i\,dg)
 \bigr].
    \end{split}
 \end{equation}
Once the step from $S_i$ to $S_{i+1}$ is fixed, the uniform norms
and Lipschitz constants of $\alpha_i,\beta_i$ are bounded independently
of the tests. By choosing the parameters of the subsequent steps,
we can make the flat distance from $Y_{i+1}$ to $Y$ as small as
needed. Thus the terms involving $Y_{i+1}-Y$ are summable.

It remains to estimate the sums of $\alpha_i$ and $\beta_i$ against
the same current $Y$. Let $u_i\in\{\alpha_i,\beta_i\}$ and write $\lambda=Y\llcorner dy, \lambda_i = Y_i\llcorner dy$ (and note that these are \emph{not} the mass measures of the currents). The square summability condition \eqref{eq:theta-schedule-intro} implies that we have some $q\in L^2(\lambda)$ such that $Y=q\lambda$, which allows us to take advantage of $L^2$ estimates for $u_i$.

Firstly, the estimate $\lVert u_i\rVert_{L^2(\lambda)}\leq C \theta_i$ is readily available. However, by our very assumption on $\theta_i$, this does not give a summable bound. The way our construction is set up, however, allows us to show that for each $i$ we can find a dyadic scale $r$ such that $u_{i+1}$ has average almost zero over cubes of side length $r$, while $u_i$ and all the preceding functions are nearly constant on each such cube. This means that, up to summable errors, the sequence $u_i$ can be approximated by an orthogonal sequence in $L^2(\lambda)$, allowing us to obtain an estimate of the form
\[
  \left\lVert \sum_{i=n}^{N-1} u_i \right\rVert_{L^2(\lambda)}
  \lesssim
  \left(\sum_{i=n}^{N-1}\theta_i^2\right)^{1/2}
  +\sum_{i=n}^{N-1}\theta_i^{3/2},
\]
whose right-hand side tends to zero as $n\to\infty$,
uniformly in $N\ge n$.

The almost-orthogonality follows from the combination of two facts. Firstly, the oscillation coefficients $a_i$ have zero average in each period. However, in the definition of $u_i$ these are multiplied by the $z$-derivative of the regularization of either $f$ or $g$, which can break the cancellation, due to the fact that the Lipschitz constants of these derivatives are, in principle, unbounded. What allows us to circumvent this is the fact that the oscillation coefficients are constant in the $z$ direction within each selected stack, which allows us to peel the $z$-derivative away using the fundamental theorem of calculus. We can then obtain an estimate depending on the Lipschitz constants of $f$ and $g$, which are bounded.

The main difficulty is that the estimates on the averages are obtained with respect to a weighted Lebesgue measure $\lambda_i^{\rm pc}$ (the scalar coefficient of the piecewise constant approximation $S_i^{\rm pc}$ of $S_i$) but they are needed with respect to $\lambda$ (corresponding to the limiting current $Y$). In order to pass to almost-orthogonality with respect to $\lambda$, one needs to estimate expressions of the form
\begin{equation}
  \int_C u_i\,d(\lambda_{i+1}-\lambda_i^{\rm pc}),
  \qquad
  \int_C u_i\,d(\lambda-\lambda_{i+1}).
\end{equation}
The former may be estimated using the homotopy associated with inflation, while the latter may be estimated by $\max\{\|u_i\|_\infty,\Lip(u_i)\}\mathbb{F}(Y_{i+1}-Y)$. Of course, the Lipschitz constants of $u_i$ may explode as the regularization radii tend to zero. The first estimate can be made summable if the convolution kernels appearing in the definition of $\alpha_i$ and $\beta_i$ are chosen carefully, while the second can be made summable by choosing the parameters of the subsequent steps sufficiently small. It remains to check that the choice of convolution kernels can be made such that the estimate \eqref{e:boundarywithY} remains true. Indeed, the replacement of the contraction of $S_i^{\rm pc}$ by $Y_{i+1}$ requires the convolution kernels not to converge to the Dirac measure too fast, while the approximation of the original tests by the regularized ones requires them to converge sufficiently fast. Due to the summability of $\theta_i$ with power $3/2$ in \eqref{eq:theta-schedule-intro}, there is a ``gap'' of possible regularization radii for which both estimates can be satisfied.

By Cauchy-Schwarz therefore
\begin{equation}
  \left|Y\left(\left(\sum_{i=n}^{N-1}\alpha_i\right)df\right)\right|
  \leq \lVert q \rVert_{L^2(\lambda)}
  \left\lVert\sum_{i=n}^{N-1}\alpha_i\right\rVert_{L^2(\lambda)},
\end{equation}
with the analogous estimate also being true for $g$ and $\beta_i$.
In combination with \eqref{e:boundarylimit} and the preceding estimates, we are able to obtain
\[
  |(B_N-B_n)(f,g)|\le \omega_n
  \qquad(N\ge n),\qquad \omega_n\longrightarrow0,
\]
uniformly over all pairs of $1$-Lipschitz functions $f,g$.
This proves the required continuity of the limiting boundary.

\subsection{Plan of the proof}

We first describe the basic modification which we iterate at different scales. 
In \cref{sec:one-generation}, the modification is performed in a block subdivided into twelve
vertical parallelepipeds, arranged in six columns and two rows in the
$xy$-plane. It replaces a constant tangent $2$-vector by an oscillating one that is constant
on each parallelepiped. The oscillation creates no extra internal boundary
in each row. Between consecutive rows, however, the nonzero
slopes reverse sign, producing as a boundary a vertically oriented $1$-current supported on strips parallel to the $xz$-plane along their common
interface, see \cref{fig:layered} and \cref{fig:boundary}. This structure of the boundary contributions is preserved at each
step and is crucial for \eqref{e:boundarywithY}.

In order to repeat the same construction at the next scale, in \cref{sec:iteration} we first smooth
the current by convolution and then approximate its density and tangent
plane by constants on a fine cubical grid. These approximations can be made arbitrarily accurate in mass.

We then study separately the main properties which have to be preserved
along the iteration: the control of the tangent slopes in \cref{sec:quadratic}, the creation of
holes in Lipschitz graphs and the non-flatness of the limiting current in \cref{sec:holes}, the existence of two independent tangent
$1$-currents in \cref{sec:flat-contractions}, and the uniform estimates for the evaluations of the boundaries on Lipschitz tests in \cref{sec:conditional-metricity}. Finally, we use
these estimates to prove that the limiting current satisfies the
Ambrosio-Kirchheim continuity axiom.

\section*{Acknowledgments}

This research is supported by the Italian Ministry of University and Research (MUR) through the FIS 2 project \textit{SingMeas:"Singular Structures in the Geometry of Measures: decompositions, rigidity and rectifiability"}, project code FIS-2023-02725 (CUP: E53C25001800001). G.A., M.B. and A.M. are members of INdAM-GNAMPA.

\section*{AI statement}
Generative AI models were used in the preparation of this paper for drafting, generating figures and checking proofs. The mathematical ideas and proofs are due to the authors.

\section{Preliminaries}\label{sec:prelim}

\subsection{Classical currents}

Let $\mathcal D^k(\R^d)$ be the space of smooth compactly supported differential $k$-forms. A classical $k$-current is a continuous linear functional on $\mathcal D^k(\R^d)$. Its boundary is the $(k-1)$-current
$\partial T(\omega):=T(d\omega)$.
For a differential form $\omega$, $|\omega(x)|$ denotes its comass
at $x$, and $\|\omega\|_\infty$ the supremum of its comass.
A current has finite mass if there is a finite Radon measure $\mu$ such that
\[
	|T(\omega)|\le \int |\omega|\,d\mu
	\qquad\text{for every }\omega\in\mathcal D^k(\R^d).
\]
The least such measure is denoted by $\|T\|$, and $\M(T):=\|T\|(\R^d)$. Every current of finite mass can be written
\begin{equation}\label{eq:polar-current}
	T=\tau\mu,
	\qquad |\tau|=1\quad\mu\text{-a.e.},
\end{equation}
where $\tau$ is a measurable $k$-vector field and $\mu=\|T\|$.
The formula $T(\omega)=\int\langle\omega,\tau\rangle\,d\mu$
extends evaluation to bounded Borel $k$-forms, and more generally to
forms integrable with respect to $\mu$. A current is normal if both
$T$ and $\partial T$ have finite mass.

For a current $T$ of finite mass and a Borel set $E$, $T\llcorner E$ denotes the restriction of $T$ to $E$. For any classical $k$-current $T$ and smooth $m$-form $\alpha$ with $m\le k$, the contraction $T\llcorner\alpha$ is the $(k-m)$-current defined by
\begin{equation}\label{eq:contraction-definition}
	(T\llcorner\alpha)(\omega):=T(\alpha\wedge\omega).
\end{equation}
Given a sufficiently regular map $\Phi:\R^d\to\R^m$, we denote by $\Phi_\#T$ the push-forward of $T$ according to $\Phi$. We use the standard identities
\[
	\partial(\Phi_\#T)=\Phi_\#(\partial T),
	\qquad
	\M(T\llcorner\alpha)\le \|\alpha\|_\infty\M(T).
\]
If $\alpha$ is a constant $1$-form, then $d\alpha=0$ and the convention
in \eqref{eq:contraction-definition} gives
\begin{equation}\label{eq:contraction-boundary}
	\partial(T\llcorner\alpha)
	=-(\partial T)\llcorner\alpha.
\end{equation}
In particular, contraction by a constant $1$-form maps normal currents to
normal currents. 
We shall also use the identity
\begin{equation}\label{eq:contraction-pushforward}
	(\Phi_\#T)\llcorner\alpha
	=\Phi_\#(T\llcorner\Phi^*\alpha),
\end{equation}
whenever the two sides are defined.
The flat norm of a compactly supported $k$-current $T$ is
\begin{equation}\label{eq:flat-norm}
	\F(T):=\inf\{\M(R)+\M(S):T=R+\partial S\},
\end{equation}
where $R$ and $S$ have dimensions $k$ and $k+1$, respectively. A real flat $k$-chain is an element of the flat completion of compactly supported normal $k$-currents. 
For a smooth compactly supported $k$-form $\omega$, the definition
of flat norm gives
\begin{equation}\label{eq:flat-test-form}
 |T(\omega)|\le
 \max\{\|\omega\|_\infty,\|d\omega\|_\infty\}\,\F(T).
\end{equation}
For each decomposition $T=R+\partial S$, the identity
$T(\omega)=R(\omega)+S(d\omega)$ gives the bound 
\[
|T(\omega)|\le(\M(R)+\M(S))\max\{\|\omega\|_\infty,\|d\omega\|_\infty\}.
\]
Taking the infimum proves the estimate. Note that the estimate
involves not only $\|\omega\|_\infty$ but also $\|d\omega\|_\infty$. We shall also use
\begin{equation}\label{eq:flat-elementary}
	\F(T)\le\M(T),
	\qquad
	\F(\partial T)\le\F(T).
\end{equation}

We refer to
\cite{FedFle,Federer} for the classical theory.

\subsection{Metric currents}

Let $X$ be a complete metric space. A metric $k$-current in the sense of Ambrosio and Kirchheim is a multilinear functional
\[
	T(f,\pi_1,\ldots,\pi_k),
	\qquad
	f\in\operatorname{Lip}_b(X),\quad
	\pi_j\in\operatorname{Lip}(X),
\]
which satisfies the following conditions.
\begin{enumerate}[label=(\roman*)]
	\item If $\pi_j^n\to\pi_j$ pointwise and $\sup_n\Lip(\pi_j^n)<\infty$ for every $j$, then
	      \[
		      T(f,\pi_1^n,\ldots,\pi_k^n)
		      \longrightarrow T(f,\pi_1,\ldots,\pi_k).
	      \]
	\item $T(f,\pi_1,\ldots,\pi_k)=0$ if one of the functions $\pi_j$ is constant on a neighborhood of $\{f\ne0\}$.
	\item There is a finite Borel measure $\mu$ such that
	      \[
		      |T(f,\pi_1,\ldots,\pi_k)|
		      \le \prod_{j=1}^k\Lip(\pi_j)\int|f|\,d\mu.
	      \]
\end{enumerate}
The least measure in (iii) is the mass measure $\|T\|$. The boundary is defined by
\begin{equation}\label{eq:metric-boundary}
	\partial T(f,\pi_1,\ldots,\pi_{k-1})
	:=T(1,f,\pi_1,\ldots,\pi_{k-1}).
\end{equation}
Every normal classical current in Euclidean space has a canonical
metric representative. The same holds for every real flat chain of finite mass, since it is
a limit in mass of normal currents, see \cite[\S 4.1.17]{Federer}. Conversely, a compactly supported metric
current in $\R^d$ induces a classical current, see \cite[\S 11]{AK}.
We use the same notation for a current and its metric representative,
so that for smooth tests
\[
 T(f,\pi_1,\ldots,\pi_k)
 =T(f\,d\pi_1\wedge\cdots\wedge d\pi_k).
\]

We also record a uniform flat estimate for normal cycles. If $K\subset\R^d$ is a compact set and
$Z$ is a normal $1$-current with $\partial Z=0$ and $\spt Z\subset K$,
then
\begin{equation}\label{eq:continuity-flat-test}
 |Z(f,g)|\le C_K\F(Z)
 \qquad(\Lip(f),\Lip(g)\le1).
\end{equation}
Suppose first that $f$ and $g$ are smooth. Fix $p_0\in K$
and a smooth compactly supported function $\chi$ equal to
one on a neighbourhood of $K$. Since $\partial Z=0$ and $\spt Z\subset K$,
we have
\[
 Z(f,g)=Z\bigl(\chi(f-f(p_0))\,dg\bigr),
\]
where again we use metric current notation on the left
and classical current notation on the right. Since $f$ and $g$ are $1$-Lipschitz, the supremum norms
of this form and of its exterior derivative are bounded
by a constant depending only on $K$ and $\chi$.
Thus \eqref{eq:flat-test-form} gives
\eqref{eq:continuity-flat-test}.
For Lipschitz functions $f$ and $g$, the same estimate
follows by smooth approximation, using the mass bound
and the metric continuity of $Z$.

\subsection{Tangent bundles to a measure}

Let $\mu$ be a finite Radon measure on $\R^d$.  We use the auxiliary
bundle introduced in \cite[\S 6]{AlbMar1}.  For $\mu$-almost every $x$,
a vector $v\in\R^d$ belongs to $N(\mu,x)$ if and only if there is a
normal $1$-current $R$ with $\partial R=0$ such that
\begin{equation}\label{eq:auxiliary-bundle}
	\lim_{r\downarrow0}
	\frac{\|R-v\mu\|(B(x,r))}{\mu(B(x,r))}=0.
\end{equation}
By \cite[Theorem~6.4]{AlbMar1}, this auxiliary bundle agrees
$\mu$-almost everywhere with the decomposability bundle defined in
\cite[\S 2.7]{AlbMar1}.  We therefore write $V(\mu,x):=N(\mu,x)$.

Every Lipschitz function $u:\R^d\to\R$ has, for $\mu$-a.e. $x$, a tangential differential
$d_Vu(x):V(\mu,x)\to\R$ which is linear and satisfies
\begin{equation}\label{eq:tangential-diff-bound}
	|d_Vu(x)|\le\Lip(u).
\end{equation}
It is local and satisfies the Leibniz rule. For smooth Lipschitz functions $u$, we have $d_Vu(x)=du(x)|_{V(\mu,x)}$ for $\mu$-almost every $x$. We shall also use the strong locality property
\begin{equation}\label{eq:strong-locality}
	\nu\ll\mu
	\quad\Longrightarrow\quad
	V(\nu,x)=V(\mu,x)
	\quad\text{for }\nu\text{-a.e. }x,
\end{equation}
proved in \cite[Proposition~2.9(i)]{AlbMar1}, and the fact that
\begin{equation}\label{eq:full-bundle-ac}
	V(\mu,x)=\R^d\quad\mu\text{-a.e.}
	\quad\Longrightarrow\quad
	\mu\ll\Ll^d;
\end{equation}
see \cite[Remark~1.7(i)]{AlbMar1}.

For $1\le k<d$, the $k$-tangent bundle $V_k(\mu,x)$ is defined
analogously: for $\mu$-almost every $x$, a vector
$\xi\in\Lambda_k(\R^d)$ belongs to $V_k(\mu,x)$ if and only if there is
a normal $k$-current $R$ with $\partial R=0$ such that
\begin{equation}\label{eq:k-tangent-bundle}
	\lim_{r\downarrow0}
	\frac{\|R-\xi\mu\|(B(x,r))}{\mu(B(x,r))}=0.
\end{equation}
In particular, $V_1(\mu,x)=V(\mu,x)$.  We use the following results from
\cite{AlbMarFlat}:
\begin{enumerate}[label=(\alph*)]
	\item a current $T=\tau\mu$ of finite mass is a real flat $k$-chain if and only if
	      \begin{equation}\label{eq:Vk-characterization}
		      \tau(x)\in V_k(\mu,x)
		      \quad\text{for }\mu\text{-a.e. }x;
	      \end{equation}
	\item every real flat chain of finite mass is the restriction of a normal current to a Borel set;
	\item every real flat $(d-1)$-chain of finite mass in $\R^d$ is an integral of multiplicity-one rectifiable currents without loss of mass.
\end{enumerate}

Finally, the closability theorem Theorem 5.3(i) of \cite{AlbBateMar} gives the following
consequence.  Suppose that $\tau\in L^\infty(\mu;\Lambda_k\R^d)$ is simple for
$\mu$-almost every $x$ and that
\begin{equation}\label{eq:span-in-bundle-prelim}
	\spann\tau(x)\subset V(\mu,x)
	\quad\text{for }\mu\text{-a.e. }x,
\end{equation}
then the functional
\begin{equation}\label{eq:preliminary-tangential-functional}
	(f,\pi_1,\ldots,\pi_k)
	\longmapsto
	\int f\,\langle d_V\pi_1\wedge\cdots\wedge d_V\pi_k,\tau\rangle\,d\mu
\end{equation}
is sequentially continuous in each coordinate function separately under pointwise convergence with uniformly bounded Lipschitz constants.

\subsection{Specific notation}

Set
\[
	Q:=(0,1)^3,
	\qquad
	Q^\infty:=(0,1)^2\times\R.
\]
Write $\pi_{xy}(x,y,z)=(x,y)$ for the projection onto the $xy$-plane.
For a set $E\subset\R^d$ and $r>0$, we write
\begin{equation}\label{eq:neighborhood-notation}
	N_r(E):=\{x\in\R^d:\dist(x,E)<r\}.
\end{equation}
For $s=(s_1,s_2)\in\R^2$, define
\begin{equation}\label{eq:tau-s}
	p_s:=\eX+s_1\eZ,
	\qquad
	q_s:=\eY+s_2\eZ,
	\qquad
	\tau_s:=p_s\wedge q_s.
\end{equation}
The plane $P_s:=\spann\{p_s,q_s\}$ is the graph over the $xy$-plane of the linear function $(x,y)\mapsto s_1x+s_2y$. We use the \emph{tilt map}
\begin{equation}\label{eq:affine-change}
	A_s(x,y,z):=(x,y,z+s_1x+s_2y).
\end{equation}
It maps the horizontal plane $z=0$ onto $P_s$ and preserves the
$xy$-projection. Push-forward by $A_s$ is called \emph{tilting};
push-forward by $A_s^{-1}$ is called \emph{flattening}. We refer to the coordinates before and after applying $A_s$
as the flattened and tilted coordinates, respectively.

\section{The one-stage construction}\label{sec:one-generation}

We start from the ``horizontal'' current
$(\eX\wedge\eY)\Ll^3\llcorner Q^\infty$.
The aim is to create gaps in the support that meet every
Lipschitz graph over the $xy$-plane. We first vary the tangent
planes in a periodic pattern and represent the resulting current
as a superposition of spiraling surfaces. We then deform these surfaces
vertically to open the gaps, while preserving the boundary of
the current obtained in the first step.

\subsection{The oscillation}

Fix an \emph{oscillation amplitude} $\theta$ and a
\emph{refinement width} $w$, such that
\begin{equation}\label{eq:oscillation-parameters}
 0<\theta\le1,\qquad w>0,\qquad w^{-1}\in6\mathbb N.
\end{equation}
A width $w$ as in \eqref{eq:oscillation-parameters} is called \emph{admissible}.
When iterating the construction, we will impose recursive
conditions on the choice of the \emph{refinement widths} $w_i$,
while the sequence of \emph{oscillation amplitudes} $\theta_i$
will be fixed in advance. For
$i,j\in\{0,\ldots,w^{-1}-1\}$, set
\begin{equation}\label{eq:columns-and-rows}
 C_i:=(iw,(i+1)w),\qquad I_j:=(jw,(j+1)w).
\end{equation}
The sets $C_i$ and $I_j$ are called \emph{columns} and \emph{rows}, respectively. Define
\begin{equation}\label{eq:pattern}
	\sigma_w(x)=
	\begin{cases}
		0,  & i\equiv0,2,3,5\pmod6, \\
		+1, & i\equiv1\pmod6,       \\
		-1, & i\equiv4\pmod6,
	\end{cases}
	\qquad x\in C_i,
\end{equation}
and
\[
	\rho_w(y):=(-1)^j
	\qquad y\in I_j.
\]
The \emph{oscillation coefficient} is
\begin{equation}\label{eq:a-theta-w}
	a_{\theta,w}(x,y):=-\frac{\theta}{2}\rho_w(y)\sigma_w(x).
\end{equation}
On either row and over each group of six successive columns starting at $x_0\in6w\Z$,
$(x_0,x_0+6w)$, the values of $a_{\theta,w}$ are
\[
	0,\quad a,\quad 0,\quad 0,\quad -a,\quad 0,
	\qquad |a|=\frac\theta2.
\]
Consequently
\begin{equation}\label{eq:six-column-cancellation}
	\int_{x_0}^{x_0+6w}a_{\theta,w}(x,y)\,dx=0,
	\qquad
	\sup_{x_0\le x\le x_0+6w}
	\left|\int_{x_0}^{x}a_{\theta,w}(t,y)\,dt\right|
	\le \frac{\theta w}{2}.
\end{equation}
Define the tangent $2$-vector field by
\begin{equation}\label{eq:xi-theta-w}
	\xi_{\theta,w}
	:=\eX\wedge\eY+a_{\theta,w}\eY\wedge\eZ
	=(\eX-a_{\theta,w}\eZ)\wedge\eY.
\end{equation}
The \emph{oscillated model current} and its restriction to $Q$ are

\begin{equation}\label{eq:layered-current}
	\mathcal S_{\theta,w}^{\rm osc,\infty}
	:=\xi_{\theta,w}\Ll^3\llcorner Q^\infty,
	\qquad
	\mathcal S_{\theta,w}^{\rm osc}
	:=\mathcal S_{\theta,w}^{\rm osc,\infty}\llcorner Q.
\end{equation}
We will call \emph{oscillation} the operation which turns the current $(e_x\wedge e_y)\Ll^3\llcorner Q^\infty$ into $\mathcal S_{\theta,w}^{\rm osc,\infty}$.\\

\begin{figure}[ht!]
	\centering
\begin{center}
\begin{tikzpicture}[x={(0.76cm,0cm)},y={(0.34cm,0.25cm)},z={(0cm,0.94cm)},line join=round,>=Stealth,scale=.92]
  \draw[thick] (0,0,0)--(6,0,0)--(6,2,0)--(0,2,0)--cycle;
  \draw[thick] (0,0,2)--(6,0,2)--(6,2,2)--(0,2,2)--cycle;
  \draw[thick] (0,0,0)--(0,0,2) (6,0,0)--(6,0,2) (6,2,0)--(6,2,2) (0,2,0)--(0,2,2);
  \foreach \x in {1,2,3,4,5}{
    \draw[gray!60] (\x,0,0)--(\x,2,0)--(\x,2,2);
    \draw[gray!60] (\x,0,0)--(\x,0,2);
    \draw[gray!60] (\x,0,2)--(\x,2,2);
  }
  \draw[gray!60] (0,1,0)--(6,1,0)--(6,1,2)--(0,1,2)--cycle;
  \foreach \x/\dz in {0.5/0,1.5/0.28,2.5/0,3.5/0,4.5/-0.28,5.5/0}{
    \coordinate (A) at ($(\x,0.18,0.72)+(-0.28,0,{-\dz})$);
    \coordinate (B) at ($(\x,0.18,0.72)+(0.28,0,{\dz})$);
    \coordinate (C) at ($(B)+(0,0.56,0)$);
    \coordinate (D) at ($(A)+(0,0.56,0)$);
    \filldraw[fill=blue!8,draw=heading] (A)--(B)--(C)--(D)--cycle;
  }
  \foreach \x/\dz in {0.5/0,1.5/-0.28,2.5/0,3.5/0,4.5/0.28,5.5/0}{
    \coordinate (A) at ($(\x,1.18,1.20)+(-0.28,0,{-\dz})$);
    \coordinate (B) at ($(\x,1.18,1.20)+(0.28,0,{\dz})$);
    \coordinate (C) at ($(B)+(0,0.56,0)$);
    \coordinate (D) at ($(A)+(0,0.56,0)$);
    \filldraw[fill=gray!12,draw=gray!70!black] (A)--(B)--(C)--(D)--cycle;
  }
  \foreach \x/\lab in {0.5/0,1.5/+1,2.5/0,3.5/0,4.5/-1,5.5/0}{\node[below] at (\x,0,0) {$\lab$};}
  \draw[very thick,gray!45] (3,0,0)--(3,2,0)--(3,2,2);
  \node[below=10pt] at (3,0,0) {one period of $\sigma_w$};
  \node[left] at (0,0,2) {$\rho_w=+1$ (front)};
  \node[left] at (0,2,2) {$\rho_w=-1$ (rear)};
  \draw[->,thick] (7.25,0,0)--(8.25,0,0) node[right] {$x$};
  \draw[->,thick] (7.25,0,0)--(7.25,1.20,0) node[above right] {$y$};
  \draw[->,thick] (7.25,0,0)--(7.25,0,0.70) node[above] {$z$};
\end{tikzpicture}
\end{center}
	\caption{One full period of the oscillated model current, made by six columns and two rows.}
	\label{fig:layered}
\end{figure}
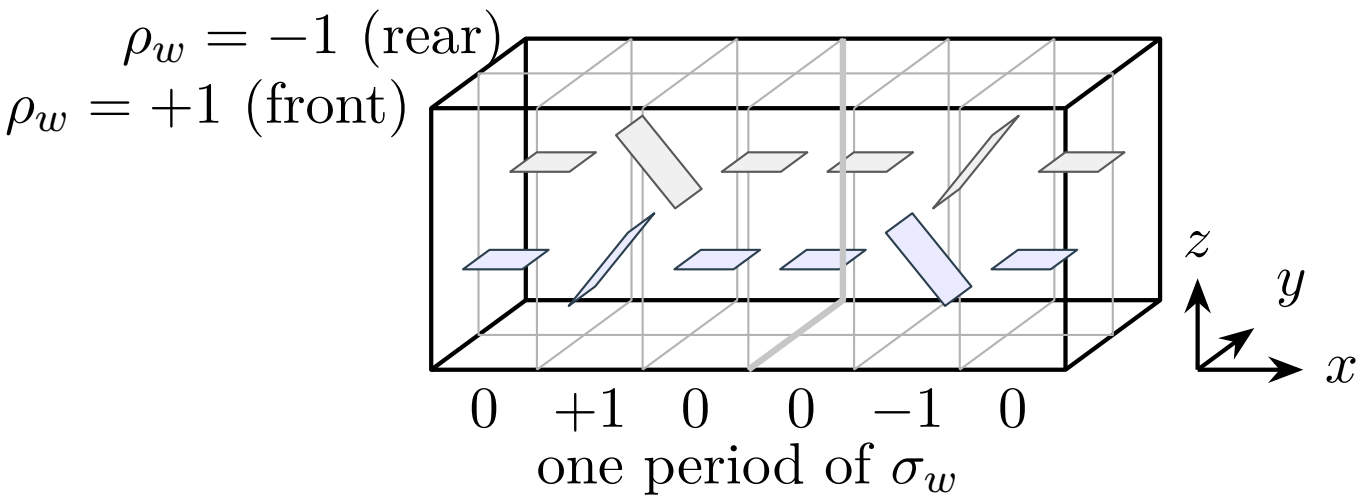

We keep the coefficient of $\eX\wedge\eY$ equal to one; hence the vector field in \eqref{eq:xi-theta-w} is not normalized.
One full six-column, two-row period of $\mathcal S_{\theta,w}^{\rm osc}$ is illustrated in \cref{fig:layered}.

\begin{figure}[ht!]
	\centering
\begin{center}
\begin{tikzpicture}[x={(0.82cm,0cm)},y={(0.36cm,0.27cm)},z={(0cm,1.00cm)},
  line join=round,>=Stealth,scale=.92]
  \draw[thick] (0,0,0)--(6,0,0)--(6,2,0)--(0,2,0)--cycle;
  \draw[thick] (0,0,2)--(6,0,2)--(6,2,2)--(0,2,2)--cycle;
  \draw[thick] (0,0,0)--(0,0,2) (6,0,0)--(6,0,2)
               (6,2,0)--(6,2,2) (0,2,0)--(0,2,2);
  \foreach \x in {1,2,3,4,5}{\draw[gray!60] (\x,0,0)--(\x,2,0)--(\x,2,2);}
  \foreach \yy/\op in {1.35/-1,0.65/1}{
    \foreach \xa/\xb in {0/1,2/3,3/4,5/6}{
      \fill[white] (\xa,\yy,0)--(\xb,\yy,0)--(\xb,\yy,2)--(\xa,\yy,2)--cycle;
      \path[pattern={Lines[angle=45,distance=4pt,line width=.28pt]},pattern color=gray!45]
        (\xa,\yy,0)--(\xb,\yy,0)--(\xb,\yy,2)--(\xa,\yy,2)--cycle;
      \draw[gray!60,densely dashed]
        (\xa,\yy,0)--(\xb,\yy,0)--(\xb,\yy,2)--(\xa,\yy,2)--cycle;
    }
    \foreach \xa/\xb in {1/2,4/5}{
      \fill[red!10,opacity=.9]
        (\xa,\yy,0)--(\xb,\yy,0)--(\xb,\yy,2)--(\xa,\yy,2)--cycle;
      \draw[red!55!black]
        (\xa,\yy,0)--(\xb,\yy,0)--(\xb,\yy,2)--(\xa,\yy,2)--cycle;
    }
    \foreach \x/\sgn in {1.5/1,4.5/-1}{
      \pgfmathtruncatemacro{\dir}{\op*\sgn}
      \ifnum\dir=1
        \draw[->,very thick,red!70!black] (\x,\yy,0.45)--(\x,\yy,1.45);
      \else
        \draw[->,very thick,red!70!black] (\x,\yy,1.55)--(\x,\yy,0.55);
      \fi
    }
  }
  \draw[very thick,gray!45] (3,0,0)--(3,2,0)--(3,2,2);
  \node[anchor=east,fill=white,inner sep=1pt] (frontlabel)
    at (-0.14,0.65,0.18) {$y_j$ (front)};
  \draw[->,gray!70] (frontlabel.east)--(0.08,0.65,0.42);
  \node[anchor=east,fill=white,inner sep=1pt] (rearlabel)
    at (-0.14,1.35,2.16) {$y_{j+1}$ (rear)};
  \draw[->,gray!70] (rearlabel.east)--(0.08,1.35,1.92);
  \node[below=7pt] at (3,0,0)
    {inclined columns: $\sigma_w=+1$ and $\sigma_w=-1$};
  \draw[->,thick] (7.25,0,0)--(8.25,0,0) node[right] {$x$};
  \draw[->,thick] (7.25,0,0)--(7.25,1.10,0) node[above right] {$y$};
  \draw[->,thick] (7.25,0,0)--(7.25,0,0.70) node[above] {$z$};
\end{tikzpicture}
\end{center}
	\caption{The interior boundary on two consecutive row-interfaces is a 1-dimensional current absolutely continuous with respect to $\Hh^2$ on $xz$-strips. The orientation is vertical and reverses both between the two columns with inclined tangent and between consecutive row interfaces. The multiplicity is $\theta$.}
	\label{fig:boundary}
\end{figure}
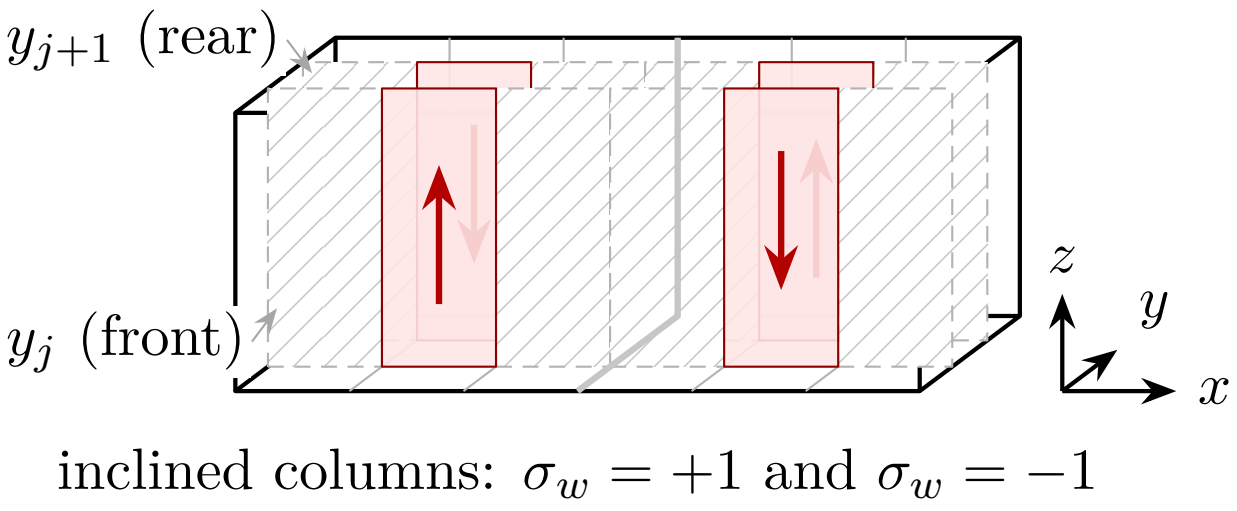

Set $y_j:=jw$ for $1\le j<w^{-1}$. Define the
\emph{interior boundary} by
\begin{equation}\label{eq:interface-all}
		\mathcal I_{\theta,w}
		:=\theta\sum_{j=1}^{w^{-1}-1}(-1)^j\sigma_w(x)\eZ\,
		\Hh^2\llcorner\bigl((0,1)\times\{y_j\}\times(0,1)\bigr).
	\end{equation}
\begin{proposition}[Interior boundary]\label[proposition]{prop:layered-boundary}
The restriction of $\partial\mathcal S_{\theta,w}^{\rm osc}$ to $Q$ is the
interior boundary \eqref{eq:interface-all}. Its restriction
to $\{y=y_j\}\cap Q$ is
\begin{equation}\label{eq:interface-one}
 \theta(-1)^j\sigma_w(x)\eZ\,
 \Hh^2\llcorner((0,1)\times\{y_j\}\times(0,1)).
\end{equation}
\end{proposition}
\begin{proof}
For a smooth $1$-form $\omega$ compactly supported in $Q$, the
horizontal component integrates to zero and
\[
 \partial\mathcal S_{\theta,w}^{\rm osc}(\omega)
 =\int_Qa_{\theta,w}
       (\partial_y\omega_z-\partial_z\omega_y)\,d\Ll^3.
\]
The function $a_{\theta,w}$ is independent of $z$ and, by
\eqref{eq:a-theta-w}, its jump across $y=y_j$ is
$-\theta(-1)^j\sigma_w(x)$. Integration by parts in $y$ therefore
gives \eqref{eq:interface-one}; summing over all interfaces between consecutive rows gives
\eqref{eq:interface-all}.
\end{proof}
The interior boundary $\mathcal I_{\theta,w}$ in \eqref{eq:interface-all} is illustrated in \cref{fig:boundary}.

\subsection{Six-cell blocks and translated sheets}\label{sec:six-cell-blocks}

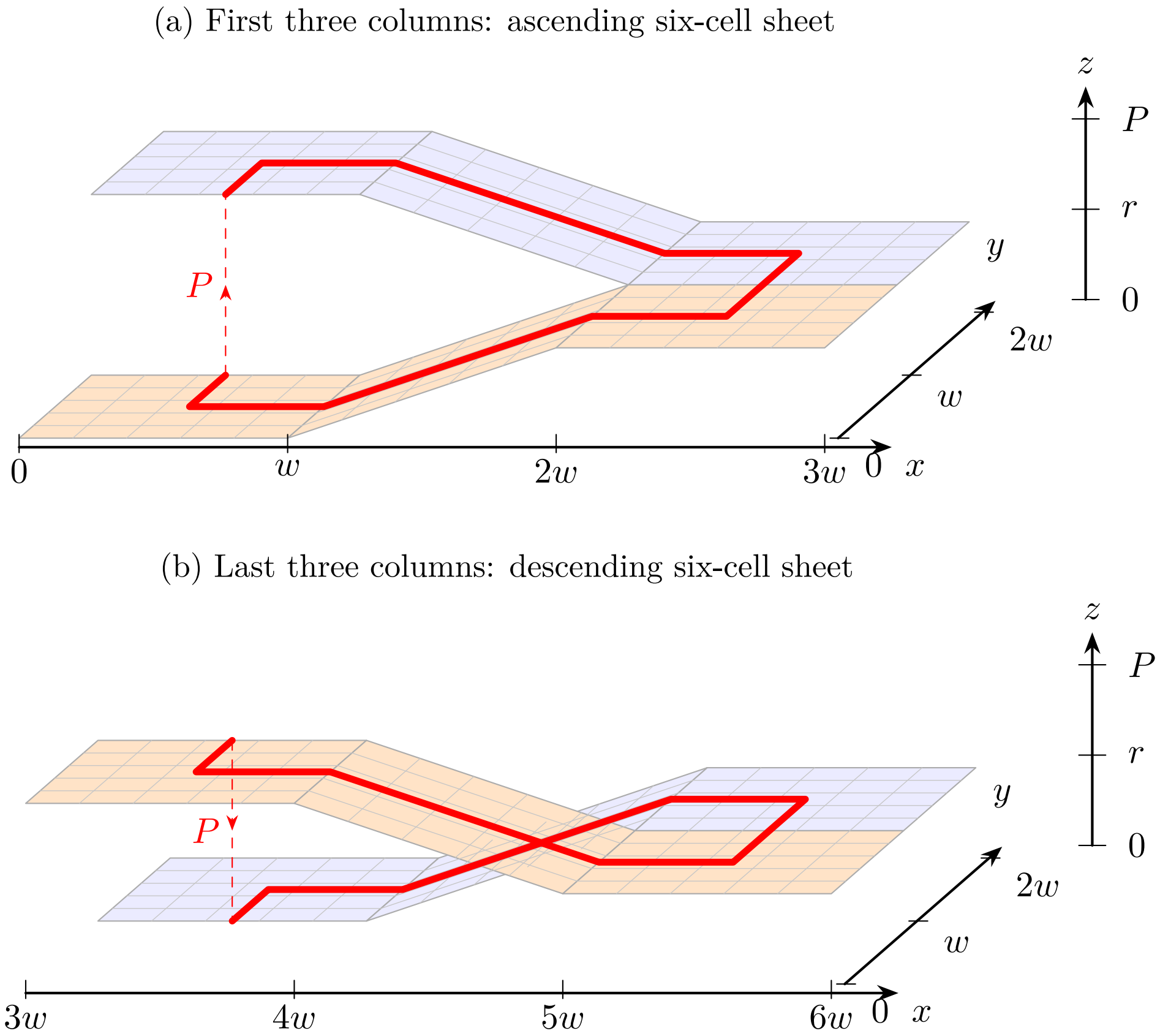
\begin{figure}[!htb]
	\centering
\begingroup
\setlength{\tabcolsep}{0pt}
\begin{center}

\begin{tikzpicture}[x={(2.90cm,0cm)},y={(0.78cm,0.68cm)},z={(0cm,1.95cm)},
  line join=round,line cap=round,>=Stealth]
  \node[anchor=west,font=\small] at (-0.18,2.35,1.48)
    {(a) First three columns: ascending six-cell sheet};

  \filldraw[fill=blue!8,draw=gray!65] (0,1,1)--(1,1,1)--(1,2,1)--(0,2,1)--cycle;
  \filldraw[fill=blue!8,draw=gray!65] (1,1,1)--(2,1,.5)--(2,2,.5)--(1,2,1)--cycle;
  \filldraw[fill=blue!8,draw=gray!65] (2,1,.5)--(3,1,.5)--(3,2,.5)--(2,2,.5)--cycle;
  \filldraw[fill=orange!22,draw=gray!65] (0,0,0)--(1,0,0)--(1,1,0)--(0,1,0)--cycle;
  \filldraw[fill=orange!22,draw=gray!65] (1,0,0)--(2,0,.5)--(2,1,.5)--(1,1,0)--cycle;
  \filldraw[fill=orange!22,draw=gray!65] (2,0,.5)--(3,0,.5)--(3,1,.5)--(2,1,.5)--cycle;

  \foreach \yy in {0.2,0.4,0.6,0.8}{
    \draw[gray!45,line width=.25pt] (0,\yy,0)--(1,\yy,0)--(2,\yy,.5)--(3,\yy,.5);
  }
  \foreach \yy in {1.2,1.4,1.6,1.8}{
    \draw[gray!45,line width=.25pt] (0,\yy,1)--(1,\yy,1)--(2,\yy,.5)--(3,\yy,.5);
  }
  \foreach \xx in {.2,.4,.6,.8}{
    \draw[gray!45,line width=.25pt] (\xx,0,0)--(\xx,1,0);
    \draw[gray!45,line width=.25pt] (\xx,1,1)--(\xx,2,1);
  }
  \foreach \xx in {1.2,1.4,1.6,1.8}{
    \pgfmathsetmacro{\zz}{.5*(\xx-1)}
    \draw[gray!45,line width=.25pt] (\xx,0,\zz)--(\xx,1,\zz);
    \pgfmathsetmacro{\zr}{1-\zz}
    \draw[gray!45,line width=.25pt] (\xx,1,\zr)--(\xx,2,\zr);
  }
  \foreach \xx in {2.2,2.4,2.6,2.8}{
    \draw[gray!45,line width=.25pt] (\xx,0,.5)--(\xx,1,.5);
    \draw[gray!45,line width=.25pt] (\xx,1,.5)--(\xx,2,.5);
  }

  \draw[red,line width=2.1pt]
    (.5,1,0)--(.5,.5,0)--(1,.5,0)--(2,.5,.5)--(2.5,.5,.5)--
    (2.5,1.5,.5)--(2,1.5,.5)--(1,1.5,1)--(.5,1.5,1)--(.5,1,1);

  \draw[->,thick] (0,0,-.05)--(3.25,0,-.05) node[below right] {$x$};
  \foreach \xx/\lab in {0/0,1/w,2/2w,3/3w}{
    \draw (\xx,0,-.08)--(\xx,0,.02) node[below=4pt] {$\lab$};
  }
  \draw[->,thick] (3.05,0,0)--(3.05,2.18,0) node[above=8pt] {$y$};
  \foreach \yy/\lab in {0/0,1/w,2/2w}{
    \draw (3.02,\yy,0)--(3.09,\yy,0) node[below right=1pt] {$\lab$};
  }
  \draw[->,thick] (3.38,2.20,0)--(3.38,2.20,1.18) node[above] {$z$};
  \foreach \zz/\lab in {0/0,.5/r,1/P}{
    \draw (3.33,2.20,\zz)--(3.43,2.20,\zz) node[right=3pt] {$\lab$};
  }
  \draw[
  red, thin, dashed,
  postaction={decorate},
  decoration={
    markings,
    mark=at position 0.5 with {\arrow{>}}
  }
] (.5,1,0) -- (.5,1,1);
\node[red, left] at (.5,1,.5) {$P$};
\end{tikzpicture}

\vspace{1.2em}

\begin{tikzpicture}[x={(2.90cm,0cm)},y={(0.78cm,0.68cm)},z={(0cm,1.95cm)},
  line join=round,line cap=round,>=Stealth]
  \node[anchor=west,font=\small] at (-0.18,2.35,1.48)
    {(b) Last three columns: descending six-cell sheet};

  \filldraw[fill=blue!8,draw=gray!65] (0,1,0)--(1,1,0)--(1,2,0)--(0,2,0)--cycle;
  \filldraw[fill=blue!8,draw=gray!65] (1,1,0)--(2,1,.5)--(2,2,.5)--(1,2,0)--cycle;
  \filldraw[fill=blue!8,draw=gray!65] (2,1,.5)--(3,1,.5)--(3,2,.5)--(2,2,.5)--cycle;
  \filldraw[fill=orange!22,draw=gray!65] (0,0,1)--(1,0,1)--(1,1,1)--(0,1,1)--cycle;
  \filldraw[fill=orange!22,draw=gray!65] (1,0,1)--(2,0,.5)--(2,1,.5)--(1,1,1)--cycle;
  \filldraw[fill=orange!22,draw=gray!65] (2,0,.5)--(3,0,.5)--(3,1,.5)--(2,1,.5)--cycle;

  \foreach \yy in {0.2,0.4,0.6,0.8}{
    \draw[gray!45,line width=.25pt] (0,\yy,1)--(1,\yy,1)--(2,\yy,.5)--(3,\yy,.5);
  }
  \foreach \yy in {1.2,1.4,1.6,1.8}{
    \draw[gray!45,line width=.25pt] (0,\yy,0)--(1,\yy,0)--(2,\yy,.5)--(3,\yy,.5);
  }
  \foreach \xx in {.2,.4,.6,.8}{
    \draw[gray!45,line width=.25pt] (\xx,0,1)--(\xx,1,1);
    \draw[gray!45,line width=.25pt] (\xx,1,0)--(\xx,2,0);
  }
  \foreach \xx in {1.2,1.4,1.6,1.8}{
    \pgfmathsetmacro{\zz}{1-.5*(\xx-1)}
    \draw[gray!45,line width=.25pt] (\xx,0,\zz)--(\xx,1,\zz);
    \pgfmathsetmacro{\zr}{1-\zz}
    \draw[gray!45,line width=.25pt] (\xx,1,\zr)--(\xx,2,\zr);
  }
  \foreach \xx in {2.2,2.4,2.6,2.8}{
    \draw[gray!45,line width=.25pt] (\xx,0,.5)--(\xx,1,.5);
    \draw[gray!45,line width=.25pt] (\xx,1,.5)--(\xx,2,.5);
  }

  \draw[red,line width=2.1pt]
    (.5,1,1)--(.5,.5,1)--(1,.5,1)--(2,.5,.5)--(2.5,.5,.5)--
    (2.5,1.5,.5)--(2,1.5,.5)--(1,1.5,0)--(.5,1.5,0)--(.5,1,0);

  \draw[->,thick] (0,0,-.05)--(3.25,0,-.05) node[below right] {$x$};
  \foreach \xx/\lab in {0/3w,1/4w,2/5w,3/6w}{
    \draw (\xx,0,-.08)--(\xx,0,.02) node[below=4pt] {$\lab$};
  }
  \draw[->,thick] (3.05,0,0)--(3.05,2.18,0) node[above=8pt] {$y$};
  \foreach \yy/\lab in {0/0,1/w,2/2w}{
    \draw (3.02,\yy,0)--(3.09,\yy,0) node[below right=1pt] {$\lab$};
  }
  \draw[->,thick] (3.38,2.20,0)--(3.38,2.20,1.18) node[above] {$z$};
  \foreach \zz/\lab in {0/0,.5/r,1/P}{
    \draw (3.33,2.20,\zz)--(3.43,2.20,\zz) node[right=3pt] {$\lab$};
  }
  \draw[
  red, thin, dashed,
  postaction={decorate},
  decoration={
    markings,
    mark=at position 0.5 with {\arrow{>}}
  }
] (.5,1,1) -- (.5,1,0);
\node[red, left] at (.5,1,.5) {$P$};
\end{tikzpicture}
\end{center}
\endgroup
	\caption{One period of the sheets in the ascending and descending blocks.}
	\label{fig:spiral}
\end{figure}

A set $C_i\times I_j$ is called a \emph{cell}.
\begin{definition}[Six-cell blocks]\label[definition]{def:six-cell-blocks}
	Fix a base point $(x_0,y_0)$ for a translated copy of the periodic grid.  For
	$\ell,m\in\Z$, define
	\begin{align}
		D^+_{\ell,m}(x_0,y_0)
		 & :=(x_0+6\ell w,x_0+(6\ell+3)w)
		\times(y_0+2mw,y_0+(2m+2)w),
		\label{eq:ascending-block-base}      \\
		D^-_{\ell,m}(x_0,y_0)
		 & :=(x_0+(6\ell+3)w,x_0+(6\ell+6)w)
		\times(y_0+2mw,y_0+(2m+2)w).
		\label{eq:descending-block-base}
	\end{align}
	Thus $D^+_{\ell,m}(x_0,y_0)$ consists of the first three
	columns and the two rows in the corresponding six-column period, whereas
	$D^-_{\ell,m}(x_0,y_0)$ consists precisely of the last three columns and
	the same two rows.  Only rectangles of these two forms are called
	\emph{six-cell blocks}.
Those with superscript $+$ are the \emph{ascending blocks};
those with superscript $-$ are the \emph{descending blocks}. The reason for this terminology will become clear shortly.
\end{definition}
Set
\[
	D^+:=D^+_{0,0}(0,0)=(0,3w)\times(0,2w),
	\qquad
	D^-:=D^-_{0,0}(0,0)=(3w,6w)\times(0,2w).
\]
We use the abbreviations $\beta:=\theta/2$,
$r:=\theta w/2$ and $P:=\theta w$ they introduce no additional
parameter. We refer to $P$ as the vertical period.
Define
$\psi:[0,3w]\to[0,r]$ by
\begin{equation}\label{eq:psi}
	\psi(x)=
	\begin{cases}
		0,          & 0\le x\le w,  \\
		\beta(x-w), & w\le x\le2w,  \\
		r,          & 2w\le x\le3w.
	\end{cases}
\end{equation}
The \emph{inner rectangle} is
\begin{equation}\label{eq:inner-rectangle}
	R_*:=\left[\frac w2,\frac{5w}{2}\right]
	\times\left[\frac w2,\frac{3w}{2}\right].
\end{equation}
Define a continuous polygonal curve
$\gamma:[0,6w]\to\R^3$
by concatenating the following polygonal arcs
\begin{align}
	\gamma_1(t) & =\left(\frac w2,w-t,0\right),
	            &                                    & 0\le t\le\frac w2,\nonumber                       \\
	\gamma_2(t) & =\left(t,\frac w2,\psi(t)\right),
	            &                                    & \frac w2\le t\le\frac{5w}{2},\nonumber            \\
	\gamma_3(t) & =\left(\frac{5w}{2},t-2w,r\right),
	            &                                    & \frac{5w}{2}\le t\le\frac{7w}{2},\label{eq:gamma} \\
	\gamma_4(t) & =\left(6w-t,\frac{3w}{2},
	P-\psi(6w-t)\right),
	            &                                    & \frac{7w}{2}\le t\le\frac{11w}{2},\nonumber       \\
	\gamma_5(t) & =\left(\frac w2,7w-t,P\right),
	            &                                    & \frac{11w}{2}\le t\le6w.\nonumber
\end{align}
The curve $\gamma$ is illustrated in red color in  \cref{fig:spiral} part (a).
Its $xy$-projection parametrizes $\partial R_*$ once counterclockwise, and
\begin{equation}\label{eq:gamma-endpoints}
	\gamma(6w)=\gamma(0)+P\eZ.
\end{equation}
The \emph{spiral curve} is defined by
\begin{equation}\label{eq:spiral-curve}
	\Gamma_{\rm sp}:=\bigcup_{j\in\Z}
	(\operatorname{Im}\gamma+jP\eZ)
\end{equation}
It is a connected periodic polygonal curve.

The \emph{ascending sheet} $\Sigma^+$ is the locally integral current of multiplicity one supported on

\begin{equation}\label{eq:ascending-sheet-support}
	\begin{split}
		 & \{(x,y,\psi(x)+jP):0<x<3w,\ 0<y<w,\ j\in\Z\} \\
		 & \quad\cup
		\{(x,y,P-\psi(x)+jP):0<x<3w,\ w<y<2w,\ j\in\Z\},
	\end{split}
\end{equation}
with the orientation whose projection onto the $xy$-plane is positive.
Its unit, orienting $2$-vector is $\xi_{\theta,w}/|\xi_{\theta,w}|$
from \eqref{eq:xi-theta-w} almost everywhere on these graphs.
The name ascending block reflects the fact that the spiral curve
rises by one vertical period $P$ after a circuit of $\partial R_*$.
The descending sheet below reverses this behavior.

For $3w<x<6w$, put $\psi^-(x):=\psi(6w-x)$.  The \emph{descending sheet} $\Sigma^-$ is the locally integral current of multiplicity one carried by

\begin{equation}\label{eq:descending-sheet-support}
	\begin{split}
		 & \{(x,y,\psi^-(x)+jP):3w<x<6w,\ 0<y<w,\ j\in\Z\} \\
		 & \quad\cup
		\{(x,y,P-\psi^-(x)+jP):3w<x<6w,\ w<y<2w,\ j\in\Z\},
	\end{split}
\end{equation}
with the orientation whose projection onto the $xy$-plane is positive.
Again, the unit, orienting $2$-vector is $\xi_{\theta,w}/|\xi_{\theta,w}|$
almost everywhere.
Define
\[
	R(x,y,z):=(6w-x,y,z),
	\qquad
	\gamma^-(t):=R(\gamma(6w-t)),\quad 0\le t\le6w.
\]
The curve $\gamma^-$ is illustrated in red color in Figure \ref{fig:spiral} part (b).
The $xy$-projection of $\gamma^-$ parametrizes the boundary of the reflection of $R_*$, namely $[\frac{7w}{2}, \frac{11w}{2}]\times [\frac{w}{2}, \frac{3w}{2}]$, once
counterclockwise, while
$\gamma^-(6w)=\gamma^-(0)-P\eZ$.  Thus the corresponding periodic curve
decreases by one vertical period $P$ in a circuit, explaining the name descending block.

\begin{figure}[ht!]
	\centering
\begin{center}
    \begin{tikzpicture}[x=2.05cm,y=1.60cm,>=Stealth,line join=round]

  \fill[orange!22] (0,0) rectangle (6,1);
  \fill[blue!8] (0,1) rectangle (6,2);
  \draw[thick] (0,0) rectangle (6,2);
  \draw[thick] (0,1)--(6,1);
  \foreach \xx in {1,2,3,4,5}{\draw[gray!65,densely dashed] (\xx,0)--(\xx,2);}
  \draw[thick] (3,0)--(3,2);

  \draw[red,line width=1.8pt] (.5,1)--(.5,.5)--(2.5,.5)--(2.5,1.5)--(.5,1.5)--(.5,1);
  \draw[red,line width=1.8pt] (3.5,1)--(3.5,.5)--(5.5,.5)--(5.5,1.5)--(3.5,1.5)--(3.5,1);
  \fill[red] (.5,1) circle (1.8pt);
  \fill[red] (3.5,1) circle (1.8pt);

  \node[font=\small] at (1.5,1.77) {ascending block};
  \node[font=\small] at (4.5,1.77) {descending block};
  \node[font=\small,anchor=east] at (5.86,1.26) {rear row};
  \node[font=\small,anchor=east] at (5.86,.74) {front row};
  \node[red!80!black] at (1.5,.22) {$+P$};
  \node[red!80!black] at (4.5,.22) {$-P$};

  \foreach \xx/\lab in {.5/0,1.5/{+1},2.5/0,3.5/0,4.5/{-1},5.5/0}{
    \node[below=5pt] at (\xx,0) {$\lab$};
  }
  \foreach \xx/\lab in {0/0,1/w,2/2w,3/3w,4/4w,5/5w,6/6w}{
    \draw (\xx,0)--(\xx,-.06) node[below=17pt] {$\lab$};
  }
  \node[left] at (0,0) {$0$};
  \node[left] at (0,1) {$w$};
  \node[left] at (0,2) {$2w$};
  \node[rotate=90] at (-.52,1) {$y$};
  \node[below=31pt] at (3,0) {$x$};
\end{tikzpicture}
\end{center}
	\caption{The ascending and descending six-cell blocks in one
six-column period, with the $xy$-projections of their
spiral curves shown in red.}
	\label{fig:topview}
\end{figure}
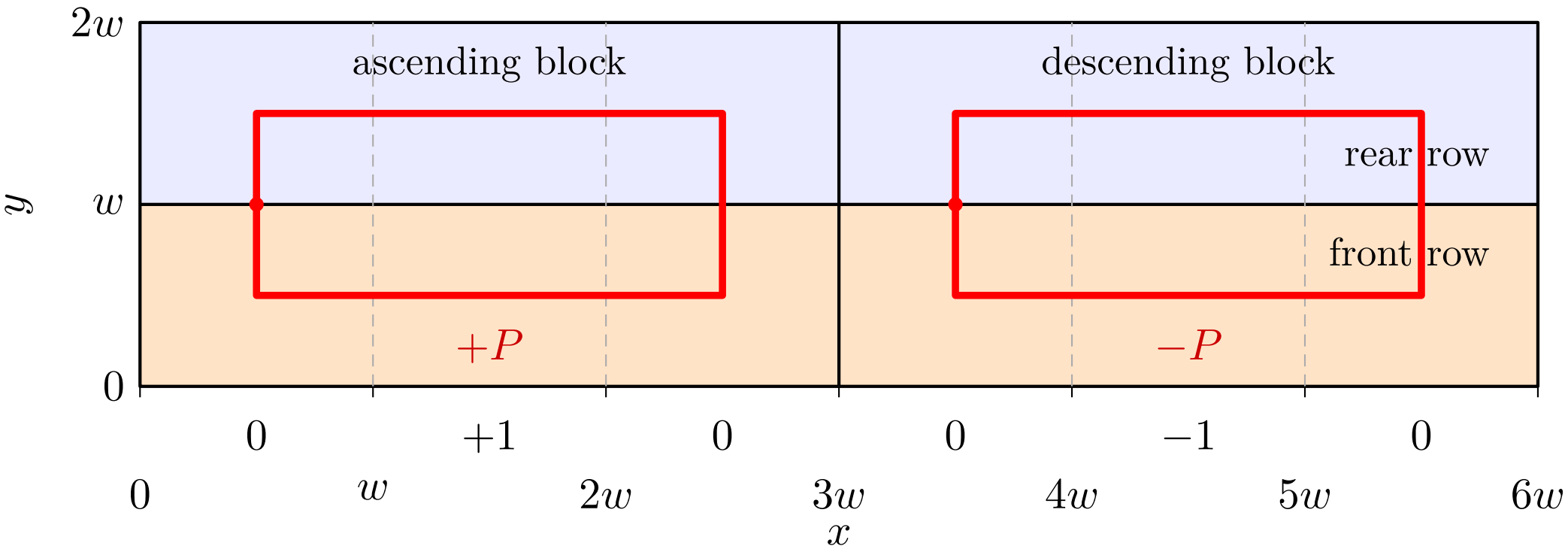

The same terminology is used for the translated blocks in
Definition~\ref{def:six-cell-blocks}.
Figure~\ref{fig:topview} shows the ascending and descending
six-cell blocks, together with the projections of their
spiral curves onto the $xy$-plane.

Next we show that the currents defined by \eqref{eq:layered-current}
can be represented as superpositions of vertical translations of the
integral currents $\Sigma^\pm$ defined above.
The \emph{vertical translation} by $c\in\R$ is
\begin{equation}\label{eq:vertical-translation}
 \mathcal T_c(x,y,z):=(x,y,z+c).
\end{equation}

The \emph{translated sheets}, for $c\in\R$, are

			\[
				\Sigma_c^+:=(\mathcal T_c)_\#\Sigma^+,
				\qquad
				\Sigma_c^-:=(\mathcal T_c)_\#\Sigma^-.
			\]

			Because $\Sigma_{c+P}^{\pm}=\Sigma_c^{\pm}$, the translation
parameter is understood modulo $P$. We choose its unique
representative $v\in(-r,r]$.

			It is useful to recover this representative from a point in $\R^3$.  First, we define
			\begin{align}
				h^+(x,y) & :=
				\begin{cases}
					\psi(x),   & 0<y<w,  \\
					P-\psi(x), & w<y<2w,
				\end{cases}
				         &    & (x,y)\in D^+,\nonumber \\
				h^-(x,y) & :=
				\begin{cases}
					\psi^-(x),   & 0<y<w,  \\
					P-\psi^-(x), & w<y<2w,
				\end{cases}
				         &    & (x,y)\in D^-.
				\label{eq:vertical-height-functions}
			\end{align}
			Then, for either sign, we set
			\begin{equation}\label{eq:vertical-coordinate}
				\chi^\pm(x,y,z):=[z-h^\pm(x,y)]_P\in(-r,r],
			\end{equation}
			where $[\cdot]_P$ denotes the representative modulo $P$ in $(-r,r]$.
In the interior of each row,
\[
	\spt\Sigma_v^\pm=\{\chi^\pm=v\}.
\]
For $j\in\Z$, define the \emph{complete vertical cell}
\begin{equation}\label{eq:complete-vertical-cell}
	\mathcal Z_j^\pm
	:=\bigl\{(x,y,z)\in D^\pm\times\R:\ y\ne w,\ 
	h^\pm(x,y)-r+jP<z<h^\pm(x,y)+r+jP\bigr\}.
\end{equation}
Over each row, the lower and upper parts of its boundary
are obtained by vertically translating the corresponding
portion of $\Sigma^\pm$ by $v=-r$ and $v=r$, respectively.

The translated sheets $\Sigma_c^+$ and $\Sigma_c^-$ for $c=0$ are illustrated in \cref{fig:spiral}.

The \emph{common face} of the two blocks is
\begin{equation}\label{eq:common-face}
 F:=\{3w\}\times(0,2w)\times\R.
\end{equation}

\begin{proposition}[Superposition of the sheets]\label[proposition]{prop:spiral-superposition}
	As currents in $D^+\times\R$,
	\begin{equation}\label{eq:spiral-superposition}
		\mathcal S_{\theta,w}^{\rm osc,\infty}\llcorner(D^+\times\R)
		=\int_0^P\Sigma_c^+\,dc.
	\end{equation}
	The analogous identity holds on $D^-\times\R$ with $\Sigma_c^-$.
On the common face \eqref{eq:common-face},

	\[
		\partial\!\left(
		\mathcal S_{\theta,w}^{\rm osc,\infty}\llcorner(D^+\times\R)
		\right)\llcorner F
		=
		-
		\partial\!\left(
		\mathcal S_{\theta,w}^{\rm osc,\infty}\llcorner(D^-\times\R)
		\right)\llcorner F.
	\]
	Hence the boundary of
	$\mathcal S_{\theta,w}^{\rm osc,\infty}\llcorner
		\bigl((D^+\cup D^-)\times\R\bigr)$ vanishes on $F$.
\end{proposition}

\begin{proof}
	On the front row of $D^+$, the current $\Sigma_c^+$ is induced by the union of the graphs of $z=\psi(x)+c+jP, j\in\Z$. Its oriented tangent $2$-vector is
	\[
		(\eX+\psi'(x)\eZ)\wedge\eY
		=\eX\wedge\eY-\psi'(x)\eY\wedge\eZ.
	\]
	Integration in $c\in[0,P)$ covers every value of $z$ once. Since $\psi'=\beta$ on the middle column and vanishes on the other two columns, the resulting density is the restriction of \eqref{eq:xi-theta-w} to the front row. On the rear row the graphs are $z=P-\psi(x)+c+jP, j\in\Z$, and the sign of the coefficient of $\eY\wedge\eZ$ is reversed, as required by $\rho_w=-1$. This proves \eqref{eq:spiral-superposition}. The reflected calculation gives the identity on $D^-$. Since both currents have the same density $\eX\wedge\eY$ in a neighbourhood of $F$ on their respective sides, their boundary
contributions along the common face cancel.
\end{proof}

\subsection{The inflation}

\begin{figure}[H]
	\centering
	\input{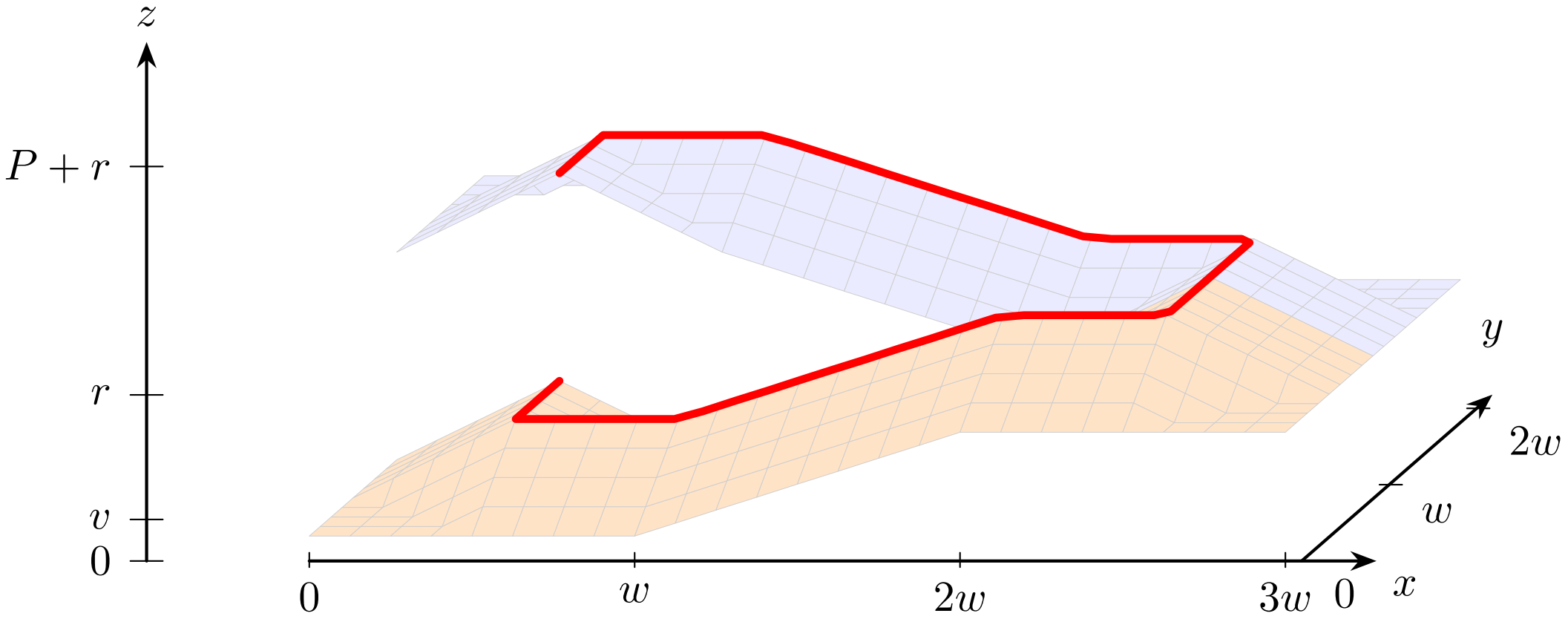}
	\caption{The vertical deformation $\Sigma_v^{\rm infl,+}$ of one translated sheet $\Sigma^+_v$.}
	\label{fig:bump}
\end{figure}

For $p=(x,y,z)$ and $p'=(x',y',z')$, define the \emph{weighted Manhattan distance}
\begin{equation}\label{eq:weighted-Manhattan}
	d_M(p,p')
	:=\frac{|x-x'|}{w}+\frac{|y-y'|}{w}+\frac{|z-z'|}{P}.
\end{equation}
The \emph{inflation bump}, on $\spt\Sigma^+$, is

\begin{equation}\label{eq:Manhattan-bump}
	m(p):=\bigl(1-2d_M(p,\Gamma_{\rm sp})\bigr)_+,
	\qquad
	d_M(p,\Gamma_{\rm sp}):=\inf_{q\in\Gamma_{\rm sp}}d_M(p,q).
\end{equation}
Thus $m=1$ on $\Gamma_{\rm sp}$. By
\eqref{eq:ascending-sheet-support} and the periodicity
of $\Sigma^+$, the boundary contributions along $y=w$
cancel wherever $\psi=0$ or $\psi=r$. Hence
\[
 \spt\partial\Sigma^+
 \subset
 (\partial D^+\times\R)
 \cup([w,2w]\times\{w\}\times\R).
\]
For every $p$ in this set and every $p'\in\Gamma_{\rm sp}$,
the sum of the first two terms in
\eqref{eq:weighted-Manhattan} is at least $1/2$, by the definition of $R_*$ in
\eqref{eq:inner-rectangle}.
Thus $m=0$ on $\spt\partial\Sigma^+$.
For $p\in\spt\Sigma^+$, define the \emph{inflation maps}

\begin{align}\label{eq:inflation-maps}
	\Phi_v^+(p+v\eZ)
	 & :=p+\bigl[v+(r-v)m(p)\bigr]\eZ,
	 &                                 & 0<v<r,           \\
	\Phi_v^-(p+v\eZ)
	 & :=p+\bigl[v-(r+v)m(p)\bigr]\eZ,
	 &                                 & -r<v<0.\nonumber
\end{align}
The formulas extend continuously to $v=r$ and $v=-r$, where the maps are
the identity.  In each row of $\mathcal Z_j^+$, the same formulas give a
Lipschitz map on each of $\{\chi^+>0\}$ and $\{\chi^+<0\}$,
where $\mathcal Z_j^+$ and $\chi^+$ are defined in
\eqref{eq:complete-vertical-cell} and \eqref{eq:vertical-coordinate}.
Set
\[
 v(x,y,z):=\chi^+(x,y,z),\qquad
 p(x,y,z):=(x,y,z)-v(x,y,z)\eZ
 \in\spt\Sigma_0^+.
\]
We use the same symbols for these two maps.
The \emph{inflated sheets} are
\begin{equation}
    \label{eq:sigmatilda}
	\Sigma_v^{\rm infl,+}:=
	\begin{cases}
		(\Phi_v^+)_\#\Sigma_v^+, & 0<v<r,  \\
		(\Phi_v^-)_\#\Sigma_v^+, & -r<v<0,
	\end{cases}
\end{equation}
The reflected inflated sheets are denoted by $\Sigma_v^{\rm infl,-}$.
On $D^+\times\R$ we define
\begin{equation}\label{eq:inflated-current}
 \mathcal S_{\theta,w}^{\rm infl,\infty,+}
 :=\int_{-r}^{r}\Sigma_v^{\rm infl,+}\,dv.
\end{equation}
The current $\mathcal S_{\theta,w}^{\rm infl,\infty,-}$
on $D^-\times\R$ is defined by the reflected construction.
Translating these two currents over all ascending and
descending blocks gives the \emph{inflated model current}
$\mathcal S_{\theta,w}^{\rm infl,\infty}$ on $Q^\infty$.
We call \emph{inflation} the operation which turns the
oscillated model current $\mathcal S_{\theta,w}^{\rm osc,\infty}$
into $\mathcal S_{\theta,w}^{\rm infl,\infty}$.
The vertical deformation $\Sigma_v^{\rm infl,+}$ of $\Sigma^+_v$ defined in \eqref{eq:sigmatilda} is illustrated in \cref{fig:bump}. 

\begin{lemma}[Height of the inflation]\label[lemma]{lem:inflation-gap}
	For every $p\in\spt\Sigma^+$,
	\begin{equation}\label{eq:gap-inclusion}
		\{\Phi_v^+(p+v\eZ):0<v<r\}\cup
		\{\Phi_v^-(p+v\eZ):-r<v<0\}
		\subset
		p+\bigl([-r,-rm(p)]\cup[rm(p),r]\bigr)\eZ.
	\end{equation}
	Consequently
	\begin{equation}\label{eq:gap-segment}
		\bigl(p+(-rm(p),rm(p))\eZ\bigr)
		\cap\spt\mathcal S_{\theta,w}^{\rm infl,\infty,+}
		=\varnothing.
	\end{equation}
	If $m(p)\ge1/2$, the omitted segment has length at least $P/2$.
\end{lemma}

\begin{proof}
	The inclusions follow directly from \eqref{eq:inflation-maps}, since the
	vertical displacement from $p$ ranges in $[rm(p),r]$ for $v>0$ and in
	$[-r,-rm(p)]$ for $v<0$. In the interior of a row the vertical
fiber of $\spt\Sigma^+$ is a translate of $P\Z$. At $y=w$
the two rows give the same fiber wherever $m(p)>0$, since
$\psi=0$ or $\psi=r$ there. The interval in
\eqref{eq:gap-segment} therefore misses the closures of all the
inflated sheets. Its length is $2rm(p)=Pm(p)$.
\end{proof}

\begin{lemma}[Lipschitz estimate for the inflation]\label[lemma]{lem:inflation-derivative}
	There is a universal constant $C$ such that
	\begin{equation}\label{eq:inflation-derivative}
		r\,|d_{\Sigma^+}m(p)|\le C\theta
	\end{equation}
	for $\Hh^2$-a.e. $p\in\spt\Sigma^+$, where $d_{\Sigma^+}m$
denotes the tangential differential of $m$ along the affine pieces of the sheet $\Sigma^+$.
\end{lemma}

\begin{proof}
	The distance in \eqref{eq:weighted-Manhattan} is $1$-Lipschitz with respect to $d_M$, and the map $t\mapsto(1-2t)_+$ is $2$-Lipschitz. Along an affine part of $\Sigma^+$, every unit tangent vector has horizontal components bounded in absolute value by $1$ and vertical component bounded in absolute value by $\beta=\theta/2$. Hence
	\[
		|d_{\Sigma^+}m|
		\le C\left(\frac1w+\frac\beta P\right)
		\le\frac Cw.
	\]
	Multiplying by $r=\theta w/2$ gives \eqref{eq:inflation-derivative}. 
\end{proof}

\begin{proposition}[No change of boundary after the inflation]\label[proposition]{prop:inflation-boundary}
	On each ascending or descending block,
	\begin{equation}\label{eq:inflation-boundary-equality}
		\partial\mathcal S_{\theta,w}^{\rm infl,\infty,\pm}
		=\partial\bigl(\mathcal S_{\theta,w}^{\rm osc,\infty}\llcorner(D^\pm\times\R)\bigr).
	\end{equation}
	Consequently,
$\partial\mathcal S_{\theta,w}^{\rm infl,\infty}
=\partial\mathcal S_{\theta,w}^{\rm osc,\infty}$.
The restrictions to $Q$ of the boundaries of both currents
coincide with $\mathcal I_{\theta,w}$ defined in
\eqref{eq:interface-all}.
\end{proposition}

\begin{proof}
	Fix $v\in(-r,r)\setminus\{0\}$. The vanishing of the
\emph{inflation bump} on $\spt\partial\Sigma^+$ shown after
\eqref{eq:Manhattan-bump} implies that \eqref{eq:inflation-maps}
fixes $\spt\partial\Sigma_v^+$ pointwise. Thus
$\partial\Sigma_v^{\rm infl,+}=\partial\Sigma_v^+$.

	Integrating in $v$ and using \eqref{eq:spiral-superposition} gives
	\eqref{eq:inflation-boundary-equality}.  The descending block is identical,
	and the common-face terms cancel by \cref{prop:spiral-superposition}.
\end{proof}
\begin{remark}\label{rem_inflation_ac}
The inflated model current
$\mathcal S_{\theta,w}^{\rm infl,\infty}$ is an absolutely
continuous vector-valued measure. We first verify this for
$\mathcal S_{\theta,w}^{\rm infl,\infty,+}$.
In each complete vertical cell $\mathcal Z_j^+$ of
\eqref{eq:complete-vertical-cell}, we use the parameters
$(x,y,v)$, with
	\[
		p_j(x,y):=(x,y,h^+(x,y)+jP).
	\]
	For either branch of \eqref{eq:inflation-maps}, the Jacobian of the map
	$(x,y,v)\mapsto\Phi_v^\pm(p_j(x,y)+v\eZ)$ is
	$1-m(p_j(x,y))$.  It is therefore positive whenever
	$m(p_j(x,y))<1$.  The exceptional set is contained in
$\partial R_*\times(-r,r)$, which has zero $\Ll^3$-measure.
By the area formula, the push-forward of $dx\,dy\,dv$
under this map is absolutely continuous with respect to
$\Ll^3$. The same holds for the components of
$\mathcal S_{\theta,w}^{\rm infl,\infty,+}$, since they
are obtained by pushing forward $dx\,dy\,dv$ multiplied
by the corresponding components of the oriented tangent
$2$-vectors.
The same argument applies to
$\mathcal S_{\theta,w}^{\rm infl,\infty,-}$.
\end{remark}

We finally set
\begin{equation}\label{eq:first-stage-current}
	\mathcal S_{\theta,w}^{\rm infl}
	:=\mathcal S_{\theta,w}^{\rm infl,\infty}\llcorner Q.
\end{equation}

\section{The iteration}\label{sec:iteration}

To iterate the construction of \cref{sec:one-generation},
we need to explain how to apply it to a current $S$
with varying density and tangent planes, rather than
to the current
$(\eX\wedge\eY)\Ll^3\llcorner Q^\infty$. We first approximate $S$ by a current whose density
and tangent plane are constant on each cube of a fine grid.
Inside each cube we select regions where we can apply oscillation
and inflation after flattening the tangent plane. The construction involves four \emph{geometric parameters}
$\delta,h,\eta,w$, where $w$ plays the same role as in
\cref{sec:one-generation} and the other three are introduced
below. These parameters will be chosen successively to
satisfy the required estimates, while the oscillation
amplitude $\theta$ remains fixed.

We first describe a single iteration step, omitting
generation indices. The indexed notation and the
recursive choice of the parameters are introduced in
\cref{sec:recursive-construction}.

\subsection{Convolution and cubical averaging}

Let $\lambda$ be a finite positive Radon measure on $\overline Q$
and $s=(s_1,s_2)$ a $\lambda$-measurable slope with
$\tau_s\lambda$ of finite mass, where $\tau_s$ is as in
\eqref{eq:tau-s}. Put $S:=\tau_s\lambda$.  Since $\langle dx\wedge dy,S\rangle=\lambda$,
we will call $\lambda$ the \emph{scalar coefficient} of $S$.  We also set
\begin{equation}\label{eq:graph-current-preparation}
	\nu_1:=s_1\lambda,
	\qquad
	\nu_2:=s_2\lambda,
\end{equation} 
so that $S=(e_x\wedge e_y)\lambda-(e_y\wedge e_z)\nu_1+(e_x\wedge e_z)\nu_2$. Extend the three measures by zero outside $\overline Q$.  Let
$\varphi\in C_c^\infty(B(0,1))$ be nonnegative and have integral one, and consider the mollifiers
\begin{equation}\label{eq:convolution-radius}
 \delta>0,\qquad \varphi_\delta(x):=\delta^{-3}\varphi(x/\delta).
\end{equation}
We will refer to such $\delta$ as the \emph{convolution radius}.

We define the \emph{convolved current} by
\begin{equation}\label{eq:convolved-current}
    S^{\rm conv}:=\varphi_\delta*S,
\end{equation}
where convolution acts on the components of the vector-valued measure.
Writing
\[
    S^{\rm conv}
    =(\eX\wedge\eY)\lambda^{\rm conv}
    -(\eY\wedge\eZ)\nu_1^{\rm conv}
    +(\eX\wedge\eZ)\nu_2^{\rm conv},
\]
its scalar components are
\begin{equation}\label{eq:simultaneous-convolution}
    \lambda^{\rm conv}=\varphi_\delta*\lambda,
    \qquad
    \nu_1^{\rm conv}=\varphi_\delta*\nu_1,
    \qquad
    \nu_2^{\rm conv}=\varphi_\delta*\nu_2.
\end{equation}
When used pointwise, the measures in \eqref{eq:simultaneous-convolution}
are identified with their smooth densities. On $\{\lambda^{\rm conv}>0\}$ define
\[
    s^{\rm conv}
    :=\left(\frac{\nu_1^{\rm conv}}{\lambda^{\rm conv}},
    \frac{\nu_2^{\rm conv}}{\lambda^{\rm conv}}\right),
\]
and put $s^{\rm conv}=0$ on $\{\lambda^{\rm conv}=0\}$.
Then
\[
    S^{\rm conv}=\tau_{s^{\rm conv}}\lambda^{\rm conv}.
\]

For $h>0$ with $h^{-1}\in\mathbb N$, the \emph{cubical grid} of mesh $h$ is
\begin{equation}\label{eq:freezing-scale}
 \mathscr Q_h:=\{h(k+[0,1)^3):k\in\Z^3\}.
\end{equation}
We refer to $h$ as the \emph{grid size}. We define the \emph{averaging operator} on finite measures by

\begin{equation}\label{eq:cubical-average-measure}
	\operatorname{Av}_h\nu
	:=\sum_{C\in\mathscr Q_h}
	\frac{\nu(C)}{|C|}\,\Ll^3\llcorner C.
\end{equation}
We apply this operator simultaneously to the three measures in
\eqref{eq:simultaneous-convolution}.  On every cube $C$ for which
$\lambda^{\rm conv}(C)>0$, set
\begin{equation}\label{eq:cube-coefficients}
	\lambda_C:=\frac{\lambda^{\rm conv}(C)}{|C|},
	\qquad
	s_C:=\left(
	\frac{\nu_1^{\rm conv}(C)}{\lambda^{\rm conv}(C)},
	\frac{\nu_2^{\rm conv}(C)}{\lambda^{\rm conv}(C)}
	\right).
\end{equation}
Here $\lambda_C$ is the scalar density and $s_C$ the slope on $C$.
The \emph{piecewise constant current}, obtained by applying
\eqref{eq:cubical-average-measure} to the three components, is

\begin{equation}\label{eq:cubically-averaged-current}
	S^{\rm pc}
	:=\sum_{\substack{C\in\mathscr Q_h\\ \lambda^{\rm conv}(C)>0}}
	\lambda_C\tau_{s_C}\,\Ll^3\llcorner C.
\end{equation}
Its \emph{piecewise constant fields} are
\begin{equation}\label{eq:frozen-fields}
 \lambda^{\rm pc}:=\operatorname{Av}_h\lambda^{\rm conv},
 \qquad s^{\rm pc}=s_C\text{ on }C,
\end{equation}
with $s^{\rm pc}=0$ where the scalar coefficient is zero.
The \emph{cubical approximation data} are $\delta,h$ defined in \eqref{eq:convolution-radius} and \eqref{eq:freezing-scale} and the finite collection
$(C,\lambda_C,s_C)$ from \eqref{eq:cube-coefficients}; they are fixed before choosing the remaining geometric parameters $\eta$ and $w$.

\begin{proposition}[Estimates for convolution and cubical averaging]\label[proposition]{prop:preparation-estimates}
	Let $S$ and its three component measures be as in \eqref{eq:graph-current-preparation}, and assume that they  have $L^1$ densities.  Then
	\begin{align}
		\int |s^{\rm conv}|^2\,d\lambda^{\rm conv}
		 & \le \int |s|^2\,d\lambda,\label{eq:convolution-energy}             \\[1mm]
		\int |s^{\rm pc}|^2\,d\lambda^{\rm pc}
		 & \le \int |s^{\rm conv}|^2\,d\lambda^{\rm conv},\label{eq:averaging-energy}
	\end{align}
	Moreover,

	\begin{equation}\label{eq:preparation-mass-convergence}
		\lim_{\delta\downarrow0}\M(S^{\rm conv}-S)=0,
		\qquad
		\lim_{h\downarrow0}\M(S^{\rm pc}-S^{\rm conv})=0
		\quad\text{for every fixed }\delta>0.
	\end{equation}
	The mass convergences in
\eqref{eq:preparation-mass-convergence} also hold after
contraction by $dx$ or $dy$.
\end{proposition}

\begin{proof}
	Let $F(t,a,b)=(a^2+b^2)/t$ for $t>0$, with $F(0,0,0)=0$ and
	$F=+\infty$ otherwise. This function is convex and positively
	one-homogeneous.  Jensen's inequality applied first to convolution and
	then on each cube gives \eqref{eq:convolution-energy} and
	\eqref{eq:averaging-energy}.  At every finite stage of the construction
	the component measures have $L^1$ densities, see \cref{rem_inflation_ac}. Approximation by convolution
	and convergence of cubical averages in $L^1$ therefore give
	\eqref{eq:preparation-mass-convergence}.  Contraction by a constant form is
	a bounded linear operation on vector-valued measures, so the same argument
	applies to the contractions.
\end{proof}
\subsection{Frame removal and cell selection}\label{sec:cell-selection}

Fix the \emph{convolution radius} $\delta$ and the \emph{grid size} $h$.
Let $\mathscr C$ be the finite family of cubes $C\in\mathscr Q_h$
with $C\cap Q\ne\varnothing$ and $\lambda^{\rm conv}(C)>0$.
These are the \emph{constant-coefficient cubes}.
The grid is aligned with $Q$, so they lie in $\overline Q$.
On each $C\in\mathscr C$, the density of $S^{\rm pc}$ is
$\lambda_C\tau_{s_C}$ by \eqref{eq:cubically-averaged-current}.
Flattening by $A_{s_C}^{-1}$ makes the tangent plane horizontal.
We select regions where we can apply the construction of
\cref{sec:one-generation} and tilt the result back by $A_{s_C}$.
The \emph{frame width} and \emph{inner cubes} are defined by
\begin{equation}\label{eq:frame-width}
 0<\eta<h/4,\qquad
 C^\eta:=\{x\in C:\dist(x,\partial C)>\eta\}.
\end{equation}
The removed set $C\setminus C^\eta$ is the \emph{frame}.
The current after \emph{frame removal} is
\begin{equation}\label{eq:frame-removal}
 S^{\rm fr}:=\sum_{C\in\mathscr C}
       \lambda_C\tau_{s_C}\Ll^3\llcorner C^\eta.
\end{equation}
The frame separates the modified region in each cube $C$ from
$\partial C$. In particular, convolution at a radius smaller
than $\eta$ keeps functions supported in $C^\eta$ inside $C$. This will be used in \eqref{eq:continuity-contraction-identity}.
The map $A_{s_C}$ defined in \eqref{eq:affine-change} leaves the $xy$-projection
unchanged, so the projection of $A_{s_C}^{-1}(C^\eta)$ is a square of side
$h-2\eta$.  Choose a finite disjoint family $\mathscr B_C$ of rectangles
of the form
\begin{equation}\label{eq:complete-period-base}
	B=(x_0,y_0)+(0,6w)\times(0,2w)
\end{equation}
whose closures are contained in this square. Such rectangles
are called \emph{bases}. The family $\mathscr B_C$ will be chosen below so that the part
of $\pi_{xy}(C^\eta)$ not covered by these rectangles has
arbitrarily small area as $w\downarrow0$.

Each rectangle $B$ consists of two adjacent six-cell blocks,
one ascending and one descending. The integral of the translated
oscillation coefficient from \eqref{eq:a-theta-w} in $x$ over
the two halves vanishes on each row by \eqref{eq:six-column-cancellation}.

For $B$ as in \eqref{eq:complete-period-base}, set
\[
	B^+:=(x_0,y_0)+(0,3w)\times(0,2w),
	\qquad
	B^-:=(x_0,y_0)+(3w,6w)\times(0,2w).
\]

These are the translated ascending and descending blocks from
\cref{def:six-cell-blocks}.  For $j\in\mathbb Z$, define the \emph{period cell}
\begin{equation}\label{eq:translated-complete-column}
	\widehat Z_{B,j}
	:=\bigl((x_0,y_0,0)+\mathcal Z_j^+\bigr)
	\cup
	\bigl((x_0,y_0,0)+\mathcal Z_j^-\bigr).
\end{equation}
The $xy$-projection of a period cell is $B$ with the row and block
interfaces removed.
For $C\in\mathscr C$, cell selection uses the indices
\begin{equation}\label{eq:selected-column-indices}
	\mathscr I_C
	:=\bigl\{(B,j)\in\mathscr B_C\times\mathbb Z:
	\overline{\widehat Z_{B,j}}
	\subset A_{s_C}^{-1}(C^\eta)\bigr\},
\end{equation}
and, for $(B,j)\in\mathscr I_C$, set
\begin{equation}\label{eq:complete-column}
	Z_{C,B,j}:=A_{s_C}(\widehat Z_{B,j})\subset C^\eta.
\end{equation}
Tilting leaves the $xy$-projection of the period cell unchanged.
We call the sets $Z_{C,B,j}$ in \eqref{eq:complete-column} the
\emph{complete columns} in $C$. Thus $\widehat Z_{B,j}$ is a cell in the coordinates after flattening \eqref{eq:affine-change},
whereas $Z_{C,B,j}$ is the corresponding cell in the tilted coordinates determined by $s_C$.
The inclusion condition \eqref{eq:selected-column-indices} selects an entire cell, above or below both halves
of $B$, whenever it fits inside $C^\eta$.

The upper and lower faces of $A_{s_C}^{-1}(C^\eta)$ have slope
$-s_C$. Over a base $B$, each face varies by at most
$|s_C|\diam B$, and the cell heights in
\eqref{eq:vertical-height-functions} vary by at most $P=\theta w$.
The requirement that only complete cells be selected adds at most one period $P$ to the omitted thickness at each end. The thickness omitted above each base is
therefore at most $2|s_C|\diam B+4P\le K(1+|s_C|)w$, with $K$ universal.
This loss tends to zero with $w$ for fixed \emph{cubical approximation data}.

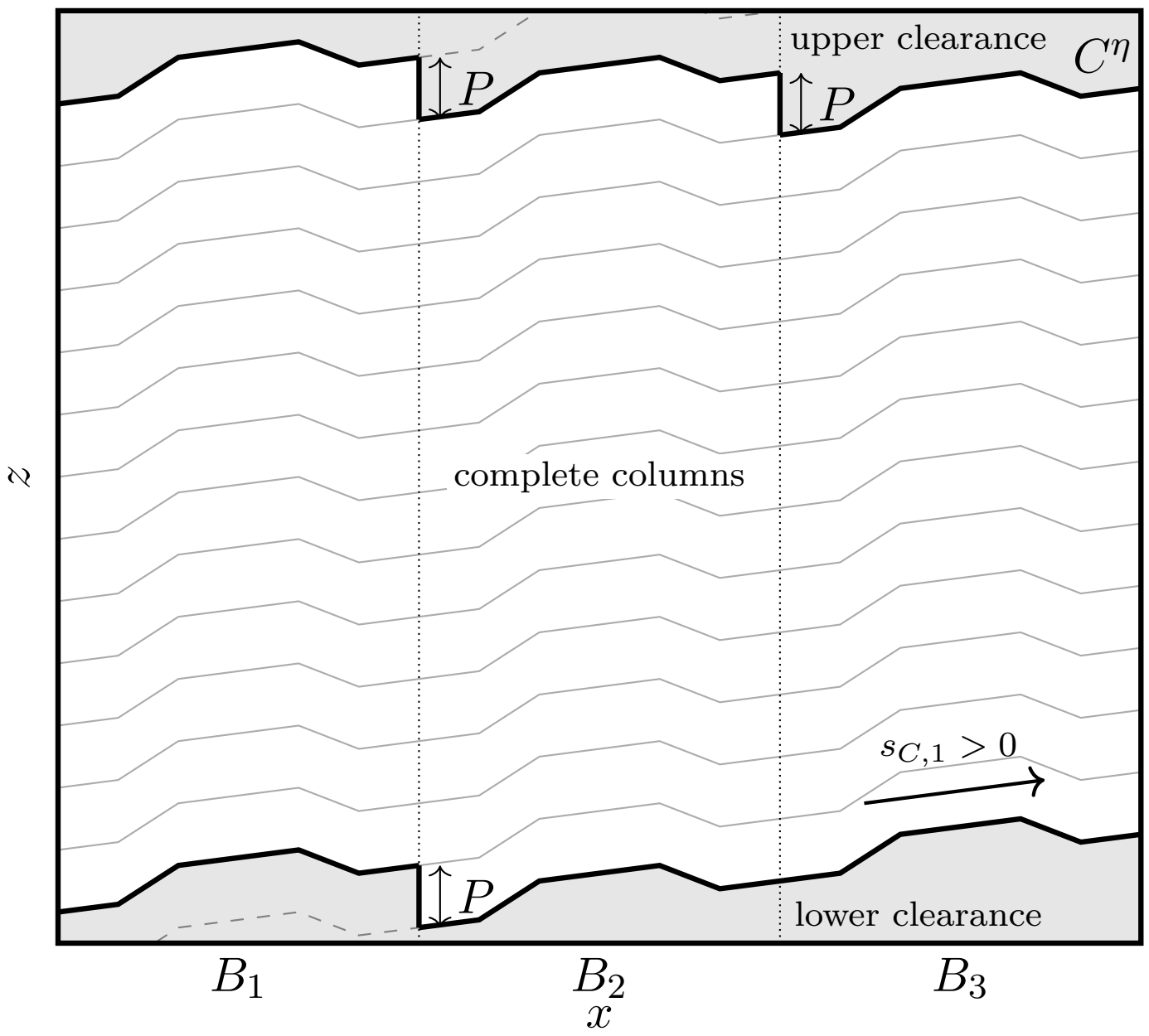
\begin{figure}[ht!]
	\centering
\begin{center}
\begin{tikzpicture}[x=0.48cm,y=0.62cm]


\def\H{12}
\def\P{0.8}

\newcommand{\globalprofile}{%
(0,0) -- (1,0.1) -- (2,0.6) -- (4,0.8) -- (5,0.5) -- (6,0.6) --
(7,0.7) -- (8,1.2) -- (10,1.4) -- (11,1.1) -- (12,1.2) --
(13,1.3) -- (14,1.8) -- (16,2.0) -- (17,1.7) -- (18,1.8)%
}



\fill[gray!20]
(0,0) -- (6,0) --
(6,1.0) -- (5,0.9) -- (4,1.2) -- (2,1.0) -- (1,0.5) -- (0,0.4) -- cycle;

\fill[gray!20]
(6,0) -- (12,0) --
(12,0.8) -- (11,0.7) -- (10,1.0) -- (8,0.8) -- (7,0.3) -- (6,0.2) -- cycle;

\fill[gray!20]
(12,0) -- (18,0) --
(18,1.4) -- (17,1.3) -- (16,1.6) -- (14,1.4) -- (13,0.9) -- (12,0.8) -- cycle;

\fill[gray!20]
(0,12) -- (6,12) --
(6,11.4) -- (5,11.3) -- (4,11.6) -- (2,11.4) -- (1,10.9) -- (0,10.8) -- cycle;

\fill[gray!20]
(6,12) -- (12,12) --
(12,11.2) -- (11,11.1) -- (10,11.4) -- (8,11.2) -- (7,10.7) -- (6,10.6) -- cycle;

\fill[gray!20]
(12,12) -- (18,12) --
(18,11.0) -- (17,10.9) -- (16,11.2) -- (14,11.0) -- (13,10.5) -- (12,10.4) -- cycle;

\begin{scope}
\clip (0,0) rectangle (18,12);
\foreach \k in {1,...,12}{
  \pgfmathsetmacro{\c}{-0.4+0.8*\k}
  \begin{scope}[shift={(0,\c)}]
    \draw[thin,gray!65] \globalprofile;
  \end{scope}
}

\begin{scope}[shift={(0,10.0)}]
  \draw[thin,gray!65]
  (0,0) -- (1,0.1) -- (2,0.6) -- (4,0.8) -- (5,0.5) -- (6,0.6) --
  (7,0.7) -- (8,1.2) -- (10,1.4) -- (11,1.1) -- (12,1.2);
\end{scope}

\begin{scope}[shift={(0,-0.4)}]
  \draw[dashed,gray]
  (0,0) -- (1,0.1) -- (2,0.6) -- (4,0.8) -- (5,0.5) -- (6,0.6);
\end{scope}
\begin{scope}[shift={(0,10.8)}]
  \draw[dashed,gray]
  (6,0.6) -- (7,0.7) -- (8,1.2) -- (10,1.4) -- (11,1.1) -- (12,1.2);
\end{scope}
\end{scope}


\draw[very thick]
(0,0.4) -- (1,0.5) -- (2,1.0) -- (4,1.2) -- (5,0.9) -- (6,1.0);

\draw[very thick] (6,1.0) -- (6,0.2);

\draw[very thick]
(6,0.2) -- (7,0.3) -- (8,0.8) -- (10,1.0) -- (11,0.7) -- (12,0.8) --
(13,0.9) -- (14,1.4) -- (16,1.6) -- (17,1.3) -- (18,1.4);

\draw[very thick]
(0,10.8) -- (1,10.9) -- (2,11.4) -- (4,11.6) -- (5,11.3) -- (6,11.4);

\draw[very thick] (6,11.4) -- (6,10.6);

\draw[very thick]
(6,10.6) -- (7,10.7) -- (8,11.2) -- (10,11.4) -- (11,11.1) -- (12,11.2);

\draw[very thick] (12,11.2) -- (12,10.4);

\draw[very thick]
(12,10.4) -- (13,10.5) -- (14,11.0) -- (16,11.2) -- (17,10.9) -- (18,11.0);

\draw[very thick] (0,0) rectangle (18,12);
\draw[densely dotted] (6,0) -- (6,12);
\draw[densely dotted] (12,0) -- (12,12);

\node at (3,-0.45) {$B_1$};
\node at (9,-0.45) {$B_2$};
\node at (15,-0.45) {$B_3$};
\node at (9,-0.95) {$x$};
\node[rotate=90] at (-0.65,6) {$z$};
\node[anchor=north east] at (18.15,11.85) {$C^\eta$};

\node[fill=gray!20,inner sep=1.5pt] at (14.3,0.38) {\scriptsize lower clearance};
\node[fill=gray!20,inner sep=1.5pt] at (14.3,11.62) {\scriptsize upper clearance};
\node[fill=white,inner sep=1.5pt] at (9.0,6.0) {\scriptsize complete columns};

\draw[<->] (6.35,0.2) -- (6.35,1.0);
\node[right] at (6.35,0.6) {$P$};
\draw[<->] (6.35,10.6) -- (6.35,11.4);
\node[right] at (6.35,11.0) {$P$};
\draw[<->] (12.35,10.4) -- (12.35,11.2);
\node[right] at (12.35,10.8) {$P$};

\draw[->,thick] (13.4,1.8) -- (16.4,2.10);
\node[above] at (14.8,2.05) {\scriptsize $s_{C,1}>0$};

\end{tikzpicture}
\end{center}
	\caption{Schematic $xz$-section of the complete columns and the regions omitted near the boundary of a constant-coefficient cube.}
	\label{fig:clearance-regions}
\end{figure}

The selection of the \emph{complete columns} is illustrated in
\cref{fig:clearance-regions} by an $xz$-section.

To choose $\mathscr B_C$, tile an inner rectangle of the projected square
by translates of \eqref{eq:complete-period-base}.  The area of the
uncovered part tends to zero as $w\downarrow0$.  Since $\mathscr C$ is finite and $\lambda_C,s_C$ are fixed,
the mass of $S^{\rm pc}$ on the part of $Q$ not covered
by the complete columns $Z_{C,B,j}$ can be made arbitrarily
small by first choosing $\eta$~\eqref{eq:frame-width} and then $w$~\eqref{eq:oscillation-parameters} sufficiently small.  The mass
of $S^{\rm pc}$ outside $Q$ is controlled separately by the choices
of $\delta$ and $h$ in \cref{prop:one-generation-estimates}.

Cell selection retains the \emph{selected region}
\begin{equation}\label{eq:selected-region}
	\mathcal U_{\delta,h,\eta,w}
	:=\bigcup_{C\in\mathscr C}\
	\bigcup_{(B,j)\in\mathscr I_C} Z_{C,B,j}.
\end{equation}
The \emph{prepared current} is $S^{\rm pc}$ restricted to
$\mathcal U_{\delta,h,\eta,w}$. Since the \emph{selected region} lies
inside the inner cubes, we have
\begin{equation}\label{eq:prepared-current}
 S^{\rm pr}:=S^{\rm pc}\llcorner\mathcal U_{\delta,h,\eta,w}
 =S^{\rm fr}\llcorner\mathcal U_{\delta,h,\eta,w}.
\end{equation}

\subsection{Oscillation and inflation}

We now define the oscillated and inflated currents by
pushing forward the model constructions from the flattened
coordinates.
For a base $B=(x_0,y_0)+(0,6w)\times(0,2w)$, define the
\emph{base translation} and its \emph{oscillation coefficient} by
\begin{equation}\label{eq:base-translation}
 T_B(x,y,z):=(x+x_0,y+y_0,z),\qquad
 a_B(x,y):=a_{\theta,w}(x-x_0,y-y_0).
\end{equation}

The selected vertical indices and their \emph{stack} are
\begin{equation}\label{eq:stack-definition}
 I_{C,B}:=\{j:(B,j)\in\mathscr I_C\},\qquad
 V_{C,B}:=\bigcup_{j\in I_{C,B}}\widehat Z_{B,j}.
\end{equation}

For fixed $C,B$, the set $I_{C,B}$ is an interval
of integers: the containment in
\eqref{eq:selected-column-indices} places an upper and a lower bound
on $jP$. Thus the stack $V_{C,B}$ in \eqref{eq:stack-definition} consists of
finitely many consecutive period cells $\widehat Z_{B,j}$
defined in \eqref{eq:translated-complete-column}.

The \emph{oscillated current}, before inflation and in the tilted coordinates, is

\begin{equation}\label{eq:oscillated-prepared-current}
 S^{\rm osc}
 :=\sum_{C\in\mathscr C}\sum_{B\in\mathscr B_C}
 \lambda_C(A_{s_C})_\#
 \left[\bigl(\eX\wedge\eY+a_B\eY\wedge\eZ\bigr)
       \Ll^3\llcorner V_{C,B}\right].
\end{equation}
Using the currents in \eqref{eq:inflated-current}
and its reflected version, define
\[
 \mathcal S_{\theta,w,B}^{\rm infl,\infty}
 :=(T_B)_\#\left(
       \mathcal S_{\theta,w}^{\rm infl,\infty,+}
       +\mathcal S_{\theta,w}^{\rm infl,\infty,-}\right).
\]
The \emph{inflated current} is

\begin{equation}\label{eq:inflated-prepared-current}
 S^{\rm infl}:=\sum_{C\in\mathscr C}\sum_{B\in\mathscr B_C}
 \lambda_C(A_{s_C})_\#
 \left(\mathcal S_{\theta,w,B}^{\rm infl,\infty}
                    \llcorner V_{C,B}\right).
\end{equation}
The inflation maps of \eqref{eq:inflation-maps} send each
complete vertical cell $\mathcal Z_j^\pm$ of
\eqref{eq:complete-vertical-cell} into its closure.
Points in the cell can reach its boundary only where $m=1$,
which occurs above a set of zero $xy$-area.
Consequently, in the definition of $S^{\rm infl}$ we may
restrict the translated sheets to $V_{C,B}$ before applying
inflation. Both $S^{\rm osc}$ and $S^{\rm infl}$ are
concentrated in $\mathcal U_{\delta,h,\eta,w}$.

\subsection{Summary of the iteration step}
\label{sec:iteration-step-summary}

Starting from a current $S=\tau_s\lambda$, the construction
consists of the following operations, performed in this order.

\begin{enumerate}
\item \emph{Convolution}: the \emph{convolved current} $S^{\rm conv}$ of
\eqref{eq:convolved-current}, with \emph{convolution radius}
$\delta$ of \eqref{eq:convolution-radius}.

\item \emph{Cubical averaging}: the \emph{piecewise constant current} $S^{\rm pc}$ of
\eqref{eq:cubically-averaged-current}, with \emph{grid size}
$h$ of \eqref{eq:freezing-scale}.

\item \emph{Frame removal}: the current $S^{\rm fr}$
of \eqref{eq:frame-removal}, with \emph{frame width}
$\eta$ of \eqref{eq:frame-width}.

\item \emph{Cell selection}: the \emph{prepared current}
$S^{\rm pr}$ of \eqref{eq:prepared-current}, using the
\emph{selected region} of \eqref{eq:selected-region} and
the \emph{refinement width} $w$ of \eqref{eq:oscillation-parameters}.

\item \emph{Oscillation}: the \emph{oscillated current} $S^{\rm osc}$ of
\eqref{eq:oscillated-prepared-current}, with \emph{oscillation amplitude}
$\theta$ and \emph{refinement width} $w$ of \eqref{eq:oscillation-parameters}.

\item \emph{Inflation}: the \emph{inflated current} $S^{\rm infl}$ of
\eqref{eq:inflated-prepared-current}, using the same
parameters $\theta$ and $w$.
\end{enumerate}
We call the first four operations
\emph{preparation} of $S$, and refer to $\delta,h,\eta$
as the \emph{preparation parameters}. We repeat the construction starting from $S^{\rm infl}$.

We call a \emph{finite-stage current} any current obtained
from the current in \eqref{eq:first-stage-current} by
performing finitely many such steps.

\subsection{Estimates for one generation}

For $C\in\mathscr C$, recall the \emph{selected region}
$\mathcal U_{\delta,h,\eta,w}$ of \eqref{eq:selected-region}
and the stack $V_{C,B}$ of \eqref{eq:stack-definition},
and write
\[
 \Omega_C:=\mathcal U_{\delta,h,\eta,w}\cap C,
 \qquad
 a_C(p):=a_B(x,y)\quad\text{if }p=(x,y,z)\in A_{s_C}(V_{C,B}).
\]
Since $A_{s_C}$ preserves $(x,y)$, has determinant one, and satisfies
\[
(A_{s_C}\eX)\wedge(A_{s_C}\eY)=\tau_{s_C},\qquad
 (A_{s_C}\eY)\wedge(A_{s_C}\eZ)=\eY\wedge\eZ,
\]
the \emph{oscillation increment} has the explicit expression
\begin{equation}\label{eq:oscillation-increment}
 W:=S^{\rm osc}-S^{\rm pr}
   =\sum_{C\in\mathscr C}\lambda_Ca_C\,\eY\wedge\eZ\,
                           \Ll^3\llcorner\Omega_C.
\end{equation}
By \eqref{eq:oscillation-increment}, oscillation leaves the
$\eX\wedge\eY$ component unchanged, while inflation preserves
the $xy$-projection. Consequently the scalar coefficient of $S^{\rm infl}$ is a
positive measure whose total mass on each $Z_{C,B,j}$ equals
$\lambda_C\Ll^3(Z_{C,B,j})$.

The \emph{oscillatory boundary current} is
\begin{equation}\label{eq:J-definition}
 J:=\partial W.
\end{equation}
The \emph{discarded current} is
\begin{equation}\label{eq:removed-current}
	R_{\rm rem}^{\delta,h,\eta,w}
	:=S^{\rm pc}\llcorner
	\bigl(\mathbb R^3\setminus\mathcal U_{\delta,h,\eta,w}\bigr).
\end{equation}
In particular, $R_{\rm rem}^{\delta,h,\eta,w}=S^{\rm pc}-S^{\rm pr}$.

By \cref{prop:inflation-boundary}, inflation fixes the
boundary of the translated sheets before restriction.
To compare $\partial S^{\rm osc}$ and $\partial S^{\rm infl}$,
we identify the boundary segments created by restriction to
$V_{C,B}$ on which the inflation map acts.
Recall the period $P=\theta w$ and $r=P/2$ from
\cref{sec:six-cell-blocks}. We work in the flattened coordinates.
Fix $C\in\mathscr C$ and
$B\in\mathscr B_C$ with $I_{C,B}=\{j_-,\ldots,j_+\}\ne\varnothing$.
For $0<|v|<r$, using the translated sheets of
\cref{sec:six-cell-blocks}, set
\[
 R_{v,C,B}^\pm:=((T_B)_\#\Sigma_v^\pm)
                   \llcorner\bigl(V_{C,B}\cap(B^\pm\times\R)\bigr).
\]
Write $\Phi_{v,B}^\pm$ for the map in \eqref{eq:inflation-maps}
transported to $B$ by $T_B$ and, for $B^-$, by reflection first.
Here the superscript distinguishes $B^+$ from $B^-$, while the
sign of $v$ selects the branch in \eqref{eq:inflation-maps}.
Write $B=(x_0,y_0)+(0,6w)\times(0,2w)$, and set
\[
 I_B^+=(x_0,x_0+w),\qquad I_B^-=(x_0+5w,x_0+6w).
\]
The \emph{terminal traces} are the oriented segments
\begin{equation}\label{eq:sheet-terminal-traces}
 \begin{split}
 D_{v,C,B}^{\rm end,\pm}
 &:=\eX\Hh^1\llcorner
       (I_B^\pm\times\{y_0+w\}\times\{v+(j_++1)P\})\\
 &\quad-\eX\Hh^1\llcorner
       (I_B^\pm\times\{y_0+w\}\times\{v+j_-P\}),
 \qquad \M(D_{v,C,B}^{\rm end,\pm})=2w.
 \end{split}
\end{equation}
For $\psi=r$, the two rows meet at the same height within each
cell. For $\psi=0$, the rear row of cell $j$ meets the front row
of cell $j+1$, so truncation to $I_{C,B}$ leaves the two
segments in \eqref{eq:sheet-terminal-traces}. The same computation
uses $\psi^-$ on $B^-$. These segments are at the ends of the
finite stack. In the complete periodic sheet they cancel.
For example, the midpoint of the lower trace in $B^+$ is
$p_*+v\eZ$ with $p_*=(x_0+w/2,y_0+w,j_-P)$.
The translated spiral curve passes through $p_*$ by \eqref{eq:gamma},
so $\Phi_{v,B}^+(p_*+v\eZ)=p_*+r\eZ$ for $0<v<r$.
The other parts of $\partial R_{v,C,B}^\pm$ belong to the boundary
of the periodic sheet, which is fixed by
\cref{prop:inflation-boundary}.

The \emph{vertical homotopy}, oriented from $t=0$ to $t=1$, is
\begin{equation}\label{eq:vertical-homotopy}
 H_{v,B}^\pm(t,p):=p+t(\Phi_{v,B}^\pm(p)-p).
\end{equation}
The \emph{terminal correction} is
\begin{equation}\label{eq:terminal-correction-definition}
 K_{\rm end}:=\sum_{\substack{C\in\mathscr C,\ B\in\mathscr B_C\\ I_{C,B}\ne\varnothing}}\lambda_C(A_{s_C})_\#
 \left[\sum_\pm\int_{-r}^r
 (H_{v,B}^\pm)_\#
 ([0,1]\times D_{v,C,B}^{\rm end,\pm})\,dv\right].
\end{equation}

\begin{figure}[ht!]
    \centering
    \resizebox{\linewidth}{!}{\input{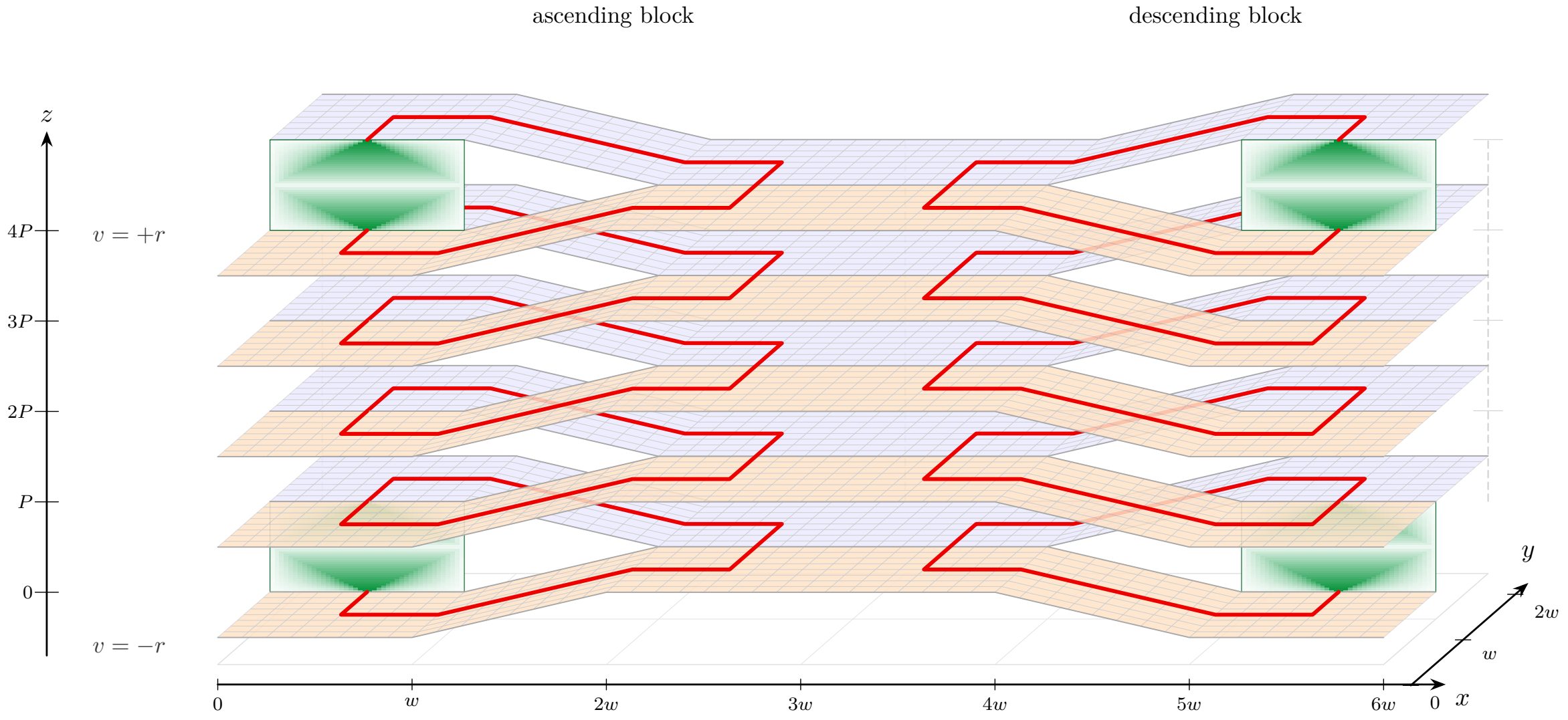}}
    \caption{The green regions represent the support of $K_{\rm end}$ over one base $B$ (in the flattened coordinates), with darker shades indicating higher multiplicity. The corresponding stack contains four cells.}
    \label{fig:terminal-correction}
\end{figure}

Using the restricted sheets $R_{v,C,B}^\pm$ defined before
\eqref{eq:sheet-terminal-traces}, set
\begin{equation}\label{eq:inflation-homotopy-current}
 L:=\sum_{\substack{C\in\mathscr C,\ B\in\mathscr B_C\\
                    I_{C,B}\ne\varnothing}}
 \lambda_C(A_{s_C})_\#
 \left[
 \sum_\pm\int_{-r}^r
 (H_{v,B}^\pm)_\#([0,1]\times R_{v,C,B}^\pm)\,dv
 \right].
\end{equation}

Finally, define the
\emph{auxiliary boundary error} by
\begin{equation}\label{eq:auxiliary-boundary-error}
 E:=\partial(S^{\rm pr}-S+K_{\rm end}).
\end{equation}

\begin{proposition}[Estimates for one generation]\label[proposition]{prop:one-generation-estimates}
Let $S=\tau_s\lambda$ be a finite-stage current.
Fix the \emph{oscillation amplitude} $\theta$ of
\eqref{eq:oscillation-parameters}, an error tolerance
$\varepsilon>0$, a support tolerance $d>0$, and a width bound
$\bar w>0$. Let $\delta$ be the \emph{convolution radius} of
\eqref{eq:convolution-radius}, $h$ the \emph{grid size} of
\eqref{eq:freezing-scale}, $\eta$ the \emph{frame width} of
\eqref{eq:frame-width}, and $w$ the \emph{refinement width} of
\eqref{eq:oscillation-parameters}. They can be chosen successively,
with $w<\bar w$, so that the \emph{prepared current} $S^{\rm pr}$ of
\eqref{eq:prepared-current} and the \emph{inflated current}
$S^{\rm infl}$ of \eqref{eq:inflated-prepared-current}
satisfy the following estimates.

\begin{enumerate}[label=(\roman*)]
\item $S^{\rm infl}=\tau_{s'}\lambda'$ with $\lambda'$ positive, and
\begin{equation}\label{eq:prepared-scalar-loss}
 0\le\lambda(\R^3)-\lambda'(\R^3)<\varepsilon.
\end{equation}
\item The \emph{prepared current} $S^{\rm pr}$ approximates the finite-stage current $S$ in mass:

\begin{equation}\label{eq:preparation-flat-estimate}
 \M(S^{\rm pr}-S)<\varepsilon.
\end{equation}
The same estimate holds in flat norm, both for
$S^{\rm pr}-S$ and for its contractions by $dx$ and $dy$.
\item The \emph{discarded current} defined in \eqref{eq:removed-current} satisfies
\begin{equation}\label{eq:removed-current-estimate}
 \M(R_{\rm rem}^{\delta,h,\eta,w})<\varepsilon.
\end{equation}
\item The support satisfies
\begin{equation}\label{eq:one-stage-support-motion}
 \spt S^{\rm infl}\subset N_d(\spt S).
\end{equation}
\item The \emph{oscillatory boundary current} defined in \eqref{eq:J-definition}
acts on smooth tests by

\begin{equation}\label{eq:one-stage-J-action}
 J(f,g)=\sum_{C\in\mathscr C}\lambda_C\int_{\Omega_C}a_C
   (\partial_yf\,\partial_zg-\partial_zf\,\partial_yg)\,d\Ll^3.
\end{equation}
The currents $L$ and $K_{\rm end}$ of
\cref{eq:inflation-homotopy-current,eq:terminal-correction-definition}
satisfy
\begin{equation}\label{eq:one-stage-inflation-error}
 \begin{gathered}
 S^{\rm infl}-S^{\rm osc}=\partial L+K_{\rm end},
 \qquad \|L\|(C)\le r\lambda_C|\Omega_C|
 \quad(C\in\mathscr C),\\
 \M(K_{\rm end})\longrightarrow 0 \quad\text{as }w\downarrow0,
 \end{gathered}
\end{equation}
with $\delta,h,\eta,\theta$ fixed in the limit.
Moreover,
\begin{equation}\label{eq:one-stage-boundary-decomposition}
 \partial S^{\rm infl}-\partial S=J+E,\qquad \F(E)<\varepsilon,
\end{equation}
where $E$ is a cycle, and, after choosing $w$ sufficiently small,
\begin{equation}\label{eq:one-stage-J-mass}
 \M(J)\le K\frac{\theta}{w}\lambda(\R^3)
\end{equation}
with a universal constant $K$.
\end{enumerate}
\end{proposition}

\begin{proof}
We first choose the \emph{geometric parameters} needed for the
approximation estimates. By \cref{prop:preparation-estimates},
we can choose $\delta$ and then $h$ so that
\[
 \M(S^{\rm pc}-S)<\frac{\varepsilon}{4},
 \qquad
 \delta+\sqrt3h<\frac d2.
\]
Since $S$ is supported in $\overline Q$, this also gives
\[
 \M\bigl(S^{\rm pc}\llcorner(\R^3\setminus Q)\bigr)
 <\frac{\varepsilon}{4}.
\]

With $\delta,h$ fixed, the \emph{cubical approximation data} form a finite
collection. By first decreasing $\eta$ and then $w$, the
volume omitted from each cube tends to zero. Indeed, the
volume of the frames tends to zero with $\eta$, while the
area of the uncovered bases and the thickness of the
incomplete cells near the upper and lower faces tend to
zero with $w$. Since $S^{\rm pc}$ has constant density on
each cube by \eqref{eq:cubically-averaged-current}, we may therefore impose
\[
 \M\bigl(S^{\rm pc}\llcorner
       (Q\setminus\mathcal U_{\delta,h,\eta,w})\bigr)
 <\frac{\varepsilon}{4}.
\]
Consequently,
\begin{equation}\label{eq:one-generation-preparation-bound}
 \M(R_{\rm rem}^{\delta,h,\eta,w})
 <\frac{\varepsilon}{2},
 \qquad
 \M(S^{\rm pr}-S)<\frac{3\varepsilon}{4}.
\end{equation}
We also require $w<\bar w$ and $\theta w<d/2$.
Further reductions of $w$ will be made below without
affecting these estimates.

\emph{(i).}
Oscillation leaves the $\eX\wedge\eY$ component unchanged,
while inflation preserves the $xy$-projection and its
orientation. The slopes of the inflated sheets in each $C\in\mathscr C$
are bounded by $|s_C|+K\theta$ by \eqref{eq:inflation-derivative}.
Thus all components of $S^{\rm infl}$ are absolutely continuous
with respect to its positive scalar coefficient $\lambda'$, and
$S^{\rm infl}=\tau_{s'}\lambda'$ for a measurable slope $s'$.
Moreover, the scalar mass is preserved on every complete column.
Since convolution and cubical averaging preserve the total scalar
coefficient, we have
\[
 \lambda(\R^3)-\lambda'(\R^3)=\lambda^{\rm pc}
   (\R^3\setminus\mathcal U_{\delta,h,\eta,w})\le \M(R_{\rm rem}^{\delta,h,\eta,w})
 <\varepsilon,
\]
which proves \eqref{eq:prepared-scalar-loss}.

\emph{(ii).}
By the definition of the \emph{prepared current},
\[
 S^{\rm pr}-S
 =(S^{\rm pc}-S)-R_{\rm rem}^{\delta,h,\eta,w}.
\]
The second estimate in
\eqref{eq:one-generation-preparation-bound} proves
\eqref{eq:preparation-flat-estimate}. The corresponding
flat estimates for the current and its contractions by
$dx,dy$ follow from $\F(R)\le\M(R)$ and the fact that
contraction by either coordinate form does not increase mass.

\emph{(iii).}
The first estimate in
\eqref{eq:one-generation-preparation-bound} gives
\eqref{eq:removed-current-estimate} directly.

\emph{(iv).}
Convolution enlarges the support by at most $\delta$,
cubical averaging by at most $\sqrt3h$, and inflation moves points
vertically by at most $r=\theta w/2$. Since oscillation does not
change the support of the \emph{prepared current},
\[
 \spt S^{\rm infl}
 \subset N_{\delta+\sqrt3h+\theta w}(\spt S)
 \subset N_d(\spt S),
\]
proving \eqref{eq:one-stage-support-motion}.

\emph{(v).}
We first obtain the action of $J$. By
\eqref{eq:oscillation-increment} and
\eqref{eq:J-definition}, for smooth $f,g$,
\[
 J(f,g)
 =W(df\wedge dg)=\sum_{C\in\mathscr C}\lambda_C
   \int_{\Omega_C}a_C
   (\partial_yf\,\partial_zg
    -\partial_zf\,\partial_yg)\,d\Ll^3,
\]
which proves \eqref{eq:one-stage-J-action}.

The product boundary of $[0,1]\times R_{v,C,B}^\pm$ is the sheet
at $t=1$ minus the sheet at $t=0$, minus $[0,1]\times\partial R_{v,C,B}^\pm$.
After pushing forward and integrating in \eqref{eq:inflation-homotopy-current},
the endpoint terms give $S^{\rm infl}-S^{\rm osc}$ by the
superposition formula \eqref{eq:spiral-superposition} and
\cref{eq:oscillated-prepared-current,eq:inflated-prepared-current}.
In the last term, $H_{v,B}^\pm$ is constant in $t$ outside the
terminal traces on $\partial R_{v,C,B}^\pm$.
Thus \eqref{eq:terminal-correction-definition} gives
$\partial L=S^{\rm infl}-S^{\rm osc}-K_{\rm end}$.

On each piece of $R_{v,C,B}^\pm$, parametrize the sheet over
the $xy$-plane. After tilting, the homotopy is
$(t,x,y)\mapsto(x,y,z(x,y)+t\Delta z(x,y))$,
where $\Delta z$ is the height displacement.
Its $3$-Jacobian is $|\Delta z|\le r$ by \eqref{eq:inflation-maps},
since its derivative in $t$ is vertical and its horizontal
coordinates are $(x,y)$. For every $j\in I_{C,B}$ there is one
sheet over each half of $B$, up to sets of zero area, by
\eqref{eq:complete-vertical-cell}. The projected areas integrate
in $v$ to $|B|\#I_{C,B}P$, the volume of the stack.
The segments remain in $C$ after tilting because both endpoints
are in $C$ and $C$ is convex. Summing over the bases gives
$\|L\|(C)\le r\lambda_C|\Omega_C|$.

For $K_{\rm end}$, the homotopy of each of the two segments
of length $w$ in \eqref{eq:sheet-terminal-traces} has area
at most $rw$, by the same Jacobian calculation in $(t,x)$.
Tilting preserves the area of these surfaces because it fixes
$\eX\wedge\eZ$. Integrating over the interval of length
$2r\le w$ and summing over the two signs gives a bound
$2w^3$ for the contribution of a base before multiplication
by $\lambda_C$. Since $\#\mathscr B_C\le h^2/(12w^2)$ and the
scalar densities are fixed, $\M(K_{\rm end})\to0$.
This proves \eqref{eq:one-stage-inflation-error}. In particular,
by decreasing $w$ further, we can ensure
\begin{equation}\label{eq:one-generation-terminal-small}
 \M(K_{\rm end})<\frac{\varepsilon}{4}.
\end{equation}

It remains to estimate the mass of $J$. We compute the
boundary of $W$ on each stack in the flattened coordinates.
Since $W$ is oriented by $\eY\wedge\eZ$, faces perpendicular to
$\eX$ contribute nothing. On faces perpendicular to $\eY$,
including the internal row interfaces, the boundary is vertical
and has density bounded by $K\lambda_C\theta$.
For a stack of $N$ cells these faces have total area at most
$KwNP$, whereas the stack has volume $12w^2NP$.
Tilting fixes the vertical direction and preserves the area of
these faces. Summing over the stacks, their total contribution
is therefore at most
\[
 K\frac{\theta}{w}\lambda(\R^3).
\]

The remaining contributions come from the upper and
lower faces of the stacks. Their total mass is bounded by
\[
 K\theta\sum_{C\in\mathscr C}
   \lambda_C(1+|s_C|)^2w^2\#\mathscr B_C
 \le K_{\rm prep}\theta,
\]
where $K_{\rm prep}$ depends only on the cubical approximation data.
Consequently,
\[
 \M(J)\le
 K\frac{\theta}{w}\lambda(\R^3)
 +K_{\rm prep}\theta.
\]
Since the \emph{cubical approximation data} are fixed, the last term can be
absorbed into the first by decreasing $w$, proving
\eqref{eq:one-stage-J-mass}.

Finally, using
$W=S^{\rm osc}-S^{\rm pr}$ and the boundary identity
for inflation, we obtain
\[
 \partial S^{\rm infl}-\partial S
 =\partial(S^{\rm infl}-S^{\rm osc})
   +\partial W+\partial(S^{\rm pr}-S)=J+\partial(S^{\rm pr}-S+K_{\rm end})
 =J+E.
\]
By \eqref{eq:one-generation-preparation-bound} and
\eqref{eq:one-generation-terminal-small},
\[
 \F(E)
 \le\M(S^{\rm pr}-S)+\M(K_{\rm end})
 <\varepsilon.
\]
Moreover, $\partial E=0$, since $E$ is a boundary.
This proves \eqref{eq:one-stage-boundary-decomposition}
and completes (v). All the parameter choices leave the
\emph{oscillation amplitude} $\theta$ unchanged.
\end{proof}

\subsection{Recursive choice of the parameters and indexed notation}\label{sec:recursive-construction}

We fix the \emph{oscillation amplitudes} once and for all by setting
\begin{equation}\label{eq:theta-schedule}
 \theta_i=(i+2)^{-1}\quad(i\ge0),\qquad
  \sum_{i\ge0}\theta_i=+\infty,\qquad
 \sum_{i\ge0}\theta_i^{3/2}<\infty,\qquad
 \sum_{i\ge0}\theta_i^2<\infty.
\end{equation}
Choose $w_0>0$ with $w_0^{-1}\in6\mathbb N$. We set
$S_1:=\mathcal S_{\theta_0,w_0}^{\rm infl}$ as in
\eqref{eq:first-stage-current}. The six operations of
\cref{sec:iteration-step-summary} are first applied to $S_1$ to construct $S_2$.
Denote the scalar coefficient of $S_1$ by $\lambda_1$, and set
$P_0=\theta_0w_0$ and $r_0=P_0/2$. The cube $Q$ contains complete
vertical cells of positive volume. Inflation preserves their scalar mass,
so $\lambda_1(Q)>0$.

We use one sequence of \emph{error tolerances} $\varepsilon_i>0$, $i\ge1$,
and \emph{support tolerances} $d_i>0$, $i\ge1$, chosen so that
\begin{equation}\label{eq:iteration-parameter-sums}
 \varepsilon_i\le2^{-i},\qquad
 \sum_{i\ge1}\varepsilon_i<\tfrac12\lambda_1(Q),\qquad
 \sum_{i\ge1}d_i<\infty.
\end{equation}
For $i\ge1$, we construct $S_{i+1}$ from $S_i$ as follows. Apply \cref{prop:one-generation-estimates} with
$\theta=\theta_i$, $\varepsilon=\varepsilon_i$, $d=d_i$ and
width upper bound $\bar w=\varepsilon_i$.
Choose the \emph{geometric parameters}
$\delta_i,h_i,\eta_i,w_i$ in this order and apply the operations of
\cref{sec:iteration-step-summary} to $S_i$.
The currents obtained, in order, are
\begin{equation}\label{eq:indexed-step-currents}
 S_i^{\rm conv},\quad S_i^{\rm pc},\quad S_i^{\rm fr},
 \quad S_i^{\rm pr},\quad S_i^{\rm osc},\quad
 S_i^{\rm infl}=:S_{i+1}.
\end{equation}
In particular, $S_i^{\rm conv}=\varphi_{\delta_i}*S_i$,
$S_i^{\rm pc}$ is obtained by applying \eqref{eq:cubical-average-measure} to $S_i^{\rm conv}$, and
$S_{i+1}=S_i^{\rm infl}$ is given by
\eqref{eq:inflated-prepared-current}.

All data used in this step receive the index $i$.
The cubical grid is $\mathscr Q_i:=\mathscr Q_{h_i}$
of \eqref{eq:freezing-scale}, and the convolved component measures and
slope are $\lambda_i^{\rm conv},\nu_{i,1}^{\rm conv},
\nu_{i,2}^{\rm conv},s_i^{\rm conv}$ from
\eqref{eq:simultaneous-convolution}. The piecewise constant fields of
\eqref{eq:frozen-fields} are $\lambda_i^{\rm pc},s_i^{\rm pc}$.
The \emph{constant-coefficient cubes} of \cref{sec:cell-selection}
are $\mathscr C_i$, with scalar densities $\lambda_{i,C}$ and
slopes $s_{i,C}$ as in
\eqref{eq:cube-coefficients}. Thus
$S_i^{\rm pc}\llcorner C=
\lambda_{i,C}\tau_{s_{i,C}}\Ll^3\llcorner C$.
The inner cube is $C^{\eta_i}$, as in \eqref{eq:frame-width}.
We write $\mathcal U_i$ for the \emph{selected region}
\eqref{eq:selected-region}, $\Omega_{i,C}:=\mathcal U_i\cap C$,
and $\mathscr B_{i,C}$ for the family of bases in $C$.
The selected index pairs of \eqref{eq:selected-column-indices}
form $\mathscr I_{i,C}$. The flattened period cells,
\emph{complete columns} and \emph{stacks} are
$\widehat Z_{i,B,j}$, $Z_{i,C,B,j}$ and $V_{i,C,B}$,
with index sets $I_{i,C,B}$, as in
\cref{eq:translated-complete-column,eq:complete-column,eq:stack-definition}.
The coefficient $a_{i,B}$ is $a_B$ in \eqref{eq:base-translation}
with parameters $\theta_i,w_i$, and $a_{i,C}$ is $a_C$ of
\eqref{eq:oscillation-increment} for this step.
The quantities $r_i=\theta_iw_i/2$ and $P_i=\theta_iw_i$
are the half-period and vertical period of \cref{sec:six-cell-blocks}.
The translated restricted sheets, terminal traces, inflation maps
and vertical homotopies are denoted by
$R_{i,v,C,B}^\pm$, $D_{i,v,C,B}^{\rm end,\pm}$,
$\Phi_{i,v,B}^\pm$ and $H_{i,v,B}^\pm$;
the base translations of \eqref{eq:base-translation} are $T_{i,B}$.
We use $W_i,J_i,R_{{\rm rem},i},L_i,K_{{\rm end},i},E_i$
for the currents of
\cref{eq:oscillation-increment,eq:J-definition,eq:removed-current,eq:inflation-homotopy-current,eq:terminal-correction-definition,eq:auxiliary-boundary-error}.
In particular,
\[
 W_i=S_i^{\rm osc}-S_i^{\rm pr},\qquad
 J_i=\partial W_i,\qquad
 E_i=\partial(S_i^{\rm pr}-S_i+K_{{\rm end},i}),
\]
\[
 S_{i+1}-S_i^{\rm osc}=\partial L_i+K_{{\rm end},i},
 \qquad \partial S_{i+1}-\partial S_i=J_i+E_i.
\]

The \emph{geometric parameters} may satisfy further upper bounds imposed
by earlier steps. In particular we require $w_i<\varepsilon_i$,
which implies
\begin{equation}\label{eq:width-summability}
 \sum_{i\ge0}\theta_iw_i<\infty.
\end{equation}
The \emph{support tolerances} $d_i$ may be decreased to preserve previously
created holes. Likewise, \cref{sec:flat-contractions} will allow the
flat increments of the contractions to be as small as required.
Each such requirement concerns finitely many previously fixed data;
none changes the sequence $(\theta_i)_{i\ge0}$.

Every \emph{finite-stage current} has the form
\begin{equation}\label{eq:stage-graph-form}
 S_i=\tau_{s_i}\lambda_i,\qquad
 \lambda_i=S_i\llcorner(dx\wedge dy),\qquad \lambda_i\ge0.
\end{equation}
We write
\begin{equation}\label{eq:stage-boundary}
 B_i:=\partial S_i.
\end{equation}
For each $i$, the current $S_i$ is obtained by integrating
restrictions of the inflated sheets of \eqref{eq:sigmatilda}
and their translated, reflected and tilted versions.
For each $v$, only finitely many pieces of these sheets occur. The \emph{inflation bump} is affine on finitely many
polygons in each period. For $S_1$, cutting these inflated pieces by
$0<z<1$ leaves polygons with a uniformly bounded number of sides
and diameter, hence perimeter bounded independently of $v$.
For $i\ge1$, the restrictions defining $S_{i+1}$ are taken to the stacks
$V_{i,C,B}$ before tilting, and the same perimeter bound
holds with $\delta_i,h_i,\eta_i,w_i$ and $\theta_i$ fixed.
Integrating the mass and boundary mass over $-r_0<v<r_0$ for $S_1$
and over $-r_i<v<r_i$ for $S_{i+1}$ proves that every $S_i$ is normal.

\section{Quadratic estimates and the weak limit}\label{sec:quadratic}

In this section we show that the oscillation and inflation
increase the integral of $|s_i|^2$ with respect to $\lambda_i$
by at most a quantity of order $\theta_i^2$ at each step.
The square summability of the amplitudes therefore gives
a uniform $L^2(\lambda_i)$ bound on the slopes $s_i$
of the currents $S_i=\tau_{s_i}\lambda_i$ of
\eqref{eq:stage-graph-form}, and hence a uniform mass bound.
We also show that the total mass of $\lambda_i$ remains
bounded away from zero. These estimates allow us to obtain
a nonzero weak limit $T$ of finite mass whose tangent plane
is still a graph over the $xy$-plane almost everywhere.
In \cref{sec:flat-contractions}, the same estimates will be used
to show that the decomposability bundle of the mass measure
of $T$ contains its tangent plane almost everywhere.

For a current $S=\tau_s\lambda$, we call
$\int |s|^2\,d\lambda$ its \emph{slope-energy}.
In particular, for $S_i$ we set
\begin{equation}\label{eq:slope-energy}
 \mathcal E_i:=\int_Q|s_i|^2\,d\lambda_i.
\end{equation}

\begin{proposition}[Quadratic estimate for one generation]
\label[proposition]{prop:quadratic-generation}
There is a universal constant $K$ such that, for every $i\ge1$,
\begin{equation}\label{eq:quadratic-recursion}
 \mathcal E_{i+1}\le\mathcal E_i
                   +K\theta_i^2\lambda_i(Q).
\end{equation}
\end{proposition}

\begin{proof}
In the passage from $S_i$ to $S_{i+1}$, the operations of
\cref{sec:iteration-step-summary} begin with \emph{convolution} and \emph{cubical averaging}, which do not increase
\emph{slope-energy}, by \eqref{eq:convolution-energy} and
\eqref{eq:averaging-energy}. The subsequent \emph{frame removal}
and \emph{cell selection} are restrictions, so they cannot increase
it either. Thus the slope-energy of the \emph{prepared current}
$S_i^{\rm pr}$ is at most $\mathcal E_i$.

Fix $C\in\mathscr C_i$. By the definition of the oscillation
coefficient in \eqref{eq:a-theta-w}, the slopes of
$S_i^{\rm osc}$ on each complete column in $C$ are
\[
 s_{i,C},\qquad s_{i,C}+g,\qquad s_{i,C}-g,
 \qquad g:=\frac{\theta_i}{2}e_1,
\]
with proportions $4/6$, $1/6$, and $1/6$. Hence
\begin{equation}\label{eq:oscillation-energy-identity}
 \frac23|s_{i,C}|^2+\frac16|s_{i,C}+g|^2
 +\frac16|s_{i,C}-g|^2
 =|s_{i,C}|^2+\frac13|g|^2.
\end{equation}
The equal and opposite increments cancel the mixed terms. On every
\emph{complete column} $Z_{i,C,B,j}$ of \eqref{eq:complete-column},
\emph{oscillation} therefore increases \emph{slope-energy} by at most
$K\theta_i^2\lambda_{i,C}|Z_{i,C,B,j}|$.

We now estimate the increase in slope-energy from
$S_i^{\rm osc}$ to $S_{i+1}$.
Recall the representation in terms of the translated
sheets $\Sigma_v^\pm$ of \cref{sec:six-cell-blocks}.
In this passage we use $-P_i/2<v<P_i/2$,
where $P_i=\theta_iw_i$.

On each complete column $Z_{i,C,B,j}$, the scalar
coefficient of $S_{i+1}$ is the push-forward of
$\lambda_{i,C}\,dx\,dy\,dv$ under the map obtained by
parametrizing the translated sheets over the $xy$-plane,
applying inflation and then tilting by $A_{s_{i,C}}$.
Indeed, both inflation and tilting preserve $(x,y)$.
Thus the contributions corresponding to $v$ and $-v$
have equal scalar weights.

For $0<v<P_i/2$, let $b$ be their common slope at
corresponding points before inflation. By
\eqref{eq:inflation-maps}, their slopes after inflation
are $b+\delta_v$ and $b-\delta_v$, respectively.
By \eqref{eq:inflation-derivative},
\[
 |\delta_v|\le K\theta_i.
\]
Consequently,
\[
 \frac12|b+\delta_v|^2+\frac12|b-\delta_v|^2
 =|b|^2+|\delta_v|^2.
\]
Integrating in $x,y,v$ gives an upper bound
$K\theta_i^2\lambda_{i,C}|Z_{i,C,B,j}|$
for the increase in slope-energy on the complete column. Finally,
\[
 \sum_{C,B,j}\lambda_{i,C}|Z_{i,C,B,j}|
       \le\lambda_i(Q),
\]
because convolution and cubical averaging preserve total scalar mass, while
frame removal and cell selection only discard it. Summing the two
bounds proves \eqref{eq:quadratic-recursion}.
\end{proof}

\begin{proposition}[Uniform slope-energy and mass bounds]\label[proposition]{prop:mass-bounds}
	With the error tolerances $(\varepsilon_i)$ in
	\eqref{eq:iteration-parameter-sums}, there are constants $c_0,C_0>0$ such that
	\begin{equation}\label{eq:lambda-bounds}
		0<c_0\le\lambda_i(Q)\le C_0<\infty
		\qquad\text{for every }i.
	\end{equation}
	Consequently
	\begin{equation}\label{eq:quadratic-bound}
		\sup_i\mathcal E_i<\infty
	\end{equation}
	and
	\begin{equation}\label{eq:stage-mass-bound}
		\sup_i\M(S_i)<\infty.
	\end{equation}
\end{proposition}

\begin{proof}
	\emph{Convolution}, defined in \eqref{eq:convolved-current},
and \emph{cubical averaging}, defined in \eqref{eq:cubical-average-measure},
preserve the total scalar coefficient.
Oscillation preserves the coefficient of $\eX\wedge\eY$
by \eqref{eq:oscillation-increment}, and inflation
preserves the $xy$-projection by \eqref{eq:inflation-maps}. Hence these two
	operations also preserve the total scalar coefficient. Thus in the passage from $S_j$ to $S_{j+1}$ scalar mass is lost only in the
\emph{discarded current} of \eqref{eq:removed-current}, namely
\[
 R_{{\rm rem},j}=S_j^{\rm pc}-S_j^{\rm pr}
       =S_j^{\rm pc}\llcorner(\R^3\setminus\mathcal U_j).
\]
By \eqref{eq:prepared-scalar-loss} and
	\eqref{eq:iteration-parameter-sums},
	\[
		\lambda_i(Q)
		\ge \lambda_1(Q)-\sum_{j=1}^{i-1}\varepsilon_j
		\ge\frac12\lambda_1(Q)>0,
		\qquad
		\lambda_i(Q)\le\lambda_1(Q).
	\]
	This proves \eqref{eq:lambda-bounds}.  Summing \eqref{eq:quadratic-recursion} and using the quadratic
	summability in \eqref{eq:theta-schedule} gives
	\eqref{eq:quadratic-bound}.  Finally,
	\[
		\M(S_i)=\int_Q\sqrt{1+|s_i|^2}\,d\lambda_i
		\le \lambda_i(Q)+
		\lambda_i(Q)^{1/2}\mathcal E_i^{1/2},
	\]
	which proves \eqref{eq:stage-mass-bound}.
\end{proof}

\begin{proposition}[Weak limit]\label[proposition]{prop:weak-limit}
	After passing to a subsequence, there are a nonzero positive measure
	$\lambda$ and a function $s=(s_1,s_2)\in L^2(\lambda;\R^2)$ such that
	\begin{equation}\label{eq:limit-current}
		S_i\rightharpoonup T
		:=(\eX+s_1\eZ)\wedge(\eY+s_2\eZ)\,\lambda
	\end{equation}
	as classical currents.  Moreover,
	\begin{equation}\label{eq:limit-energy}
		\int|s|^2\,d\lambda
		\le\liminf_i\int|s_i|^2\,d\lambda_i.
	\end{equation}
\end{proposition}

\begin{proof}
	Set $\nu_{i,1}=s_{i,1}\lambda_i$ and
	$\nu_{i,2}=s_{i,2}\lambda_i$.  The bounds
	\eqref{eq:lambda-bounds} and \eqref{eq:quadratic-bound}, together with
	Cauchy-Schwarz, give uniform bounds for the masses of
	$\lambda_i,\nu_{i,1}$, and $\nu_{i,2}$. Choose a subsequence realizing
	$\liminf_i\mathcal E_i$. By weak compactness, after passing to a further
	subsequence,
	$\lambda_i\stackrel{*}{\rightharpoonup}\lambda, \nu_{i,1}\stackrel{*}{\rightharpoonup}\nu_1,\nu_{i,2}\stackrel{*}{\rightharpoonup}\nu_2$. Applying Reshetnyak's lower semicontinuity theorem
	\cite[Theorem~2.38]{AFP} to the vector measures
	$(\lambda_i,\nu_{i,1},\nu_{i,2})$ and to the lower semicontinuous, convex,
	one-homogeneous function
	\[
		F(t,a,b):=
		\begin{cases}
			(a^2+b^2)/t, & t>0,              \\
			0,           & (t,a,b)=(0,0,0),  \\
			+\infty,     & \text{otherwise},
		\end{cases}
	\]
	we obtain
	$\nu_1=s_1\lambda$ and $\nu_2=s_2\lambda$ for some
	$s=(s_1,s_2)\in L^2(\lambda;\R^2)$, together with
	\eqref{eq:limit-energy}.  Since
	\begin{equation}\label{eq:stage-current-components}
		S_i=(\eX\wedge\eY)\lambda_i
		-(\eY\wedge\eZ)\nu_{i,1}
		+(\eX\wedge\eZ)\nu_{i,2},
	\end{equation}
	we obtain \eqref{eq:limit-current}.  The positive measures $\lambda_i$ have common compact support
in $\overline Q$, so their total masses converge to
$\lambda(\overline Q)$.
  The lower bound in \eqref{eq:lambda-bounds} therefore implies
	$\lambda\ne0$.
\end{proof}

The plane $P_{s(x)}$ defined in \eqref{eq:tau-s}
is a graph over the $xy$-plane for $\|T\|$-almost
every $x$. Its slope is finite because
$s\in L^2(\lambda;\R^2)$.

\section{Holes in Lipschitz graphs}\label{sec:holes}

We prove that the support of $T$ meets every Lipschitz graph
over the $xy$-plane in a set of zero $\Hh^2$-measure.
To this end, we estimate the projected area of the
intersection of a Lipschitz graph with the gaps created
by inflation. We then use these estimates to construct
nested closed sets containing the supports of all
subsequent currents $S_i$.

We first work on the ascending block $D^+$ of
\cref{sec:six-cell-blocks}, obtaining an estimate uniform
with respect to the slope used for tilting.

\subsection{Holes in a single block}

We work on $D^+$ and fix a slope $s=(s_1,s_2)\in\R^2$.  In the
coordinates
\begin{equation}\label{eq:flattened-coordinate}
	\widehat z:=z-s_1x-s_2y,
\end{equation}
the plane $P_s$ defined after \eqref{eq:tau-s} becomes horizontal.  If
$u:\R^2\to\R$ is Lipschitz, its \emph{flattened graph function} is
\begin{equation}\label{eq:flattened-graph-function}
	\widehat u_s(x,y):=u(x,y)-s_1x-s_2y.
\end{equation}
Let $\Sigma^+$ be the ascending sheet of
\eqref{eq:ascending-sheet-support}, and let $m$ be the
\emph{inflation bump} of \eqref{eq:Manhattan-bump}. Recall also
that $P=\theta w$ and $r=P/2$ from
\cref{sec:six-cell-blocks}. The \emph{hole region} is the set
\begin{equation}\label{eq:removed-region-one-block}
	\mathcal R_{\theta,w}
	:=\bigcup_{p\in\spt\Sigma^+}
	\bigl(p+(-rm(p),rm(p))\eZ\bigr).
\end{equation}
By \cref{lem:inflation-gap},
\begin{equation}\label{eq:removed-region-disjointness}
	\mathcal R_{\theta,w}\cap
	\spt\mathcal S_{\theta,w}^{\rm infl,\infty,+}=\varnothing.
\end{equation}
For a Lipschitz function $u$ and slope $s$, the
\emph{projected hole set} is
\begin{equation}\label{eq:projected-hole}
	H_{u,s}:=\{(x,y)\in D^+:
	(x,y,\widehat u_s(x,y))\in\mathcal R_{\theta,w}\}.
\end{equation}
Thus $H_{u,s}$ is the projection onto the $xy$-plane of the part of the
graph of $\widehat u_s$ contained in the open set
$\mathcal R_{\theta,w}$.

For $|\rho|\le1/8$, let $R_\rho$ be the rectangle
concentric with $R_*$ of \eqref{eq:inner-rectangle}
and homothetic to it with ratio $1+\rho$.
Choose a counterclockwise arc-length parametrization
$\gamma_\rho:[0,T_\rho]\to\partial R_\rho$ with
$\gamma_\rho(0)=\gamma_\rho(T_\rho)$. By \eqref{eq:ascending-sheet-support},
choosing an initial height $\zeta_\rho(0)$ with
$(\gamma_\rho(0),\zeta_\rho(0))\in\spt\Sigma^+$ determines a unique
continuous piecewise affine function $\zeta_\rho:[0,T_\rho]\to\R$ such that
\begin{equation}\label{eq:sheet-curve-rho}
	(\gamma_\rho(t),\zeta_\rho(t))\in\spt\Sigma^+
	\quad\text{and}\quad
	\zeta_\rho(T_\rho)=\zeta_\rho(0)+P.
\end{equation}

\begin{lemma}[Moderate slope]\label[lemma]{lem:moderate-slope-hole}
	For every $L<\infty$ there is $c_L>0$ such that, if
	$\Lip(u)\le L$ and $|s|\le4(L+1)$, then
	\begin{equation}\label{eq:moderate-hole}
		|H_{u,s}|\ge c_L\theta w^2.
	\end{equation}
\end{lemma}

\begin{proof}
	From the explicit geometry in \eqref{eq:gamma}-\eqref{eq:sheet-curve-rho},
	the lifted curve in \eqref{eq:sheet-curve-rho} stays at weighted Manhattan
	distance (see \eqref{eq:weighted-Manhattan}) at most $3/16$ from $\Gamma_{\rm sp}$.  The value $3/16$ occurs at
	the vertices of the outer rectangle.  Hence $m\ge5/8$ on these curves by
	\eqref{eq:Manhattan-bump}.  Define
	\[
		F_\rho(t):=
		\widehat u_s(\gamma_\rho(t))-\zeta_\rho(t).
	\]
	By \eqref{eq:sheet-curve-rho},
	$F_\rho(T_\rho)-F_\rho(0)=-P$, while
	\eqref{eq:flattened-graph-function} and the explicit slopes of
	$\zeta_\rho$ give $|F_\rho'|\le C_L$ almost everywhere.  Its range therefore contains an interval of length $P$.
Its intersection with
$\bigcup_{j\in\Z}(jP-P/4,jP+P/4)$
therefore has length at least $P/2$.
Since $rm\ge5P/16>P/4$ on the lifted curve, the preimage
of these intervals projects into $H_{u,s}$. By the one-dimensional
area formula and $|F_\rho'|\le C_L$,
	\[
		\Hh^1(H_{u,s}\cap\partial R_\rho)\ge c_LP=c_L\theta w.
	\]
	The change of variables given by this family of homothetic curves has
	Jacobian comparable with $w$.  Therefore
	\[
		|H_{u,s}|
		\ge c w\int_{-1/8}^{1/8}
		\Hh^1(H_{u,s}\cap\partial R_\rho)\,d\rho
		\ge c_L\theta w^2,
	\]
	which proves \eqref{eq:moderate-hole}.
\end{proof}

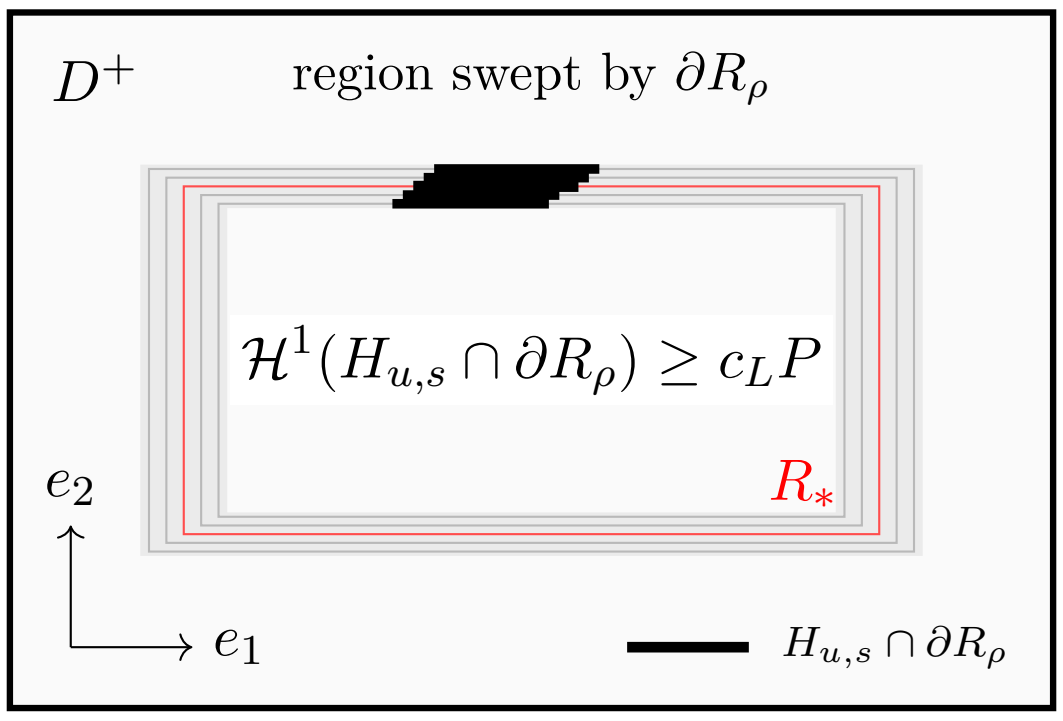
\begin{figure}[ht!]
	\centering
\begin{center}
\begin{tikzpicture}[x=1.15cm,y=1.15cm]


\fill[gray!4] (0,0) rectangle (6,4);

\fill[gray!16,even odd rule]
  (0.75,0.875) rectangle (5.25,3.125)
  (1.25,1.125) rectangle (4.75,2.875);

\draw[gray!55] (1.20,1.10) rectangle (4.80,2.90);   
\draw[gray!55] (1.10,1.05) rectangle (4.90,2.95);   
\draw[red!70] (1.00,1.00) rectangle (5.00,3.00);   
\draw[gray!55] (0.90,0.95) rectangle (5.10,3.05);   
\draw[gray!55] (0.80,0.90) rectangle (5.20,3.10);   

\draw[line width=1.8pt] (2.20,2.90) -- (3.10,2.90);  
\draw[line width=1.8pt] (2.26,2.95) -- (3.16,2.95);  
\draw[line width=2.1pt] (2.32,3.00) -- (3.27,3.00);  
\draw[line width=1.8pt] (2.38,3.05) -- (3.33,3.05);  
\draw[line width=1.8pt] (2.44,3.10) -- (3.39,3.10);  

\draw[very thick] (0,0) rectangle (6,4);

\node[anchor=north west] at (0.12,3.88) {$D^+$};
\node[anchor=south east] at (4.88,1.03) {\textcolor{red}{$R_*$}};
\node at (3,3.62) {\small region swept by $\partial R_\rho$};
\node[align=center,fill=white,inner sep=2pt] at (3,2.00)
  {$\displaystyle \mathcal H^1\!\left(H_{u,s}\cap\partial R_\rho\right)\ge c_L P$};

\draw[->] (0.35,0.35) -- (1.05,0.35) node[right] {$e_1$};
\draw[->] (0.35,0.35) -- (0.35,1.05) node[above] {$e_2$};

\draw[line width=2pt] (3.55,0.35) -- (4.25,0.35);
\node[anchor=west] at (4.32,0.35) {\scriptsize $H_{u,s}\cap\partial R_\rho$};

\end{tikzpicture}
\end{center}
	\caption{The projected hole set in the moderate-slope regime.}
	\label{fig:small-slope-holes}
\end{figure}

\begin{lemma}[Large slope]\label[lemma]{lem:large-slope-hole}
	There is a universal constant $c>0$ such that, if $\Lip(u)\le L$ and
	$|s|>4(L+1)$, then
	\begin{equation}\label{eq:large-hole}
		|H_{u,s}|\ge c\theta w^2.
	\end{equation}
\end{lemma}

\begin{figure}[ht!]
	\centering
\begin{center}
\begin{tikzpicture}[x=1.15cm,y=1.15cm]


\fill[gray!4] (0,0) rectangle (6,4);

\fill[gray!14]
 (0.75,3.125) -- (5.25,3.125) -- (4.75,2.875) -- (1.25,2.875) -- cycle;

\fill[gray!8]
 (0.75,0.875) -- (1.25,1.125) -- (4.75,1.125) -- (5.25,0.875) -- cycle;


\draw[gray!60] (1.20,2.90) -- (4.80,2.90);
\draw[line width=1.8pt] (1.38,2.90) -- (1.63,2.90);
\draw[line width=1.8pt] (1.92,2.90) -- (2.18,2.90);
\draw[line width=1.8pt] (2.48,2.90) -- (2.75,2.90);
\draw[line width=1.8pt] (3.08,2.90) -- (3.31,2.90);
\draw[line width=1.8pt] (3.62,2.90) -- (3.90,2.90);
\draw[line width=1.8pt] (4.18,2.90) -- (4.43,2.90);

\draw[gray!60] (1.10,2.95) -- (4.90,2.95);
\draw[line width=1.8pt] (1.28,2.95) -- (1.56,2.95);
\draw[line width=1.8pt] (1.84,2.95) -- (2.08,2.95);
\draw[line width=1.8pt] (2.38,2.95) -- (2.67,2.95);
\draw[line width=1.8pt] (2.98,2.95) -- (3.22,2.95);
\draw[line width=1.8pt] (3.50,2.95) -- (3.79,2.95);
\draw[line width=1.8pt] (4.10,2.95) -- (4.34,2.95);

\draw[gray!75] (1.00,3.00) -- (5.00,3.00);
\draw[line width=2.1pt] (1.18,3.00) -- (1.45,3.00);
\draw[line width=2.1pt] (1.74,3.00) -- (2.02,3.00);
\draw[line width=2.1pt] (2.34,3.00) -- (2.58,3.00);
\draw[line width=2.1pt] (2.89,3.00) -- (3.18,3.00);
\draw[line width=2.1pt] (3.48,3.00) -- (3.73,3.00);
\draw[line width=2.1pt] (4.04,3.00) -- (4.31,3.00);
\draw[line width=2.1pt] (4.60,3.00) -- (4.82,3.00);

\draw[gray!60] (0.90,3.05) -- (5.10,3.05);
\draw[line width=1.8pt] (1.08,3.05) -- (1.36,3.05);
\draw[line width=1.8pt] (1.65,3.05) -- (1.91,3.05);
\draw[line width=1.8pt] (2.20,3.05) -- (2.49,3.05);
\draw[line width=1.8pt] (2.80,3.05) -- (3.05,3.05);
\draw[line width=1.8pt] (3.36,3.05) -- (3.64,3.05);
\draw[line width=1.8pt] (3.94,3.05) -- (4.20,3.05);
\draw[line width=1.8pt] (4.50,3.05) -- (4.77,3.05);

\draw[gray!60] (0.80,3.10) -- (5.20,3.10);
\draw[line width=1.8pt] (0.99,3.10) -- (1.25,3.10);
\draw[line width=1.8pt] (1.54,3.10) -- (1.82,3.10);
\draw[line width=1.8pt] (2.13,3.10) -- (2.39,3.10);
\draw[line width=1.8pt] (2.69,3.10) -- (2.97,3.10);
\draw[line width=1.8pt] (3.27,3.10) -- (3.52,3.10);
\draw[line width=1.8pt] (3.82,3.10) -- (4.10,3.10);
\draw[line width=1.8pt] (4.40,3.10) -- (4.67,3.10);
\draw[line width=1.8pt] (4.94,3.10) -- (5.12,3.10);

\draw[gray!70] (1,1) rectangle (5,3);

\draw[very thick] (0,0) rectangle (6,4);

\node[anchor=north west] at (0.12,3.88) {$D^+$};
\node[anchor=south east] at (4.98,1.03) {$R_*$};
\node at (3,3.56) {$|s_1|>2(L+1)$};

\node[align=center,fill=white,inner sep=2pt] at (3,2.02)
 {\scriptsize
$\#\text{ periods on each side}\gtrsim |s_1|w/P$\\[-1pt]
$\mathcal H^1(H_{u,s}\cap\text{side})\gtrsim w$};

\draw[->] (0.35,0.35) -- (1.05,0.35) node[right] {$e_1$};
\draw[->] (0.35,0.35) -- (0.35,1.05) node[above] {$e_2$};

\draw[line width=2pt] (3.05,0.38) -- (3.70,0.38);
\node[anchor=west] at (3.78,0.38) {\scriptsize intervals in $H_{u,s}$};

\end{tikzpicture}
\end{center}
	\caption{The projected hole set in the large-slope regime.}
	\label{fig:large-slope-holes}
\end{figure}
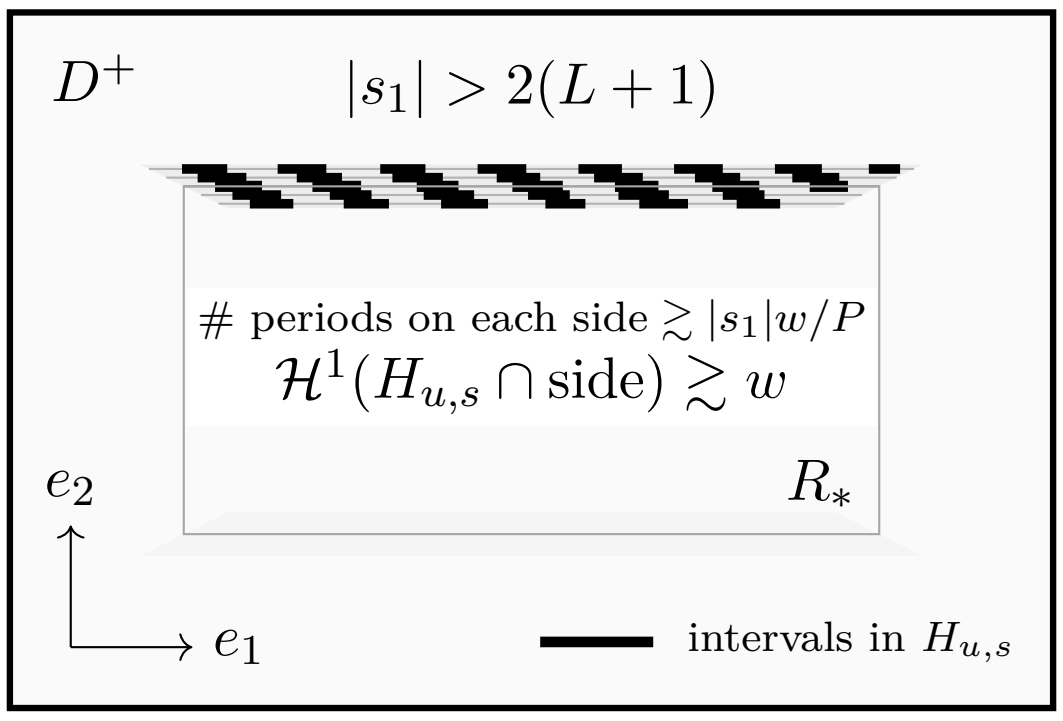

\begin{proof}
Choose $q$ with $|s_q|=\max(|s_1|,|s_2|)$, so
$|s_q|>2\sqrt2(L+1)$. On a side of $R_\rho$ parallel to $e_q$, put
$F:=\widehat u_s-\zeta_\rho$. Since $|\partial_q(u-\zeta_\rho)|\le L+1<|s_q|$,
the derivative of $F$ has constant sign, and
\[
 |s_q|-L-1\le |F'|\le2|s_q|.
\]
The side has length at least $7w/8$. Its image interval $I$ therefore
satisfies $|I|>3w/2\ge3P/2$. Periodicity gives
\[
 \left|I\cap\bigcup_{j\in\Z}(jP-P/4,jP+P/4)\right|
 \ge\tfrac12(|I|-P)\ge |I|/6.
\]
Changing variables through the monotone $F$ and using its derivative
bounds yields
\[
 \Hh^1(H_{u,s}\cap\text{side})\ge cw.
\]
The same argument applies to intervals $(jP-P/16,jP+P/16)$:
their length in each period is $P/8$, and $|I|\ge3P/2$ still gives
a fixed positive fraction of the side.
	This estimate is illustrated in \cref{fig:large-slope-holes}.  The change
	of variables given by the parallel family of sides has Jacobian comparable
	with $w$.  Integrating gives $|H_{u,s}|\ge cw^2$.  Since
	$0<\theta\le1$, this implies \eqref{eq:large-hole}.
\end{proof}

Let
\[
 \mathcal A_w:=\bigcup_{|\rho|<1/16}\partial R_\rho.
\]
The \emph{core holes} are
	\begin{equation}\label{eq:core-holes}
		\mathcal R^{\rm core}_{\theta,w}
		:=\operatorname{int}\!\left(
		\bigcup_{\substack{p\in\spt\Sigma^+\\
				\pi_{xy}(p)\in\mathcal A_w}}
		\bigl(p+(-P/16,P/16)\eZ\bigr)\right).
	\end{equation}

\begin{proposition}[One-block hole]\label[proposition]{prop:one-block-hole}
	For every $L<\infty$ there is $c_L>0$ such that
	\begin{equation}\label{eq:one-block-hole}
		|H_{u,s}|\ge c_L\theta w^2
	\end{equation}
	for every $u$ with $\Lip(u)\le L$ and every $s\in\R^2$.  Moreover, possibly decreasing $c_L$, one has
\[
 \left|\left\{(x,y)\in D^+:
 (x,y,\widehat u_s(x,y))
 \in\mathcal R^{\rm core}_{\theta,w}\right\}\right|
 \ge c_L\theta w^2,
\]
where the core holes are defined in
\eqref{eq:core-holes}. They are independent of $u$ and $s$, and their closure
is disjoint from
$\spt\mathcal S_{\theta,w}^{\rm infl,\infty,+}$.
\end{proposition}

\begin{proof}
	The estimate follows from
	\cref{lem:moderate-slope-hole,lem:large-slope-hole}. For every $p\in\spt\Sigma^+$ with
$\pi_{xy}(p)\in\overline{\mathcal A_w}$,
the preceding estimates give $m(p)\ge5/8$.
Hence $rm(p)\ge5P/16>P/16$, and
\cref{lem:inflation-gap} implies that the closure of
$\mathcal R^{\rm core}_{\theta,w}$ is disjoint from
$\spt\mathcal S_{\theta,w}^{\rm infl,\infty,+}$. Repeating the
	proofs of the two lemmas with $|\rho|<1/16$ and the intervals
	$(jP-P/16,jP+P/16)$ gives the same lower bound after changing the constant.
	Removing the finitely many row interfaces and the endpoints of the
	integration ranges does not affect the area estimate.
\end{proof}

The reflected argument gives the same estimate on descending
blocks. In the passage from $S_i$ to $S_{i+1}$, fix
$C\in\mathscr C_i$ and $B\in\mathscr B_{i,C}$ and use the core holes
with parameters $\theta_i,w_i$. Translate them by the base translation
of \eqref{eq:base-translation} and tilt them by $A_{s_{i,C}}$ of
\eqref{eq:affine-change}. By \eqref{eq:inflated-prepared-current},
the summand of $S_{i+1}$ associated with $C,B$ is
\[
 \lambda_{i,C}(A_{s_{i,C}})_\#
 \left(\mathcal S_{\theta_i,w_i,B}^{\rm infl,\infty}
             \llcorner V_{i,C,B}\right).
\]
Its support is disjoint from the corresponding images of the core
holes. Since the holes project strictly inside $B$, no other base
in $C$ contributes there. Thus the portions of these holes lying in
the interior of $C$ are disjoint from $\spt S_{i+1}$.

\subsection{Uniform holes for an equi-Lipschitz family}
For $n \in \mathbb{N}$, let
\begin{equation}\label{eq:Lipschitz-class}
 \mathcal G_n:=\{u:[0,1]^2\to[-1,2]:\Lip(u)\le n\}.
\end{equation}
This class is compact for uniform convergence. Truncating a Lipschitz
function to $[-1,2]$ does not change its graph inside $Q$.
For any closed set $E\subset\overline Q$ define
\begin{equation}\label{eq:A-E-s-E}
 A_E(u):=\{x\in(0,1)^2:(x,u(x))\in E\},\qquad
 s_E(u):=|A_E(u)|,\qquad M_n(E):=\max_{u\in\mathcal G_n}s_E(u).
\end{equation}
The maximum exists: closedness of $E$ implies
$\limsup_j\mathbf1_{A_E(u_j)}\le\mathbf1_{A_E(u)}$ when $u_j\to u$
uniformly, so $s_E$ is upper semicontinuous.
We now estimate the measure of the projection on the $xy$ plane of the intersection of a neighborhood of the support of a finite-stage current with the graph of any $u \in  \mathcal G_n$ uniformly with respect to $u$, in order to be able to pass to an estimate for every Lipschitz constant. Fix $n \in \mathbb N$, $i \geq 1$, and a closed set $E\subset\overline Q$ containing a relative neighborhood of $\spt S_i$. Set $\theta:=\theta_i$. Fix positive tolerances $\varepsilon, d$ such that
\begin{equation}\label{eq:inclusion-support-for-pnr}
    N_d(\spt S_i)\cap\overline Q \subset E.
\end{equation}
This is possible since $\spt S_i$ is compact and contained in the relative interior of $E$. Choose a \emph{convolution radius} $\delta$ of
\eqref{eq:convolution-radius}, a \emph{grid size} $h$ of
\eqref{eq:freezing-scale}, a \emph{frame width} $\eta$ of
\eqref{eq:frame-width} and a \emph{refinement width} $\bar w$ of
\eqref{eq:oscillation-parameters}, in this order, such that
\cref{prop:one-generation-estimates} is satisfied for $\varepsilon$ and $d$, with $S \vcentcolon = S_i$. We remark that the parameters can be chosen so that for any admissible $w \leq \bar w$ the estimates of \cref{prop:one-generation-estimates} still hold. The following proposition applies to any such choice of $\delta,h,\eta,\bar w$. For any such $w$, call $S_{i+1}(w)$ the inflated current obtained by modifying $S_i$ with $\delta, h, \eta, w$.

\begin{proposition}[Holes on a Lipschitz class]\label[proposition]{prop:one-class-reduction}
There exist a constant $c_n\in(0,1)$ depending only on $n$
and a refinement width $w_0 \leq\bar w$ such that for every
admissible $w\leq w_0$ there is a closed set $E'\subset E$
satisfying
\begin{equation}\label{eq:uniform-class-reduction}
 \spt S_{i+1}(w)\subset\operatorname{int}_{\overline Q}E',\qquad
 M_n(E')\le(1-c_n\theta)M_n(E).
\end{equation}
\end{proposition}

\begin{proof}
By \cref{prop:one-generation-estimates} and \eqref{eq:inclusion-support-for-pnr}, for any admissible $w \leq \bar w$ we have
\begin{equation}\label{eq:inclusion-in-neigborhood}
    \spt S_{i+1}(w) \subset N_d(\spt S_i)\cap\overline Q
    \subset \operatorname{int}_{\overline Q}E.
\end{equation}
If $M:=M_n(E)=0$, take $E'=E$; hence we can assume $M>0$.
For any cube $C\in\mathscr C$, with $\mathscr C$ determined by $\delta$ and $h$, let $\mathscr B_{C}(w)$ be the family of bases in the projection of $C^{\eta}$ defined as in \eqref{eq:complete-period-base}.
By \cref{prop:one-block-hole}, the core holes above each base
$B\in\mathscr B_C(w)$ meet every graph in $\mathcal G_n$ on a set of
projected area at least $a_n\theta |B|$, where $a_n>0$ depends only
on $n$. Take $a_n\le1$.

Set $K_w:=\spt S_{i+1}(w)$. In order to prove existence of $w_0$, we first prove that
\begin{equation}\label{eq:claim-limsup-max-measures}
 \limsup_{w\downarrow0}M_n(K_w)
 \le (1-a_n\theta)M.
\end{equation}
Choose a sequence of admissible widths $w_j\downarrow0$
along which the limsup is attained, and functions
$u_j\in\mathcal G_n$ such that
$$
M_n(K_{w_j})=s_{K_{w_j}}(u_j).
$$
By compactness of $\mathcal G_n$, we may assume that
$u_j\to u$ uniformly for some $u\in\mathcal G_n$.

For each $C$, set
\[
\begin{aligned}
 A_{j,C}&:=\{x\in[0,1]^2:
 (x,u_j(x))\in K_{w_j}\cap\overline{C^{\eta}}\},\\
 A_C&:=\{x\in[0,1]^2:
 (x,u(x))\in E\cap\overline{C^{\eta}}\}.
\end{aligned}
\]
Since by \eqref{eq:inclusion-in-neigborhood} and by construction
\[
 K_{w_j}\subset E\cap
 \bigcup_{C\in\mathscr C}\overline{C^{\eta}},
\]
and the closed inner cubes are pairwise disjoint, we have
\[
 M_n(K_{w_j})=\sum_{C\in\mathscr C}|A_{j,C}|,
 \qquad
 \sum_{C\in\mathscr C}|A_C|\le s_E(u)\le M.
\]

For each base $B\in\mathscr B_{C}(w_j)$, the estimate
on the core holes and the observation following
\cref{prop:one-block-hole} give
\[
 |A_{j,C}\cap B|\le(1-a_n\theta)|B|.
\]
Indeed, at every point of the projected hole set,
the graph of $u_j$ either lies outside $C$ or lies
in a core hole inside $C$, and in both cases the
point does not belong to $A_{j,C}$.
Moreover, up to a set of zero area, $A_{j,C}$ is
contained in the union of the bases in
$\mathscr B_{C}(w_j)$.

Fix $r>0$. By uniform convergence of $u_j$ to $u$
and closedness of $E\cap\overline{C^{\eta}}$, we have
\[
 A_{j,C}\subset N_r(A_C)
\]
for all sufficiently large $j$. Indeed, otherwise a
sequence of points in $A_{j,C}\setminus N_r(A_C)$
would have an accumulation point in $A_C$, a contradiction.
If $A_C$ is empty, the same argument shows that $A_{j,C}$
is eventually empty.

Since the diameter of the bases tends to zero, for
all sufficiently large $j$ every base intersecting
$A_{j,C}$ is contained in $N_{2r}(A_C)$.
Summing the preceding estimate over these disjoint bases,
we obtain
\[
 |A_{j,C}|\le(1-a_n\theta)|N_{2r}(A_C)|.
\]
Letting first $j\to\infty$ and then $r\downarrow0$,
and using compactness of $A_C$, we obtain
\[
 \limsup_{j\to\infty}|A_{j,C}|
 \le(1-a_n\theta)|A_C|.
\]
Summing over the finite family $\mathscr C$ proves
\[
 \limsup_{j\to\infty}M_n(K_{w_j})
 \le(1-a_n\theta)
       \sum_{C\in\mathscr C}|A_C|
 \le(1-a_n\theta)M.
\]
This proves claim \eqref{eq:claim-limsup-max-measures}.
Choosing
$$
c_n:=\frac{a_n}{64},
$$
we immediately have that for every sufficiently small and admissible $w$
\[
 M_n(K_w)\le(1-2c_n\theta)M.
\]
Fix such a width $w$ and, for $r>0$, set
\[
 E'_r:=E\cap\overline{N_r(K_w)}.
\]
Since $K_w$ is contained in the relative interior of $E$,
it is also contained in the relative interior of $E'_r$.

We finally observe that
\[
 \lim_{r\downarrow0}M_n(E'_r)=M_n(K_w).
\]
Indeed, given a sequence $r_j\downarrow0$, choose
$u_j\in\mathcal G_n$ maximizing $s_{E'_{r_j}}$.
Passing to a subsequence, we may assume that $u_j\to u$
uniformly. Since the sets $E'_{r_j}$ decrease to $K_w$,
we have
\[
 \limsup_{j\to\infty}\mathbf1_{A_{E'_{r_j}}(u_j)}
 \le\mathbf1_{A_{K_w}(u)}.
\]
Consequently,
\[
 \limsup_{j\to\infty}M_n(E'_{r_j})
 \le s_{K_w}(u)\le M_n(K_w),
\]
and the reverse inequality follows from
$K_w\subset E'_r$.

Choosing $r$ sufficiently small and setting $E':=E'_r$
proves \eqref{eq:uniform-class-reduction}.
\end{proof}

\subsection{Choice of all scales}

When constructing $S_{i+1}$ from $S_i$, $i\ge1$, apply
\cref{prop:one-class-reduction} simultaneously to the finitely many
classes $\mathcal G_n$, $1\le n\le i$. For each $n$, start with
$E_{n,n}:=\overline Q$ and denote by $E_{n,i+1}$ the successive
closed sets, so that
\[
 E_{n,i+1}\subset E_{n,i},\qquad
 \spt S_{i+1}\subset\operatorname{int}_{\overline Q}E_{n,i+1},\qquad
 M_n(E_{n,i+1})\le(1-c_n\theta_i)M_n(E_{n,i}).
\]
First choose $\delta_i,h_i,\eta_i$ as in
\cref{eq:convolution-radius,eq:freezing-scale,eq:frame-width} to
preserve the finitely many previous neighborhoods and meet the
current approximation tolerances. Then choose $w_i$ of
\eqref{eq:oscillation-parameters} below the finitely many bounds
supplied by the proposition and by the other estimates required for
this passage. The amplitudes $\theta_i$ of \eqref{eq:theta-schedule}
remain fixed.

Every newly created set $E_{n,k}$, $k>n$, contains a relative
neighborhood of $\spt S_k$. Prescribe the total support displacement
after $S_k$ to be less than half the positive distance to the
complement of this neighborhood, whenever that complement is
nonempty. When constructing $S_{j+1}$ from $S_j$, only finitely many
previously constructed sets $E_{n,k}$, with $k\le j$, must be
preserved. Their distances from $\spt S_k$ to
$\overline Q\setminus\operatorname{int}_{\overline Q}E_{n,k}$ are
positive. Choose $d_j$ smaller than a summable fraction of each
such distance, so that, for every fixed $(n,k)$, the sum of the
support tolerances with indices $j\ge k$ is smaller than half
that distance. By \eqref{eq:one-stage-support-motion},
$\spt S_\ell\subset E_{n,k}$ for every $\ell\ge k>n$.
Passing to the weak limit gives
\begin{equation}\label{eq:limit-in-graph-containers}
 \spt T\subset E_{n,i}\qquad(i>n).
\end{equation}

For a fixed $n$, iteration gives
\begin{equation}\label{eq:uniform-alpha-bound}
 M_n(E_{n,i})\le\prod_{j=n}^{i-1}(1-c_n\theta_j)
 \longrightarrow0,
\end{equation}
because $\sum_j\theta_j=\infty$. No quantitative choice of the
support tolerances beyond these finite prescriptions is needed.

\begin{corollary}[Graph-null support]\label[corollary]{cor:graph-null}
For every Lipschitz function $u:\R^2\to\R$,
\begin{equation}\label{eq:support-graph-null}
 \Hh^2(\spt T\cap\Gamma_u)=0,\qquad
 \Gamma_u:=\{(x,y,u(x,y)):(x,y)\in\R^2\}.
\end{equation}
\end{corollary}

\begin{proof}
Choose $n\ge\Lip(u)$ and truncate $u$ to $[-1,2]$ on $[0,1]^2$.
By \eqref{eq:limit-in-graph-containers}, the projection of
$\spt T\cap\Gamma_u$ onto $(0,1)^2$ has area at most $M_n(E_{n,i})$
for every $i>n$, and therefore has area zero by
\eqref{eq:uniform-alpha-bound}. The area formula for the graph map
gives the conclusion; the part above the boundary of $[0,1]^2$ also
has zero $\Hh^2$-measure.
\end{proof}

\subsection{Non-flatness of the limit}\label{sec:nonflat}

\begin{proposition}[Vanishing of flat restrictions]
\label[proposition]{prop:nonflatness}
Let $R=\tau_s\lambda$ be a compactly supported
$2$-current of finite mass in $\R^3$, where $\lambda$ is a finite positive
Radon measure and $s$ is finite $\lambda$-almost everywhere.
Suppose that
\begin{equation}\label{eq:nonflat-graph-null}
 \Hh^2(\spt R\cap\Gamma_u)=0
 \qquad\text{for every Lipschitz }u:\R^2\to\R.
\end{equation}
Then, for every Borel set $A\subset\R^3$,
\[
 R\llcorner A\text{ is a real flat $2$-chain}
 \quad\Longrightarrow\quad R\llcorner A=0.
\]
In particular, if $R\ne0$, then $R$ is not a real flat $2$-chain.
\end{proposition}

\begin{proof}
Set $S:=R\llcorner A$ and suppose that $S$ is flat.
By \cite[Theorem~1.3]{AlbMarFlat}, applied in a compact convex
set containing $\spt R$, there are a compact interval $I$
and rectifiable $2$-currents $(R_t)_{t\in I}$ such that
\[
 S=\int_I R_t\,dt,
 \qquad
 \M(S)=\int_I\M(R_t)\,dt.
\]
The equality of the masses implies
\[
 \|S\|=\int_I\|R_t\|\,dt
\]
and, by the equality case in the triangle inequality,
the polar vectors of $R_t$ agree with that of $S$ almost
everywhere. Thus, for almost every $t$, $R_t$ is concentrated
on $\spt R$ and has approximate tangent plane $P_{s(x)}$
at $\|R_t\|$-almost every $x$.

Cover the rectifiable carrier of $R_t$, up to an $\Hh^2$-null
set, by countably many $C^1$ surfaces. At almost every relevant
point their $xy$-projection has nonsingular differential because
the tangent plane is $P_{s(x)}$. The inverse function theorem gives
local graph patches. Taking relatively compact patches gives a
countable Lipschitz graph cover; extend their defining functions to
$\R^2$ by the Lipschitz extension theorem.

By \eqref{eq:nonflat-graph-null}, this forces $R_t=0$
for almost every $t$, and hence $S=0$.
\end{proof}

\begin{corollary}[No nonzero flat restriction of the limit]
	\label[corollary]{cor:limit-nonflat}
	For every Borel set $A\subset\R^3$,
	\[
		T\llcorner A\text{ is a real flat $2$-chain}
		\quad\Longrightarrow\quad
		T\llcorner A=0.
	\]
	In particular, $T$ is a nonzero classical $2$-current of finite mass which
	is not a real flat $2$-chain.
\end{corollary}

\begin{proof}
	The current $T$ is nonzero and has finite mass by
	\cref{prop:mass-bounds,prop:weak-limit}.  Its tangent plane has finite
	slope at $\|T\|$-almost every point by \cref{prop:weak-limit}, and
	\cref{cor:graph-null} gives \eqref{eq:nonflat-graph-null}.  Apply
	\cref{prop:nonflatness}.
\end{proof}

\section{Flat contractions and the decomposability bundle}\label{sec:flat-contractions}

We construct two one-dimensional flat chains as limits of the contractions
of the finite-stage currents and use them to identify the decomposability
bundle of the mass measure of $T$.

The \emph{contractions} of each finite-stage current are
\begin{equation}\label{eq:XY-definition}
	X_i:=-S_i\llcorner dy,
	\qquad
	Y_i:=S_i\llcorner dx.
\end{equation}
Since $S_i$ is normal and $dx,dy$ are constant,
\eqref{eq:contraction-boundary} shows that $X_i$ and $Y_i$ are normal
$1$-currents.  In particular, they are real flat $1$-chains.
By the contraction convention
\eqref{eq:contraction-definition} and the definitions
of $p_s,q_s,\tau_s$ in \eqref{eq:tau-s},
\begin{equation}\label{eq:XY-graph-form}
	X_i=p_{s_i}\lambda_i,
	\qquad
	Y_i=q_{s_i}\lambda_i.
\end{equation}
At $\lambda_i$-almost every $x$, the vectors $p_{s_i(x)}$ and
$q_{s_i(x)}$ are linearly independent.

\subsection{Flat convergence}
\begin{proposition}[Arbitrarily small flat increments]
\label[proposition]{prop:XY-flat-increments}
Fix an incoming current $S_i$, $i\ge1$, and a tolerance $\zeta>0$,
keeping the \emph{oscillation amplitude} $\theta_i$ of
\eqref{eq:theta-schedule} fixed. Let $\delta_i$ be the
\emph{convolution radius} of \eqref{eq:convolution-radius}, $h_i$
the \emph{grid size} of \eqref{eq:freezing-scale}, $\eta_i$
the \emph{frame width} of \eqref{eq:frame-width}, and $w_i$ the
\emph{refinement width} of \eqref{eq:oscillation-parameters}.
These parameters can be chosen successively to meet all requirements
of the recursive construction and satisfy
\begin{equation}\label{eq:XY-one-step}
 \F(X_{i+1}-X_i)+\F(Y_{i+1}-Y_i)<\zeta.
\end{equation}
Any additional upper bound on $w_i$ may be imposed simultaneously.
\end{proposition}

\begin{proof}
Fix $\theta_i$ as in \eqref{eq:theta-schedule} and choose
$\delta_i,h_i,\eta_i$
successively so that
$\M(S_i^{\rm fr}-S_i)<\zeta/4$.
This is possible by convolution, cubical averaging and frame removal
in \cref{eq:convolved-current,eq:cubically-averaged-current,eq:frame-removal}.
We keep these parameters fixed and vary the refinement width
$w$ before choosing $w_i$. In the notation of \eqref{eq:indexed-step-currents},
we write $S_i^{\rm pr}(w)$, $S_i^{\rm osc}(w)$ and
$S_{i+1}(w)$ for the prepared, oscillated and inflated currents.

Write $L_i(w)$ and $K_{{\rm end},i}(w)$ for the currents
in \cref{eq:inflation-homotopy-current,eq:terminal-correction-definition}
at width $w$. For $\alpha\in\{dx,dy\}$,
\eqref{eq:one-stage-inflation-error} and \eqref{eq:contraction-boundary} give
\[
 (S_{i+1}(w)-S_i^{\rm osc}(w))\llcorner\alpha
 =-\partial(L_i(w)\llcorner\alpha)
   +K_{{\rm end},i}(w)\llcorner\alpha.
\]
By \eqref{eq:flat-norm}, the flat norm is bounded by
$\M(L_i(w))+\M(K_{{\rm end},i}(w))$, which tends to zero
by the bounds in \eqref{eq:one-stage-inflation-error}.

For oscillation, $W_i(w)=S_i^{\rm osc}(w)-S_i^{\rm pr}(w)$
is given by \eqref{eq:oscillation-increment}, and
$W_i(w)\llcorner dx=0$. It remains to estimate
$\F(W_i(w)\llcorner dy)$.
For each constant-coefficient cube $C\in\mathscr C_i$
of \cref{sec:cell-selection}, write
$C^{\eta_i}=\pi_{xy}(C^{\eta_i})\times(z_{i,C}^-,z_{i,C}^+)$.
Decompose $-W_i(w)\llcorner dy$ over the sets
$A_{s_{i,C}}(V_{i,C,B})$ and replace each such set by
$B\times(z_{i,C}^-,z_{i,C}^+)$, where $B\in\mathscr B_{i,C}$ and
$V_{i,C,B}$ are evaluated at width $w$. The summand becomes
\[
 -\lambda_{i,C}a_{i,B}\eZ\Ll^3
 \llcorner\bigl(B\times(z_{i,C}^-,z_{i,C}^+)\bigr).
\]
Here $a_{i,B}$ is the coefficient of \eqref{eq:base-translation}
evaluated at $w$. The total volume of the differences
$B\times(z_{i,C}^-,z_{i,C}^+)\setminus A_{s_{i,C}}(V_{i,C,B})$
tends to zero by the thickness estimate of \cref{sec:cell-selection}.
Since $|a_{i,B}|\le\theta_i/2$ and the scalar densities
$\lambda_{i,C}$ are fixed, the sum changes by a current
whose mass tends to zero.

Write $x_0$ for the left endpoint of the $x$-interval of $B$ and put
$A_{i,B}(x,y)=\int_{x_0}^x a_{i,B}(t,y)\,dt$.
By \eqref{eq:six-column-cancellation}, $A_{i,B}$ vanishes at both
endpoints of this interval and $\|A_{i,B}\|_\infty\le\theta_iw/2$.
Integrating by parts in $x$ and $z$ shows that the boundary of
$A_{i,B}\eX\wedge\eZ\Ll^3\llcorner(B\times(z_{i,C}^-,z_{i,C}^+))$
equals $-a_{i,B}\eZ\Ll^3\llcorner(B\times(z_{i,C}^-,z_{i,C}^+))$
plus the two face terms at $z_{i,C}^\pm$, whose total mass is at most
$2\|A_{i,B}\|_\infty|B|$. In fact, for a test form $\omega$ the
integrand in the boundary computation is
$A_{i,B}(\partial_x\omega_z-\partial_z\omega_x)$, and the endpoint
values of $A_{i,B}$ eliminate the terms from integration in $x$.
Thus the flat norm of the replacement over $B$ is at most
\[
 \lambda_{i,C}\|A_{i,B}\|_\infty |B|(z_{i,C}^+-z_{i,C}^-+2).
\]
Summing uses $\sum_{B\in\mathscr B_{i,C}}|B|\le h_i^2$.
The resulting bound tends to zero, so
$\F(W_i(w)\llcorner dy)\to0$.

Finally, by \eqref{eq:prepared-current} and the volume estimate in
\cref{sec:cell-selection},
$\M(S_i^{\rm pr}(w)-S_i^{\rm fr})\to0$.
Combining the three comparisons gives flat convergence of the
contractions of $S_{i+1}(w)$ to those of $S_i^{\rm fr}$.
The initial mass estimate and the triangle inequality give
\eqref{eq:XY-one-step} for every sufficiently small admissible $w$.
\end{proof}

For the passage from $S_i$ to $S_{i+1}$, choose the tolerance in
\cref{prop:XY-flat-increments} below $\varepsilon_i$.
Further upper bounds on this tolerance will be imposed
in \cref{sec:conditional-metricity}. Then
\begin{equation}\label{eq:XY-flat-sum}
 \sum_i\bigl(\F(X_{i+1}-X_i)+\F(Y_{i+1}-Y_i)\bigr)<\infty.
\end{equation}

\begin{proposition}[Limits of the contractions]\label[proposition]{prop:XY-limits}
	There are real flat $1$-chains $X$ and $Y$ of finite mass such that
	\begin{equation}\label{eq:XY-flat-convergence}
		X_i\longrightarrow X,
		\qquad
		Y_i\longrightarrow Y
		\quad\text{in flat norm}.
	\end{equation}
	Along the subsequence selected in \cref{prop:weak-limit},
	\begin{equation}\label{eq:XY-limit-identification}
		X=p_s\lambda,
		\qquad
		Y=q_s\lambda.
	\end{equation}
\end{proposition}

\begin{proof}
	By \eqref{eq:XY-graph-form}, Cauchy-Schwarz, and
	\cref{prop:mass-bounds}, the masses of $X_i$ and $Y_i$ are uniformly
	bounded.  Together with \eqref{eq:XY-flat-sum} and completeness of the
	space of real flat chains, this gives flat limits $X$ and $Y$.  Flat
	convergence implies weak convergence, and lower semicontinuity of mass gives
	\[
		\M(X)\le\liminf_i\M(X_i)<\infty,
		\qquad
		\M(Y)\le\liminf_i\M(Y_i)<\infty.
	\]
	Along the subsequence in \cref{prop:weak-limit}, the component measures in
	\eqref{eq:XY-graph-form} converge weakly to $p_s\lambda$ and $q_s\lambda$.
	Since flat convergence has the same distributional limit,
	\eqref{eq:XY-limit-identification} follows.  Equivalently,
	\begin{equation}\label{eq:limit-contractions}
		X=-T\llcorner dy,
		\qquad
		Y=T\llcorner dx.
	\end{equation}
\end{proof}

The convergence in \eqref{eq:XY-flat-convergence} also implies weak
convergence of the entire sequence $(S_i)_i$ to $T$. Indeed,
by \eqref{eq:XY-graph-form} and \eqref{eq:stage-current-components},
\[
 S_i=(\eX\wedge\eY)(Y_i\llcorner dy)
     -(\eY\wedge\eZ)(X_i\llcorner dz)
     +(\eX\wedge\eZ)(Y_i\llcorner dz).
\]
All three components converge weakly, and their limits are identified
by \eqref{eq:XY-limit-identification}.

\subsection{Decomposability bundle of the limit}

Let
\begin{equation}\label{eq:mu-definition}
	\mu:=\|T\|.
\end{equation}
The representations of $T$ in \eqref{eq:limit-current} and of $X,Y$
in \eqref{eq:XY-limit-identification} give
\begin{equation}\label{eq:mass-equivalence}
	\mu=\sqrt{1+|s|^2}\,\lambda,
	\qquad
	\|X\|=\sqrt{1+s_1^2}\,\lambda,
	\qquad
	\|Y\|=\sqrt{1+s_2^2}\,\lambda.
\end{equation}
In particular,
\begin{equation}\label{eq:mutual-ac}
	\mu\sim\|X\|\sim\|Y\|\sim\lambda.
\end{equation}
Consequently
\begin{equation}\label{eq:common-support-XY}
	\spt X=\spt Y=\spt T.
\end{equation}

\begin{proposition}[Decomposability bundle of the limit]
	\label[proposition]{prop:bundle-equality}
	For $\mu$-almost every $x$,
	\begin{equation}\label{eq:bundle-equality}
		V(\mu,x)=P_{s(x)}
=\spann\{p_{s(x)},q_{s(x)}\}.
	\end{equation}
\end{proposition}

\begin{proof}
	The currents $X$ and $Y$ are real flat $1$-chains of finite mass.  Applying
	\eqref{eq:Vk-characterization} with $k=1$ to their polar vectors, and using
	that the bundles are vector spaces, gives
	$p_{s(x)}\in V(\|X\|,x)$ for $\|X\|$-almost every $x$,
and $q_{s(x)}\in V(\|Y\|,x)$ for $\|Y\|$-almost every $x$.  By \eqref{eq:mutual-ac} and the strong locality property
	\eqref{eq:strong-locality},
	\begin{equation}\label{eq:plane-in-bundle}
		P_{s(x)}\subset V(\mu,x)
		\quad\text{for }\mu\text{-a.e. }x.
	\end{equation}
	The vectors $p_s$ and $q_s$ are linearly independent, so
	$\dim V(\mu,x)\ge2$ almost everywhere.

	Every horizontal plane is a Lipschitz graph.  Hence
	\cref{cor:graph-null} and Fubini's theorem give
	\begin{equation}\label{eq:support-L3-null}
		\Ll^3(\spt T)=0.
	\end{equation}
	Let $A:=\{x:\dim V(\mu,x)=3\}$.  If $\mu(A)>0$, \eqref{eq:strong-locality} gives
	$V(\mu\llcorner A,x)=\R^3$ for $\mu$-almost every $x\in A$.
	Property \eqref{eq:full-bundle-ac} then yields
	$\mu\llcorner A\ll\Ll^3$, contradicting
	\eqref{eq:support-L3-null}.  Thus $\dim V(\mu,x)=2$ almost everywhere,
	and \eqref{eq:plane-in-bundle} is an equality.
\end{proof}

\section{Metric continuity}\label{sec:conditional-metricity}

Let $\mu=\|T\|$ be the measure of
\eqref{eq:mu-definition}, and write
$V(x):=V(\mu,x)$ for the decomposability bundle identified
in \cref{prop:bundle-equality}.
Write $T=\tau\mu$ for the polar representation
\eqref{eq:polar-current} of $T$. For the tangential differential
$d_V$ on $V(x)$ we use the bound \eqref{eq:tangential-diff-bound}.
Recall that $B_i=\partial S_i$ by \eqref{eq:stage-boundary}.
For a bounded Lipschitz coefficient $\varphi$ and Lipschitz coordinate
tests $f,g$, define the \emph{tangential functional} by
\begin{equation}\label{eq:tangential-functional}
 \mathcal T(\varphi,f,g)
 :=\int\varphi\,\langle d_Vf\wedge d_Vg,\tau\rangle\,d\mu.
\end{equation}
We will prove that the following \emph{boundary functional} is defined
for all Lipschitz pairs:
\begin{equation}\label{eq:boundary-functional}
 \mathcal B(f,g):=\lim_{i\to\infty}B_i(f,g).
\end{equation}

\begin{theorem}[Metric continuity]\label{thm:metric-continuity}
Keep the \emph{oscillation amplitudes} $(\theta_i)_i$ of
\eqref{eq:theta-schedule} fixed. Let $\delta_i$ be the \emph{convolution radius} of \eqref{eq:convolution-radius}, $h_i$ the \emph{grid size} of
\eqref{eq:freezing-scale}, $\eta_i$ the \emph{frame width} of
\eqref{eq:frame-width}, and $w_i$ the \emph{refinement width} of
\eqref{eq:oscillation-parameters}, for the step from $S_i$ to $S_{i+1}$.
These parameters can be chosen recursively so that, for some $K<\infty$
and all $N\ge n\ge2$,
\begin{equation}\label{eq:continuity-boundary-tail}
 \sup_{\Lip(f),\Lip(g)\le1}|(B_N-B_n)(f,g)|
 \le K(n+1)^{-1/2}.
\end{equation}
Here $B_i(f,g)$ denotes the canonical metric evaluation of
$B_i=\partial S_i$, which equals $B_i(f\,dg)$ for smooth tests.
Consequently the limit
\eqref{eq:boundary-functional} is uniform on every class of pairs with
bounded Lipschitz constants and satisfies
\begin{equation}\label{eq:boundary-small-small-continuity}
 \mathcal B(f_j,g_j)\longrightarrow0
 \quad\text{if }f_j,g_j\longrightarrow0\text{ uniformly on }\overline Q,
 \quad\sup_j\bigl(\Lip(f_j)+\Lip(g_j)\bigr)<\infty.
\end{equation}
Moreover, $\mathcal T$ is a metric $2$-current and
$\partial\mathcal T=\mathcal B$.
\end{theorem}

\subsection{Continuity of the boundary}
We estimate the tail in \eqref{eq:continuity-boundary-tail} first
for smooth tests $f,g$ with $\Lip(f),\Lip(g)\le1$. Use the
tolerances $\varepsilon_i$ of \eqref{eq:iteration-parameter-sums}.
Throughout this subsection $K$ may change from line to line and
depends only on the uniform bounds of \cref{prop:mass-bounds} and
on the fixed kernel below. In particular it is independent of
$i$ and of the tests.

Fix a nonnegative even smooth kernel $\rho$ of integral one
supported in the unit ball, and write $\rho_\sigma(x):=\sigma^{-3}\rho(x/\sigma)$.
We call convolution with $\rho_\sigma$ \emph{test regularization}.
The \emph{test regularization radius} at the step starting from $S_i$ is
\begin{equation}\label{eq:test-regularization-radius}
 \sigma_i:=w_i\sqrt{\theta_i}.
\end{equation}
We require $\sigma_i<\eta_i/2$ by choosing the \emph{refinement width}
$w_i$ sufficiently small after the \emph{frame width} $\eta_i$.
The two ratios used below are
\begin{equation}\label{eq:continuity-scale-balance}
 \frac{\theta_i\sigma_i}{w_i}
 =\frac{\theta_i^2w_i}{\sigma_i}
 =\theta_i^{3/2}.
\end{equation}

\paragraph{Boundary increments and the estimate of (a).}
Use the indexed notation of \cref{sec:recursive-construction}
for the operations on $S_i$ summarized in \cref{sec:iteration-step-summary}.
For $i\ge2$ we have $\spt S_i\Subset Q$ and choose
the \emph{convolution radius} $\delta_i$ and \emph{grid size}
$h_i$ so that $\spt S_i^{\rm pc}\Subset Q$.
Recall the \emph{oscillatory boundary current} $J_i=\partial W_i$
and the \emph{auxiliary boundary error} $E_i$ from
\cref{eq:J-definition,eq:auxiliary-boundary-error}.
By \cref{prop:one-generation-estimates},
\begin{equation}\label{eq:continuity-increment-bounds}
 B_{i+1}-B_i=J_i+E_i,\qquad
 \F(E_i)\le\varepsilon_i,\qquad
 \M(J_i)\le K\theta_i/w_i.
\end{equation}
Both $J_i$ and $E_i$ are normal cycles supported in $\overline Q$,
so \eqref{eq:continuity-flat-test} gives $|E_i(f,g)|\le K\varepsilon_i$.

For each \emph{constant-coefficient cube} $C\in\mathscr C_i$
recall the density $\lambda_{i,C}$ and slope $s_{i,C}$ of
\eqref{eq:cube-coefficients}. Recall also from
\cref{sec:recursive-construction} that $\Omega_{i,C}=\mathcal U_i\cap C$,
where $\mathcal U_i$ is the \emph{selected region} of
\eqref{eq:selected-region}. Let $a_i$ equal $a_{i,C}$ of
\eqref{eq:oscillation-increment} on $\Omega_{i,C}$ and vanish
outside $\mathcal U_i$.

Set $Y_i^{\rm pc}:=S_i^{\rm pc}\llcorner dx$ and recall that
$\lambda_i^{\rm pc}=Y_i^{\rm pc}\llcorner dy$. On $C$,
$Y_i^{\rm pc}$ has density $\lambda_{i,C}q_{s_{i,C}}$ by \eqref{eq:tau-s}.
Since $q_{s_{i,C}}\wedge\eZ=\eY\wedge\eZ$,
\eqref{eq:one-stage-J-action} gives
\begin{equation}\label{e:Ji_generic}
    J_i(f,g)=Y_i^{\rm pc}(a_i\partial_zg,f)
          -Y_i^{\rm pc}(a_i\partial_zf,g).
\end{equation}
Our aim is to replace $Y_i^{\rm pc}$ by the limiting current $Y$.
In order to estimate the error in this replacement, we need
uniform Lipschitz bounds on the first entries of $Y_i^{\rm pc}$ in \eqref{e:Ji_generic}. To this end, we first regularize the tests and
then transfer the convolution to the first entries.

Define the regularized tests by
\begin{equation}\label{eq:regularized-tests}
 f_i:=\rho_{\sigma_i}*f,\qquad g_i:=\rho_{\sigma_i}*g.
\end{equation}
All the summations below run over $n\le i<N$. We first split
\[
 \sum_i J_i(f,g)
 =\underbrace{\sum_i[J_i(f,g)-J_i(f_i,g_i)]}_{\mathrm{(a)}}
  +\underbrace{\sum_i J_i(f_i,g_i)}_{\mathrm{(b)}}.
\]
The product rule and $\partial J_i=0$ give $J_i(u,v)=-J_i(v,u)$.
It follows that
\[
 J_i(f,g)-J_i(f_i,g_i)
 = J_i(f-f_i,g)-J_i(g-g_i,f_i).
\]
Since $\|f-f_i\|_\infty+\|g-g_i\|_\infty\le 2\sigma_i$
and $\Lip(f_i),\Lip(g_i)\le1$, we obtain
\begin{equation}\label{eq:continuity-test-approximation}
 |\mathrm{(a)}|\le K\sum_i\sigma_i\M(J_i)
 \le K\sum_i\theta_i^{3/2}.
\end{equation}

\paragraph{Expressing (b) through the contraction of $S_i^{\rm pc}$.}
We seek an expression for $J_i(f_i,g_i)$ analogous to
\eqref{e:Ji_generic}, with $f,g$ in the second entries of
$Y_i^{\rm pc}$ and Lipschitz functions in the first entries.
Recall that on each cube $C\in\mathscr C_i$ we have
$Y_i^{\rm pc}=\lambda_{i,C}q_{s_{i,C}}\Ll^3\llcorner C$, where
$q_{s_{i,C}}=\eY+s_{i,C,2}\eZ$ by \eqref{eq:tau-s}.
Thus, applying \eqref{e:Ji_generic} to the regularized tests
and using this representation of $Y_i^{\rm pc}$, we obtain
\[
 J_i(f_i,g_i)=\sum_C\lambda_{i,C}\int_{\Omega_{i,C}}a_i
 \big[(q_{s_{i,C}}\cdot\nabla f_i)\partial_zg_i
      -(q_{s_{i,C}}\cdot\nabla g_i)\partial_zf_i\big]\,d\Ll^3.
\]
We now want to recover $f$ and $g$ in the second entries of
$Y_i^{\rm pc}$ by moving the convolution from $f_i$ to the first
entry in the first term, and analogously from $g_i$ to the first
entry in the second term.
Since $q_{s_{i,C}}$ is constant on $C$ and $\rho$ is even,
Fubini's theorem allows us to move the convolution from $f_i$
to $\mathbf1_{\Omega_{i,C}}a_i\partial_zg_i$ and from $g_i$
to $\mathbf1_{\Omega_{i,C}}a_i\partial_zf_i$.
Since $\Omega_{i,C}\subset C^{\eta_i}$ and $\sigma_i<\eta_i/2$,
these convolutions are supported in the interior of $C$.
We thus obtain
\[
\begin{aligned}
 J_i(f_i,g_i)
 =&\sum_C\lambda_{i,C}\int_C\big[
 (q_{s_{i,C}}\cdot\nabla f)
 \big(\rho_{\sigma_i}*(a_i\partial_zg_i)\big)-(q_{s_{i,C}}\cdot\nabla g)
 \big(\rho_{\sigma_i}*(a_i\partial_zf_i)\big)
 \big]\,d\Ll^3\\
 =&Y_i^{\rm pc}\big(\rho_{\sigma_i}*(a_i\partial_zg_i),f\big)
 -Y_i^{\rm pc}\big(\rho_{\sigma_i}*(a_i\partial_zf_i),g\big).
\end{aligned}
\]
Therefore, defining the \emph{boundary coefficients}
\begin{equation}\label{eq:boundary-coefficients}
 \alpha_i:=\rho_{\sigma_i}*(a_i\partial_zg_i),\qquad
 \beta_i:=\rho_{\sigma_i}*(a_i\partial_zf_i),
\end{equation}
we obtain the desired expression
\begin{equation}\label{eq:continuity-contraction-identity}
 J_i(f_i,g_i)=Y_i^{\rm pc}(\alpha_i,f)-Y_i^{\rm pc}(\beta_i,g).
\end{equation}
The bound $|a_i|\le\theta_i/2$ and the $L^1$ bounds on
$\rho_{\sigma_i}$ and $\nabla\rho_{\sigma_i}$ give
\begin{equation}\label{eq:continuity-coefficient-bounds}
 \|\alpha_i\|_\infty+\|\beta_i\|_\infty\le K\theta_i,
 \qquad
 \Lip(\alpha_i)+\Lip(\beta_i)\le K\theta_i/\sigma_i.
\end{equation}

Starting from \eqref{eq:continuity-contraction-identity},
by adding and subtracting terms we obtain
\[
\begin{aligned}
 \mathrm{(b)}&=
 \underbrace{\sum_i\big[(Y_i^{\rm pc}-Y_{i+1})(\alpha_i,f)
                     -(Y_i^{\rm pc}-Y_{i+1})(\beta_i,g)\big]}_{\mathrm{(c)}}
 +\underbrace{\sum_i\big[Y_{i+1}(\alpha_i,f)-Y_{i+1}(\beta_i,g)\big]}_{\mathrm{(d)}},\\
 \mathrm{(d)}&=
 \underbrace{\sum_i\big[(Y_{i+1}-Y)(\alpha_i,f)-(Y_{i+1}-Y)(\beta_i,g)\big]}_{\mathrm{(e)}}
 +\underbrace{Y\Big(\sum_i\alpha_i,f\Big)-Y\Big(\sum_i\beta_i,g\Big)}_{\mathrm{(f)}} .
\end{aligned}
\]
Thus, to pass from an evaluation of $Y_i^{\rm pc}$ to an evaluation of $Y$, we consider separately the difference $Y_i^{\rm pc} - Y_{i+1}$ in (c) and the difference $Y_{i+1}-Y$ in (e). In (f) all coefficients are evaluated against the same
current, so we can exploit cancellations between subsequent $\alpha_i$'s and $\beta_{i}$'s.

\paragraph{Estimates of (c) and (e).}
To estimate (c), we compare $Y_i^{\rm pc}$ with $Y_{i+1}$.
The oscillation does not change the contraction by $dx$, since
$W_i\llcorner dx=0$ by \eqref{eq:oscillation-increment}. Thus
$S_i^{\rm osc}\llcorner dx=S_i^{\rm pr}\llcorner dx$.
The homotopy identity \eqref{eq:one-stage-inflation-error} reads as
$S_{i+1}-S_i^{\rm osc}=\partial L_i+K_{{\rm end},i}$.
Using \eqref{eq:contraction-boundary} and
$S_i^{\rm pr}-S_i^{\rm pc}=-R_{{\rm rem},i}$, we obtain
\begin{equation}\label{eq:continuity-vertical-filling}
 Y_{i+1}-Y_i^{\rm pc}=\partial U_i+R_i,
 \qquad U_i:=-L_i\llcorner dx,\quad
 R_i:=(K_{{\rm end},i}-R_{{\rm rem},i})\llcorner dx.
\end{equation}
The local mass bound of \eqref{eq:one-stage-inflation-error} gives
\begin{equation}\label{eq:continuity-vertical-filling-mass}
 \|U_i\|(C)\le\tfrac12\theta_iw_i\lambda_{i,C}|\Omega_{i,C}|
 \quad (C\in\mathscr C_i),\qquad
 \M(U_i)\le K\theta_i w_i,
\end{equation}
where the second estimate follows by summing the first one over all cubes $C\in \mathscr C_i$ and observing that the sum of $\lambda_{i,C}|\Omega_{i,C}|$
is at most $\lambda_i(Q)\le K$ by  \eqref{eq:lambda-bounds}.

For smooth compactly supported $u$ and smooth $v$ with $\Lip(v)\le1$,
use $d(u\,dv)=du\wedge dv$ and \eqref{eq:flat-test-form} to obtain
\begin{equation}\label{eq:continuity-current-evaluations}
 \begin{aligned}
 |\partial U_i(u,v)|&\le\Lip(u)\M(U_i),&
 |R_i(u,v)|&\le\|u\|_\infty\M(R_i),\\
 |(Y-Y_{i+1})(u,v)|&\le
 \max\{\|u\|_\infty,\Lip(u)\}\F(Y-Y_{i+1}).
 \end{aligned}
\end{equation}
We plug \eqref{eq:continuity-vertical-filling} into (c) and use \cref{eq:continuity-coefficient-bounds,eq:continuity-vertical-filling-mass,eq:continuity-scale-balance}, to estimate
the absolute value of the sum of the two $\partial U_i$ evaluations on $(\alpha_i,f)$ and $(\beta_i,g)$ by $K\theta_i^{3/2}$.
The sum of the two evaluations of $R_i$ on the same inputs can be made smaller than
$\varepsilon_i$: the mass of $R_{{\rm rem},i}$ can be made arbitrarily small
by choosing $\eta_i$ and then $w_i$ sufficiently small and,
once $\eta_i$ is chosen, we use \eqref{eq:one-stage-inflation-error} to see that $\M(K_{{\rm end},i})\to0$ as
$w_i\downarrow0$ with other parameters fixed. Thus, we obtain
\begin{equation}\label{eq:continuity-replacement-error-c}
    |\mathrm{(c)}|\le K\sum_i\theta_i^{3/2}+\sum_i\varepsilon_i.
\end{equation}

For (e), once the parameters of the step from $S_i$ to $S_{i+1}$ have been chosen, the coefficient
bounds \eqref{eq:continuity-coefficient-bounds} are uniform over the tests $f$ and $g$. By prescribing a sufficiently small upper bound on
$\F(Y-Y_{i+1})$ subject to parameters at steps $i+1, i+2, \dots$ and using \eqref{eq:continuity-current-evaluations}, we thereby obtain
\begin{equation}\label{eq:continuity-replacement-error}
 |\mathrm{(e)}|\le\sum_i\varepsilon_i.
\end{equation}
We will verify later that all of the choices of parameters necessary for these estimates can be made consistently with other requirements.

\paragraph{Averages of the boundary coefficients on cubes of mesh $h_i$.}
We now prepare for the estimate of (f) by showing that
$\alpha_i$ and $\beta_i$ have small averages on the cubes
of mesh $h_i$. For $u_i\in\{\alpha_i,\beta_i\}$ and $C\in\mathscr C_i$, we will prove
\begin{equation}\label{eq:continuity-cube-mean}
 \left|\frac{1}{\lambda(C)}\int_C u_i\,d\lambda\right|
 \le K\theta_i^{3/2}+\varepsilon_i .
\end{equation}
We consider each term of the following expression separately
\[
\begin{aligned}
 \int_C u_i\,d\lambda
 &=\int_C u_i\,d\lambda_i^{\rm pc}\\
 &\quad+\int_C u_i\,d(\lambda_{i+1}-\lambda_i^{\rm pc})\\
 &\quad+\int_C u_i\,d(\lambda-\lambda_{i+1}).
\end{aligned}
\]
The first term is estimated using the fact that $a_i$ has
zero average in the $x$-direction on each row.
For the second and third terms we argue as in (c) and (e),
respectively. Finally, we estimate $\lambda(C)$ from below.

\emph{Averages for $\lambda_i^{\rm pc}$.}
Recall that the \emph{piecewise constant current} $S_i^{\rm pc}$ has scalar measure
$\lambda_i^{\rm pc}\llcorner C=\lambda_{i,C}\Ll^3\llcorner C$ on $C$.
Since $a_i\partial_zg_i$ is supported in the union of the
sets $\Omega_{i,C}$ and $\sigma_i<\eta_i/2$, convolution
with $\rho_{\sigma_i}$ preserves its integral on each cube $C$. Thus
\begin{equation}\label{eq:continuity-mean-fubini}
 \int_C\alpha_i\,d\Ll^3
 =\int_{\Omega_{i,C}}a_i\partial_zg_i\,d\Ll^3.
\end{equation}
Recall that $\Omega_{i,C}$ is the union of the tilted \emph{stacks} $A_{s_{i,C}}(V_{i,C,B})$ over bases $B$ which are disjoint rectangles contained in the $xy$-projection of $C^{\eta_i}$ - the cube $C$ with the $\eta_i$-margin removed. Every such nonempty stack projects to $B$ up to a set of zero area. Since the selected vertical indices are consecutive by \eqref{eq:stack-definition}, for almost every $(x,y)\in B$ the vertical section is an interval up to a set of measure zero. We shall consider its upper and lower faces, given by the graphs of the upper and lower endpoints $z_+$ and $z_-$ of these intervals.
Using the fact that $a_i$ is constant in the $z$ direction on each such stack, we have by the fundamental theorem of calculus

\[
\int_{A_{s_{i,C}}(V_{i,C,B})} a_i \partial_z g_i\diff \mathcal{L}^3=
 \int_B a_{i,B}(x,y)\big[g_i(x,y,z_+(x,y))-g_i(x,y,z_-(x,y))\big]\,dx\,dy.
\]
Denote by $G$ the bracketed expression above.
By \eqref{eq:vertical-height-functions}, before tilting
the heights of the upper and lower faces vary by at most
$P_i=\theta_iw_i$ over each $B$. Therefore, after tilting,
the diameter of each of these faces is at most
$K(1+|s_{i,C}|)6w_i$, and the same bound, up to a constant,
holds for the oscillation of $G$ on $B$, since $\Lip(g_i)\le1$.
Moreover $a_{i,B}$ has zero average in each $B$ by \eqref{eq:six-column-cancellation}. Thus, we may choose any point $p\in B$ where $G$ is defined and write
\begin{equation*}
    |\int_B a_{i,B} G| = |\int_B a_{i,B}(G-G(p)) + \int_B a_{i,B} G(p)|\leq K \theta_i (1+|s_{i,C}|)6 w_i |B|,
\end{equation*}
where we use that the second summand is $0$ and the first is estimated by the product of the domain measure and supremum norm of the integrand. The measure of $B$ is $12w_i^2$ and the total number of bases $B$ that need to be considered is at most $\frac{h_i^2}{12 w_i^2}$. Thus, by summing the estimate over all bases $B$, we obtain
\begin{equation}
    \left|\int_{\Omega_{i,C}} a_i \partial_z g_i \diff \mathcal{L}^3\right| = \left|\sum_B \int_{A_{s_{i,C}}(V_{i,C,B})} a_i \partial_z g_i \diff \mathcal{L}^3\right|\leq K (1+|s_{i,C}|)w_i h_i^2 \theta_i.
\end{equation}
Combining with \eqref{eq:continuity-mean-fubini} and dividing both sides by the Lebesgue measure of the cube $C$, namely $h_i^3$, and, finally, using the definition of $\lambda_{i,C}$, we obtain
\begin{equation}\label{eq:continuity-constant-mean}
 \frac{1}{\lambda_{i,C}|C|}\left|\int_C\alpha_i\,d\lambda_i^{\rm pc}\right|
 \le K\theta_i(1+|s_{i,C}|)\frac{w_i}{h_i}.
\end{equation}
An analogous estimate holds also for $\beta_i$.
With the cubical approximation data fixed, this bound tends to $0$ as $w_i\to 0$ independently of the tests $f$ and $g$.

\emph{Comparison of $\lambda_i^{\rm pc}$ and $\lambda_{i+1}$.}
As in (c), the oscillation does not change the contraction by $dx$,
and hence does not change the scalar coefficient either. The effect
of inflation and of discarding part of $S_i^{\rm pc}$ is described by
\eqref{eq:continuity-vertical-filling}. Let $u_{i,C}$ be $u_i$ on
$C$ and zero elsewhere. Since $u_i$ vanishes on a neighbourhood of $\partial C$,
$u_{i,C}$ is smooth and satisfies \eqref{eq:continuity-coefficient-bounds}.
Contracting by $dy$, or equivalently testing with $u_{i,C}\,dy$,
gives
\begin{equation}\label{eq:continuity-mean-comparison}
 \int_C u_i\,d(\lambda_{i+1}-\lambda_i^{\rm pc})
 =\partial U_i(u_{i,C},y)+R_i(u_{i,C},y).
\end{equation}
We use the same estimates as in (c), now on the cube $C$.
Since $du_{i,C}$ is supported in $C$, the local mass bound in
\eqref{eq:continuity-vertical-filling-mass} gives
\begin{equation}\label{eq:bound-on-U}
 |\partial U_i(u_{i,C},y)|
 \le\Lip(u_i)\|U_i\|(C)
 \le K\lambda_{i,C}|C|\theta_i^{3/2}.
\end{equation}
The term $|R_i(u_{i,C},y)|$ can be made arbitrarily small by choosing
$\eta_i$ and then $w_i$, exactly as in (c).

\emph{Comparison of $\lambda_{i+1}$ and $\lambda$.}
By \cref{eq:XY-graph-form,eq:XY-limit-identification},
\[
 \int_C u_i\,d(\lambda-\lambda_{i+1})
 =(Y-Y_{i+1})(u_{i,C},y).
\]
As in (e), once the step on $S_i$ has been fixed, the flat estimate
\eqref{eq:continuity-current-evaluations} makes this term arbitrarily
small, uniformly over the tests, by a suitable choice of the parameters
of the subsequent steps.

\emph{Lower bound for $\lambda(C)$ and conclusion.} It remains to estimate $\lambda(C)$ from below.
By choosing $\eta_i$ and then $w_i$ sufficiently small, we have
\[
 \lambda_{i+1}(\operatorname{int}C)
 =\lambda_{i,C}|\Omega_{i,C}|
 \ge\frac34\lambda_{i,C}|C|.
\]
Since flat convergence of the contractions implies weak
convergence of the corresponding scalar measures, by lower
semicontinuity of the map $\nu\mapsto\nu(\operatorname{int}C)$
at the fixed measure $\lambda_{i+1}$ we can ensure that
\begin{equation}\label{eq:continuity-cube-mass}
 \lambda(C)\ge\frac12\lambda_{i,C}|C|
 \qquad(C\in\mathscr C_i)
\end{equation}
by requiring $\F(Y-Y_{i+1})$ to be sufficiently small.
As in (e), this is a condition on the parameters of the
subsequent steps.

Dividing the bound on $|\partial U_i(u_{i,C},y)|$ in \eqref{eq:bound-on-U} by $\lambda(C)$
gives the $K\theta_i^{3/2}$ term in \eqref{eq:continuity-cube-mean}.
The remaining three terms, namely the integral with respect to
$\lambda_i^{\rm pc}$, the term $R_i(u_{i,C},y)$, and the difference
between the integrals with respect to $\lambda_{i+1}$ and $\lambda$,
can each be made smaller in absolute value than
$\varepsilon_i\lambda_{i,C}|C|/6$ by the preceding arguments.
Indeed, the positive numbers $\lambda_{i,C}|C|$ are fixed once
$h_i$ has been chosen, and $\mathscr C_i$ is finite.
Dividing by $\lambda(C)$ and using
\eqref{eq:continuity-cube-mass} gives
\eqref{eq:continuity-cube-mean}.

\paragraph{Orthogonality and the estimate of (f).}
For each dyadic mesh $h$, let \emph{$\lambda$-averaging} be
\begin{equation}\label{eq:lambda-averaging}
 \mathsf A_hu:=
 \sum_{\substack{C\in\mathscr Q_h\\\lambda(C)>0}}
 \left(\frac{1}{\lambda(C)}\int_Cu\,d\lambda\right)\mathbf1_C.
\end{equation}
This is the orthogonal projection in $L^2(\lambda)$ onto
the functions constant on cubes of mesh $h$. In this paragraph
$\|\cdot\|_2$ denotes the $L^2(\lambda)$ norm.
The coefficients vanish outside the cubes in $\mathscr C_i$.
By \eqref{eq:continuity-cube-mean} and
$\lambda(\R^3)\le\lambda_1(Q)$,
\begin{equation}\label{eq:continuity-coarse-mean}
 \|\mathsf A_{h_i}u_i\|_2\le K(\theta_i^{3/2}+\varepsilon_i)
 \qquad(u_i\in\{\alpha_i,\beta_i\}).
\end{equation}
First set $u_i^0:=u_i-\mathsf A_{h_i}u_i$. This has zero
$\lambda$-integral on every cube of mesh $h_i$, and
$\|u_i^0\|_2\le\|u_i\|_2\le K\theta_i$ by orthogonal projection
and \eqref{eq:continuity-coefficient-bounds}.

Next choose a dyadic \emph{averaging scale} $\ell_i\le h_i$
and set $v_i:=\mathsf A_{\ell_i}u_i^0$.
This projection preserves the integral over each cube of mesh
$h_i$, which is a union of cubes of mesh $\ell_i$.
In particular $\mathsf A_{h_i}v_i=0$ and $\|v_i\|_2\le K\theta_i$.
Also $\mathsf A_{h_i}u_i$ is already constant on cubes of mesh
$\ell_i$, so
\begin{equation}\label{eq:continuity-intermediate-scale}
 \|u_i^0-v_i\|_2=\|u_i-\mathsf A_{\ell_i}u_i\|_2
 \le \sqrt{3}\ell_i\,\Lip(u_i)\sqrt{\lambda_1(Q)}
 \le\varepsilon_i
\end{equation}
for sufficiently small $\ell_i$. The first inequality uses the
diameter of the cubes of mesh $\ell_i$. By
\eqref{eq:continuity-coefficient-bounds}, this choice can be made
uniformly over the tests using the parameters of the step from
$S_i$ to $S_{i+1}$ and the mass bound, before $\lambda$ is known.

Impose $h_{i+1}\le\ell_i$ in choosing the next \emph{grid size}.
If $i<j$, the dyadic grids are nested and $v_i$ is constant on
every cube of mesh $h_j$, on which $v_j$ has zero integral.
Thus the $v_i$ are pairwise orthogonal and
\[
 \left\|\sum_{i=n}^{N-1}v_i\right\|_2^2
 =\sum_{i=n}^{N-1}\|v_i\|_2^2
 \le K\sum_{i=n}^{N-1}\theta_i^2.
\]
Adding the projection errors in
\cref{eq:continuity-coarse-mean,eq:continuity-intermediate-scale} gives
\begin{equation}\label{eq:continuity-coefficient-tail}
 \left\|\sum_{i=n}^{N-1}u_i\right\|_2
 \le K\left(\sum_{i\ge n}\theta_i^2\right)^{1/2}
      +K\sum_{i\ge n}(\theta_i^{3/2}+\varepsilon_i).
\end{equation}
Since $Y=q_s\lambda$ by \eqref{eq:XY-limit-identification} and
$q_s\in L^2(\lambda)$ by \eqref{eq:limit-energy}, Cauchy-Schwarz gives
\begin{equation}\label{eq:continuity-f-term}
 |\mathrm{(f)}|
 \le \|q_s\|_2\left(\left\|\sum_i\alpha_i\right\|_2
                         +\left\|\sum_i\beta_i\right\|_2\right).
\end{equation}

\paragraph{Recursive choices and the tail bound.}
For $i\ge2$ choose the \emph{geometric parameters} for the step
starting from $S_i$ as follows. First choose $\delta_i$ and then
dyadic $h_i$ for the preparation estimates and for the tolerances
of \cref{prop:one-generation-estimates,prop:one-class-reduction,prop:XY-flat-increments}.
By \eqref{eq:preparation-mass-convergence} the approximation
of $S_i$ by $S_i^{\rm pc}$ in mass can be as accurate as required.
The support enlarges by at most $\delta_i+\sqrt{3}h_i$, so we
can ensure $\spt S_i^{\rm pc}\Subset Q$. If $i>2$, also require
$h_i\le\ell_{i-1}$.

With the cubical approximation data fixed, choose $\eta_i$ and then $w_i$.
The volume omitted by \emph{frame removal} tends to zero as
$\eta_i\downarrow0$. At fixed $\eta_i$, the additional omission
by \emph{cell selection} tends to zero as $w_i\downarrow0$ by
\cref{sec:cell-selection}. These facts and the bound on
$\M(K_{{\rm end},i})$ in \eqref{eq:one-stage-inflation-error}
give $|\Omega_{i,C}|\ge3|C|/4$ and the required bounds on $R_i$ in
(c) and in \eqref{eq:continuity-mean-comparison}. The normalized integral in
\eqref{eq:continuity-constant-mean} tends to zero with $w_i$,
and $\sigma_i<\eta_i/2$ is another upper bound on $w_i$.
The conclusions of
\cref{prop:one-class-reduction,prop:XY-flat-increments} hold
for all sufficiently small admissible $w_i$ once the preparation
parameters have been chosen sufficiently small. Thus these
conditions and the estimates in \eqref{eq:continuity-increment-bounds}
can be imposed together. After $w_i$ is fixed choose $\ell_i$
by \eqref{eq:continuity-intermediate-scale}.

All the bounds in (e) and in the comparisons with $\lambda$,
as well as the lower bound \eqref{eq:continuity-cube-mass},
follow if $\F(Y-Y_{i+1})\le\zeta_i$ for a sufficiently small
$\zeta_i>0$ fixed at this point. Indeed the relevant form norms
are bounded uniformly over the tests and the normalizing
numbers in \eqref{eq:continuity-cube-mass} are fixed and positive
on a finite family of cubes. At every later step starting from
$S_j$, $j>i$, use \cref{prop:XY-flat-increments} to impose
$\F(Y_{j+1}-Y_j)\le2^{-j}\zeta_i$. This adds only finitely many
upper bounds on the parameters of the step from $S_j$ to $S_{j+1}$, compatible with
\eqref{eq:XY-flat-sum} and the support tolerances of
\cref{sec:holes}. By \eqref{eq:XY-flat-convergence},
\[
 \F(Y-Y_{i+1})\le\sum_{j>i}\F(Y_{j+1}-Y_j)\le\zeta_i.
\]

Combining the bound on $E_i$ from
\cref{eq:continuity-increment-bounds,eq:continuity-flat-test}
with the estimates for (a), (c), (e) and (f) gives
\[
 |(B_N-B_n)(f,g)|
 \le K\left(\sum_{i\ge n}\theta_i^2\right)^{1/2}
      + K\sum_{i\ge n}(\theta_i^{3/2}+\varepsilon_i)
 \le K(n+1)^{-1/2},
\]
using $\theta_i=(i+2)^{-1}$ and $\varepsilon_i\le2^{-i}$.
Smooth approximation in the normal current $B_N-B_n$ extends
the bound to Lipschitz pairs and proves
\eqref{eq:continuity-boundary-tail}.

\subsection{Continuity of the current}
We identify $\mathcal B$ with $\mathcal T(1,\cdot,\cdot)$ and use
this identity to prove joint continuity of $\mathcal T$.
By the uniform tail estimate, $B_i(f,g)$ converges uniformly
on pairs with bounded Lipschitz constants to $\mathcal B(f,g)$.
For $\Lip(f),\Lip(g)\le1$, the tail estimate and the mass bound
for the normal current $B_n$, supported in $\overline Q$, give
\[
 |\mathcal B(f,g)|
 \le\|f\|_{L^\infty(\overline Q)}\M(B_n)+K(n+1)^{-1/2}.
\]
For any equi-Lipschitz sequence $f_j,g_j\to0$ uniformly on
$\overline Q$, first take $n$ sufficiently large and then $j$
sufficiently large. Scaling by the common Lipschitz bound proves
\eqref{eq:boundary-small-small-continuity}. The functional $\mathcal B$ is also separately continuous
under pointwise convergence of equi-Lipschitz tests.
Indeed, for each fixed $n$, the normal current $B_n$
has this property, while
\eqref{eq:continuity-boundary-tail} makes the difference
between $\mathcal B$ and $B_n$ uniformly small on the
same class of tests.

For smooth $f,g$, the weak convergence of the entire
sequence $(S_i)_i$ to $T$, established after
\cref{prop:XY-limits}, gives
\[
 \mathcal B(f,g)=\lim_i\partial S_i(f,g)
                   =T(df\wedge dg)=\mathcal T(1,f,g),
\]
where the last equality follows from
\eqref{eq:plane-in-bundle}. By \eqref{eq:plane-in-bundle}, the hypotheses of the
closability result recalled in
\eqref{eq:preliminary-tangential-functional}
are satisfied. Hence $\mathcal T$ is separately continuous
in its coordinate tests. Together with the separate
continuity of $\mathcal B$, this allows us to extend the
identity to Lipschitz tests by smooth approximation,
first in $f$ and then in $g$.

Finally fix a bounded Lipschitz coefficient $\varphi$. Let
$f_j\to f$ and $g_j\to g$ pointwise, with uniformly bounded
Lipschitz constants, and write
$a_j:=f_j-f$, $b_j:=g_j-g$. Equicontinuity implies uniform
convergence to zero on compact sets. Multiplying $a_j,b_j$ by a
fixed compactly supported cutoff equal to one on a neighbourhood of $\overline Q$
preserves their tangential differentials on the support of $T$,
by locality of $d_V$. The resulting functions converge uniformly
to zero on $\R^3$ and have uniformly bounded Lipschitz constants.
Multilinearity gives
\[
 \mathcal T(\varphi,f_j,g_j)-\mathcal T(\varphi,f,g)
 =\mathcal T(\varphi,a_j,g)
   +\mathcal T(\varphi,f,b_j)
   +\mathcal T(\varphi,a_j,b_j).
\]
The first two terms tend to zero by separate continuity.
For the last one, the Leibniz rule for tangential differentials
and the identity $\mathcal T(1,\cdot,\cdot)=\mathcal B$ give
\[
 \mathcal T(\varphi,a_j,b_j)
 =\mathcal B(\varphi a_j,b_j)-\mathcal T(a_j,\varphi,b_j).
\]
The first term tends to zero by
\eqref{eq:boundary-small-small-continuity}, because
$\varphi a_j,b_j\to0$ uniformly on $\overline Q$ and their
Lipschitz constants are uniformly bounded. For the second,
\[
 |\mathcal T(a_j,\varphi,b_j)|
 \le\|a_j\|_\infty\Lip(\varphi)\Lip(b_j)\M(T)
 \longrightarrow0.
\]
Thus $\mathcal T$ is jointly continuous in its coordinate tests.
Multilinearity, locality, and the mass bound
\[
 |\mathcal T(\varphi,f,g)|
 \le\Lip(f)\Lip(g)\int|\varphi|\,d\mu
\]
follow from the properties of $d_V$, including
\eqref{eq:tangential-diff-bound}. The coefficient is
continuous by the same mass bound. Hence $\mathcal T$ satisfies
the metric current axioms, has finite mass, and
$\partial\mathcal T=\mathcal B$.

By \eqref{eq:tangential-functional} and \eqref{eq:plane-in-bundle},
$\mathcal T(\varphi,f,g)=T(\varphi\,df\wedge dg)$ for smooth tests,
so $\mathcal T$ induces the classical current $T$.

This completes the proof of \cref{thm:metric-continuity}.
\hfill$\square$

\subsection{Proof of Theorem~\ref{thm:main}}

The case $k=2$, $d=3$ follows from
\cref{cor:limit-nonflat,thm:metric-continuity}.
To extend the counterexample to higher dimensions, we
verify that the product of a compactly supported
metric current with an interval is again a metric current.

Let $R$ be a compactly supported metric $m$-current in
$\R^n$ and consider the classical current
$P:=R\times[0,1]$ in $\R^{n+1}$, with product orientation.
For a function $v(x,t)$ write $v^t(x):=v(x,t)$.
On smooth tests, we have
\begin{equation}\label{eq:interval-product}
\begin{aligned}
 P(\varphi,f_1,\ldots,f_m,G)
 &=\int_0^1\Bigl[
 R\bigl(\varphi^t(\partial_tG)^t,f_1^t,\ldots,f_m^t\bigr)\\
 &\qquad+\sum_{j=1}^m(-1)^{m+1-j}
 R\bigl(\varphi^t(\partial_tf_j)^t,
        f_1^t,\ldots,\widehat{f_j^t},\ldots,f_m^t,G^t\bigr)
 \Bigr]\,dt ,
\end{aligned}
\end{equation}
where the hat denotes omission.

The difficulty in deducing the continuity of $P$ is that the first entries of $R$ in
\eqref{eq:interval-product} involve derivatives of the test
functions, which need not converge pointwise. To overcome this, we
make the last coordinate function strictly increasing in
$t$ by adding a sufficiently large multiple of $t$.
Using this function as a new variable of integration,
we can express the evaluation of $P$ in terms of
evaluations of $R$ in which the first argument does not
involve derivatives of the tests.

Consider an equi-Lipschitz sequence
of smooth test tuples
$(\varphi_q,f_{1,q},\ldots,f_{m,q},g_q)$ converging pointwise to
$(\varphi,f_1,\ldots,f_m,g)$.
Choose $L$ strictly larger than the common Lipschitz bound
and set
\[
 G_q(x,t):=g_q(x,t)+Lt,\qquad
 G(x,t):=g(x,t)+Lt.
\]
For each $x$, these functions are strictly increasing in
$t$ and their inverses are uniformly Lipschitz.
For every $s\in\R$ we define
\begin{equation}\label{eq:inverse-height-tests}
\begin{aligned}
 G_q(x,u_{q,s}(x))&=s,\\
 \varphi_{q,s}(x)&:=\varphi_q(x,u_{q,s}(x)),\\
 f_{j,q,s}(x)&:=f_{j,q}(x,u_{q,s}(x)).
\end{aligned}
\end{equation}
Define $u_s$, $\varphi_s$ and $f_{j,s}$ analogously using
the limiting tuple and $G$.
The uniform Lipschitz bounds on $G_q$ and on its inverse
in the $t$ variable imply that $u_{q,s}$ is equi-Lipschitz
in $x$ and converges pointwise to $u_s$.
The same properties therefore hold for the composed
functions $\varphi_{q,s}$ and $f_{j,q,s}$.

We now perform the change of variables $s=G_q(x,t)$
in \eqref{eq:interval-product}, obtaining
\begin{equation}\label{eq:product-change-of-variables}
 P(\varphi_q,f_{1,q},\ldots,f_{m,q},G_q)
 =\int_{\R}
 R\bigl(\varphi_{q,s}\mathbf1_{\{0<u_{q,s}<1\}},
        f_{1,q,s},\ldots,f_{m,q,s}\bigr)\,ds.
\end{equation}
Indeed, differentiating the first identity in
\eqref{eq:inverse-height-tests} with respect to $x$ gives
\[
 d f_{j,q,s}(x)
 =\left(d_xf_{j,q}-
       \frac{\partial_tf_{j,q}}{\partial_tG_q}\,d_xG_q\right)
       (x,u_{q,s}(x)).
\]
Expanding the wedge product of these differentials and
multiplying by $\partial_tG_q$ recovers precisely the
terms in \eqref{eq:interval-product}.

We can now apply the continuity of $R$ to the integrand
in \eqref{eq:product-change-of-variables}.
By Fubini, for almost every $s$, the sets
$\{x:s=G(x,0)\}$ and $\{x:s=G(x,1)\}$ have zero
$\|R\|$-measure. Thus, for almost every $s$, we have
\[
 c_{q,s}:=\varphi_{q,s}\mathbf1_{\{0<u_{q,s}<1\}}
 \longrightarrow
 c_s:=\varphi_s\mathbf1_{\{0<u_s<1\}}
 \qquad\text{in }L^1(\|R\|),
\]
by pointwise convergence and dominated convergence.
The mass bound and the uniform Lipschitz bounds on the
remaining arguments give
\[
 \left|R(c_{q,s},f_{1,q,s},\ldots,f_{m,q,s})
       -R(c_s,f_{1,q,s},\ldots,f_{m,q,s})\right|
 \le C\|c_{q,s}-c_s\|_{L^1(\|R\|)}.
\]
Moreover, by the continuity of $R$,
\[
 R(c_s,f_{1,q,s},\ldots,f_{m,q,s})
 \longrightarrow R(c_s,f_{1,s},\ldots,f_{m,s}).
\]
Although $c_s$ is only Borel, the latter convergence
follows by approximating $c_s$ in $L^1(\|R\|)$ by
bounded Lipschitz functions and using the mass bound.

Since the functions $G_q$ are uniformly bounded on
$\spt R\times[0,1]$ and
\[
 0<u_{q,s}(x)<1
 \quad\Longleftrightarrow\quad
 G_q(x,0)<s<G_q(x,1),
\]
the integrands in \eqref{eq:product-change-of-variables}
vanish outside a fixed compact interval in $s$.
They are also uniformly bounded by the mass bound for $R$.
Dominated convergence therefore yields
\[
 \lim_{q\to\infty}
 P(\varphi_q,f_{1,q},\ldots,f_{m,q},G_q)
 =
 \int_{\R}R(c_s,f_{1,s},\ldots,f_{m,s})\,ds.
\]

It remains to subtract the contribution of the term $Lt$.
By multilinearity and \eqref{eq:interval-product},
\[
\begin{aligned}
 &P(\varphi_q,f_{1,q},\ldots,f_{m,q},g_q)\\
 &\quad=P(\varphi_q,f_{1,q},\ldots,f_{m,q},G_q)
 -L\int_0^1 R(\varphi_q^t,f_{1,q}^t,\ldots,f_{m,q}^t)\,dt.
\end{aligned}
\]
The last integral converges by the continuity of $R$,
the mass bound and dominated convergence.

We have thus proved that the evaluations of $P$ along
every pointwise convergent sequence of smooth tests
with uniformly bounded Lipschitz constants converge
to a limit depending only on the limiting tests.
This defines the extension of $P$ to Lipschitz tests
by smooth approximation. Approximating each tuple in
a convergent sequence of Lipschitz tests by a smooth
tuple with the same Lipschitz bounds gives the continuity
of this extension.

Multilinearity and the mass bound by
$\|R\|\otimes\Ll^1\llcorner[0,1]$ pass to the extension.
Locality follows by convolution of the tests: wherever
the first argument is nonzero, the derivative of the
coordinate function that is locally constant vanishes
for sufficiently small convolution radii. Thus the
evaluation vanishes by dominated convergence.
Hence $P$ is metric.

For $2\le k<d$, repeated products with intervals give the metric
$k$-current
\[
 T^{(k)}:=T\times[0,1]^{k-2}\quad\text{in }\R^{k+1},
\]
where $T^{(2)}=T$. For $k>2$, the slicing theorem for real flat chains
implies that almost every slice of $T^{(k)}$ by the
additional coordinate projection is a real flat
$2$-chain, provided $T^{(k)}$ is flat.
For almost every slicing parameter in $(0,1)^{k-2}$,
this slice is a copy of $T$, up to orientation. This contradicts
\cref{cor:limit-nonflat}. To build counterexamples in higher codimensions, push forward by the coordinate
inclusion $\iota:\R^{k+1}\hookrightarrow\R^d$.
If $\iota_\#T^{(k)}$ were flat, its push-forward by the coordinate
projection back to $\R^{k+1}$ would make $T^{(k)}$ flat as well.
This proves \cref{thm:main}.

\begingroup\sloppy\printbibliography\endgroup

\end{document}